\documentclass[11pt, a4paper]{article}

\usepackage[a4paper, margin=2.4cm]{geometry}
\usepackage[T1]{fontenc}
\usepackage[english]{babel}

\usepackage{amsmath, amssymb, amsthm}
\usepackage{enumitem}
\usepackage{xcolor}
\usepackage{tikz}
\usetikzlibrary{arrows.meta, decorations.markings}
\usepackage{hyperref}

\hypersetup{colorlinks=true,linkcolor=blue!65!black,citecolor=green!45!black,urlcolor=blue!65!black}
\setlist[enumerate]{topsep=2.5pt,itemsep=1pt,leftmargin=2.1em}
\setlist[itemize]{topsep=2.5pt,itemsep=1pt,leftmargin=1.7em}
\AtBeginDocument{%
  \setlength{\abovedisplayskip}{5.5pt plus 2pt minus 2pt}%
  \setlength{\belowdisplayskip}{5.5pt plus 2pt minus 2pt}%
  \setlength{\abovedisplayshortskip}{3pt plus 1.5pt minus 1.5pt}%
  \setlength{\belowdisplayshortskip}{3pt plus 1.5pt minus 1.5pt}%
}

\allowdisplaybreaks
\newtheorem{theorem}{Theorem}[section]
\newtheorem{proposition}[theorem]{Proposition}
\newtheorem{lemma}[theorem]{Lemma}
\newtheorem{corollary}[theorem]{Corollary}

\theoremstyle{definition}
\newtheorem{definition}[theorem]{Definition}
\newtheorem{example}[theorem]{Example}

\theoremstyle{remark}
\newtheorem{remark}[theorem]{Remark}

\newcommand{\OO}{\mathcal{O}}
\newcommand{\II}{\mathcal{I}}
\newcommand{\JJ}{\mathcal{J}}
\newcommand{\RR}{\mathcal{R}}
\newcommand{\AAc}{\mathcal{A}}
\newcommand{\CC}{\mathcal{C}}
\newcommand{\DD}{\mathcal{D}}
\newcommand{\FF}{\mathcal{F}}
\newcommand{\GG}{\mathcal{G}}
\newcommand{\m}{\mathfrak{m}}

\newcommand{\q}{\mathfrak{q}}
\newcommand{\Spec}{\operatorname{Spec}}
\newcommand{\Proj}{\operatorname{Proj}}
\newcommand{\cProj}{\operatorname{Proj_{st}}}
\newcommand{\Supp}{\operatorname{Supp}}
\newcommand{\Gen}{\operatorname{Gen}}
\newcommand{\codim}{\operatorname{codim}}
\newcommand{\ord}{\operatorname{ord}}
\newcommand{\tord}{\widetilde{\operatorname{ord}}}
\newcommand{\inv}{\operatorname{inv}}
\newcommand{\inte}{\mathrm{int}}
\newcommand{\reg}{\mathrm{reg}}

\newcommand{\norm}{\mathrm{norm}}
\newcommand{\rem}{\mathrm{rem}}
\newcommand{\Frac}{\operatorname{Frac}}
\newcommand{\lcm}{\operatorname{lcm}}
\newcommand{\ext}{\mathrm{ext}}
\newcommand{\gr}{\operatorname{gr}}
\newcommand{\init}{\operatorname{in}}
\newcommand{\Der}{\operatorname{Der}}
 
\numberwithin{equation}{section}

\title{Functorial Simple Normal Crossings Resolution of Quasi-Excellent Schemes in Characteristic Zero}

\author{Jaros\l aw W\l odarczyk\thanks{This research is supported by BSF grant 2014365 and Simons Foundation grant MPS-TSM-00008103.}\\{\small Department of Mathematics, Purdue University, West Lafayette, IN 47907, USA}\\{\small \texttt{wlodarcz@purdue.edu}}}
\date{}

\begin{document}

\maketitle

\begin{abstract}

We establish functorial simple normal crossings (SNC)
principalization of ideals and embedded and non-embedded
SNC resolution for quasi-excellent Noetherian schemes
over $\mathbb{Q}$. We follow the strategy of SNC resolution
for varieties developed by W{\l}odarczyk, building on
earlier work of Abramovich--Temkin--W{\l}odarczyk and
McQuillan on weighted blow-ups. The main difficulty
is that the local rings may admit no nonzero derivations.
We overcome it by passing to weighted normal bundles,
where vertical derivations allow us to spread canonical
formal centers Zariski-locally. The constructions yield
cobordant and stack-theoretic weighted blow-ups, as well
as classical projective resolutions for schemes.\end{abstract}

{\small\setlength{\parskip}{0.5pt}\tableofcontents}

\section{Introduction}

We construct functorial simple normal crossings (SNC) principalization and resolution algorithms for quasi-excellent Noetherian schemes over $\mathbb{Q}$. {Let $\II$ be a coherent ideal on a regular quasi-excellent scheme $X$ with an SNC divisor $E$, and let $p\in X$. Passing to the completion $\widehat{\OO}_{X,p}$, we have at our disposal all the derivations needed to construct the canonical formal center $\widehat{\AAc}_p(\II)$. We are thus led to two problems. The first is to descend $\widehat{\AAc}_p(\II)$ to the local ring $\OO_{X,p}$. The second is to spread the maximal admissibility of the resulting center along $\overline{\{p\}}$.}

{Indeed, once the center has been algebraized, we can extend its generators to a Zariski neighborhood of $p$. How do we know that the center so obtained is still maximal admissible at the nearby specializations of $p$? The derivations used in the completions at these points need not come from derivations on a common neighborhood. Even the local ring $\OO_{X,p}$ may admit no nonzero derivations.}

{The main observation is that maximal admissibility can be tested on the weighted normal bundle of the center. This bundle occurs naturally as the exceptional divisor of the full cobordant blow-up. Passing to it, we recover the differential calculus needed for spreading by differentiating in the fiber directions. In the non-embedded case we first recover, from the intrinsic weighted normal cone, a weighted normal bundle into which the cone embeds locally.} A separate argument using properness of the geometric quotients gives termination even when the Krull dimension is unbounded. The precise results are stated in Theorems~\ref{thm:intro_stratification}--\ref{thm:intro_non_embedded}.

\subsection{Background: Canonical Weighted Resolution and Quasi-Excellent Schemes}

Hironaka's original proof of resolution of singularities
in characteristic zero \cite{Hir64} already applied,
in modern terminology, to schemes of finite type over
local quasi-excellent rings of residue characteristic zero.
Grothendieck subsequently introduced quasi-excellent
schemes as the natural general framework for resolution
of singularities
\cite[$\mathrm{IV}_2$, \S 7.9]{EGA4}.

The extension to arbitrary quasi-excellent Noetherian
schemes over $\mathbb{Q}$ was established by Temkin
\cite{Tem08}, who subsequently developed functorial
non-embedded and embedded desingularization, including
schemes with boundaries \cite{Tem12,Tem18}.

Our aim is to extend the memoryless weighted approach to this setting while retaining compatibility with an SNC boundary.

{The earlier constructions for quasi-excellent schemes use algebraization and induction on codimension \cite{Tem08,Tem12,Tem18}. The difficulty of extending differential methods to this generality was pointed out in \cite[Remark~2.3.6]{Tem11}. For the relative setting see \cite{ATW20b}.}

In characteristic zero, McQuillan \cite{McQ20} and Abramovich, Temkin, and W\l odarczyk \cite{ATW24} independently introduced memoryless algorithms using weighted blow-ups in the non-logarithmic setting. For excellent schemes, see McQuillan \cite{McQ20} and Temkin \cite{Tem25a,Tem25b}. The author developed the logarithmic SNC construction for varieties  using rational Rees algebras and cobordant blow-ups with torus actions \cite{Wlo23,Wlo}; see also \cite{AdSQTW26}.

{In spreading the canonical center, Temkin \cite[\S\S 1.2.1--1.2.3, 2.4.5]{Tem25b} uses Tschirnhaus coordinates. We likewise distinguish descent from spreading. To spread maximal admissibility we pass from the ideal to its initial ideal with respect to the center and use graded derivations on the weighted normal bundle. For the passage to arbitrary reduced quasi-excellent schemes by normalization, see also \cite[Corollary~3.6.5]{Tem25b}.}

In the classical approach \cite{Hir64,Vil89,BM91,Vil92,BM97,EV98,EH02,BEV05,Wlo05,Kol07,BM08}, the choice of a smooth center often uses the history of the exceptional divisors.

In the weighted approach, the current ideal $\II$ or rational Rees algebra $\RR$, together with the boundary, determines a unique maximal admissible center. A single weighted blow-up lowers the invariant above the center without recording this history \cite{ATW20a,ATW20b,Que22,AdSTW25}. {In the SNC case the invariant itself distinguishes free from divisorial parameters, even when their weights coincide.}

{We recall three approaches to the problem of independence of the choice of maximal contact.}
\begin{enumerate}
    \item 
\emph{Hironaka's trick via testing blow-ups} \cite{Hir64, Vil89, BM91, Vil92, BM97, EV98, EH02, BEV05,  BM08, ATW20b}, comparing maximal contacts through an equivalence relation tested under blow-ups.

    \item \emph{Homogenization}, introduced in \cite{Wlo05} (see also \cite{Kol07}; adapted to weighted coefficient ideals in \cite{ATW20a, ATW24}), saturating marked ideals by derivatives so choices of maximal contact become related by local automorphisms.
    \item \emph{Uniqueness via admissibility} \cite{Wlo23, Wlo} (adopted in \cite{AdSTW25, Tem25a}): under admissibility $\RR \subseteq \widehat{\AAc}$, any competing maximal admissible center $\widehat{\AAc}$ must contain all inductively constructed graded maximal contacts $x_i t^{1/a_i}$ and restricted coefficient Rees algebras $\CC_{x_i t^{1/a_i}}(\RR_i)|_{V(x_i)}$. {The Rees center constructed inductively in this way is thus contained in every competing center with the same invariant, and hence coincides with it.}
\end{enumerate}
{Thus the construction of the maximal admissible center and the proof of its uniqueness are part of the same inductive argument.}

A natural problem is to extend this canonical SNC algorithm to the class of spaces studied by Grothendieck and Nagata \cite[$\mathrm{IV}_2$, \S\S 7.8--7.9]{EGA4}, \cite{Mat}: \emph{quasi-excellent schemes over $\mathbb{Q}$}. Grothendieck proved that if every integral scheme finite over $X$ admits a resolution of singularities, then $X$ is quasi-excellent \cite[$\mathrm{IV}_2$, Prop.~7.9.5]{EGA4}. Both axioms of quasi-excellence enter our algorithm:
\begin{itemize}
    \item The \emph{J-2 property} (openness of the regular locus) ensures that {the reduced closure $Z=\overline{\{\nu\}}$ of a point $\nu\in X$ is regular near $\nu$. If $X$ is regular, $Z$ is then locally cut out by part of a regular system of parameters $u_1,\dots,u_r$.}
    \item {While the regular local ring $\OO_{X,p}$} may admit no non-zero derivations, its completion $\widehat{X}_p = \Spec(\widehat{\OO}_{X,p})$ has an \emph{abundance of derivations} via Cohen's structure theorem. Although $\pi_p : \widehat{X}_p \to X_p = \Spec(\OO_{X,p})$ is always regular at the closed point over $p$, controlling invariants and centers across $X_p$ via $\widehat{X}_p$ requires $\pi_p$ to be regular at all points of $\widehat{X}_p$ (the \emph{G-ring property}), ensuring that canonical centers commute with completion at generizations of $p$ {and allowing us to apply the descent argument of Section~\ref{sec:descent}.}
\end{itemize}
\begin{definition}[Quasi-Excellent Schemes {\cite[$\mathrm{IV}_2$, \S 7.8]{EGA4}, \cite{Mat}}]
\label{def:quasi_excellent}
A locally Noetherian scheme $X$ is \emph{locally quasi-excellent} (and \emph{quasi-excellent} if Noetherian) if:
\begin{enumerate}
    \item \emph{G-ring property:} For every $p \in X$, $\OO_{X,p} \to \widehat{\OO}_{X,p}$ is regular (flat with geometrically regular fibers);
    \item \emph{J-2 property:} For every finite-type $X$-scheme $Y$, the regular locus $Y_{\reg} \subseteq Y$ is open.
\end{enumerate}
If in addition $X$ is universally catenary, $X$ is \emph{locally excellent} (resp.\ \emph{excellent}).
\end{definition}

All schemes of finite type over a field, $\mathbb{Z}$, a Dedekind domain with fraction field of characteristic zero, or any complete Noetherian local ring, as well as their localizations, Henselizations, and completions, are quasi-excellent \cite[$\mathrm{IV}_2$, Scholie 7.8.3]{EGA4}. A general Noetherian quasi-excellent scheme need not be universally catenary, formally equidimensional, or of finite Krull dimension \cite{Mat}, and its local rings need not admit any non-zero derivations (cf.\ \cite{Tem08, Tem11, Tem12, Tem18, BMT11}).

\subsection{Overview of Extended Rees Centers, Cobordant Blow-Ups, and Weighted Blow-Ups}
\label{subsec:cobordant_overview}

Let $(X, E)$ be a regular quasi-excellent scheme over $\mathbb{Q}$ with an SNC divisor $E$, and let $\II \subset \OO_X$ be a coherent ideal. Given local regular parameters $x_1, \dots, x_k$ adapted to $E$ (each $x_i$ is either \emph{free} or \emph{divisorial}, cutting out a component of $E$) and rational numbers $0 < a_1 \le \dots \le a_k \in \mathbb{Q}$, let $w := \lcm(a_1, \dots, a_k) \in \mathbb{Q}_{>0}$ be their least positive common integral multiple, so that the weights $w_i := w/a_i \in \mathbb{Z}_{\ge 1}$ are coprime. Following \cite{Wlo23, Wlo}, the \emph{extended rational Rees center}
\[
\AAc_{\JJ}^{\ext} \;:=\; \OO_X\big[t^{-1/w}, \, x_1 t^{1/a_1}, \dots, x_k t^{1/a_k}\big] \;=\; \bigoplus_{a \in \frac{1}{w}\mathbb{Z}} J_a \, t^a \;\subset\; \OO_X\big[t^{\pm 1/w}\big],
\]
has graded ideals $J_a = \big(x^\alpha : \sum_{i=1}^k \alpha_i/a_i \ge a\big)$ ($J_a = \OO_X$ for $a \le 0$, forming a descending filtration $J_b \subseteq J_{b'}$ for $b' \le b$). Because $\AAc_{\JJ}^{\ext}$ is normal, its non-negative truncation is the integral closure $(-)^{\inte}$ in $\OO_X[t^{1/w}]$, defining the \emph{SNC Rees center} \cite{Wlo23, Wlo} (cf.\ \cite{ATW24, QR22}):
\[
\AAc_{\JJ} := \big(\AAc_{\JJ}^{\ext}\big)_{\ge 0} = \AAc_{\JJ}^{\ext} \cap \OO_X\big[t^{1/w}\big] = \OO_X\big[x_1 t^{1/a_1}, \dots, x_k t^{1/a_k}\big]^{\inte} = \bigoplus_{a \in \Gamma} J_a \, t^a \qquad \Big(\Gamma := \tfrac{1}{w}\mathbb{Z}_{\ge 0}\Big).
\]

{When comparing graded algebras we pass, if necessary, to a common refinement of their gradings. In particular, to include degree $1$ we may replace $w$ in the indexing group by $\lcm(w,1)$, using the same formula for $J_a$ in the additional degrees. We retain the original $w$ for the coprime weights of the cobordant blow-up.}

The center $\AAc_{\JJ}$ is \emph{admissible} for $\II$ on $X$ (resp.\ \emph{admissible at a point $p \in X$}) if $\II t \subseteq \AAc_{\JJ}$, equivalently $\II t \subseteq \AAc_{\JJ}^{\ext}$ or $\II \subseteq \JJ := J_1$ on $X$ (resp.\ in a neighborhood of $p$), assigning weight $1$ to $\II$ and weights $1/a_i$ to $x_i$ \cite{ATW24, Wlo}. Thus the degree-$1$ ideal
\[
\JJ \;=\; J_1 \;=\; \Big(x^\alpha \;\Big|\; \sum_{i=1}^k \frac{\alpha_i}{a_i} \ge 1\Big) \;{=:}\; \big(x_1^{a_1}, \dots, x_k^{a_k}\big)^{\inte}
\]
serves as a fractional monomial center (or approximation) for $\II$ in the sense of the $\mathbb{Q}$-ideals of \cite{ATW24} (cf.\ \cite{Wlo}; here $f \in (x_1^{a_1}, \dots, x_k^{a_k})^{\inte}$ means $f^n$ lies in the integral closure of $(x_1^{n a_1}, \dots, x_k^{n a_k})$ in $\OO_X$ for $n \in \mathbb{Z}_{\ge 1}$ with $n a_i \in \mathbb{Z}$).

To record boundary components, assign to each $x_i$ the symbol $\tilde{a}_i := a_i$ (if free) or $\tilde{a}_i := a_{i+}$ (if divisorial) in $\mathbb{Q}_+ = \mathbb{Q} \amalg \{a_+ \mid a \in \mathbb{Q}\}$ ($a < a_+ < b$ for $a < b$), {arranging the symbols in nondecreasing order (free before divisorial for equal $a_i$) and comparing the tuples} $\inv(\AAc_{\JJ}) := (\tilde{a}_1, \dots, \tilde{a}_k)$ lexicographically (padded with $\infty$). At each $p \in V(\II)$, the \emph{canonical invariant} $\inv_p(\II) = (\tilde{a}_1, \dots, \tilde{a}_k)$ (whose first entry $\tilde{a}_1 = \tord_p(\II)$ is the \emph{adapted order}) is the lexicographic maximum of $\inv(\widehat{\AAc})$ over all $\II\widehat{\OO}_{X,p}$-admissible SNC Rees centers $\widehat{\AAc}$ on $\widehat{X}_p = \Spec(\widehat{\OO}_{X,p})$, attained by a unique \emph{canonical formal maximal admissible center} $\widehat{\AAc}_p(\II)$ \cite{Wlo} (cf.\ \cite{ATW24}) (constructed inductively via graded maximal contact and coefficient Rees algebras in Section~\ref{sec:formal_centers}; see also \cite{ATW20a, AdSQTW26});
 its algebraic descent to $X_p = \Spec(\OO_{X,p})$, when defined, is the \emph{maximal admissible center} $\AAc_p(\II)$ over $\OO_{X,p}$.

We show in Sections~\ref{sec:descent}--\ref{sec:stratification} that $p \mapsto \inv_p(\II)$ takes finitely many values and is Zariski upper semicontinuous on $X$, inducing a stratification whose strata are locally defined by canonical algebraic centers. In particular, with its global maximum $w_{\max} = \max_{q \in X} \inv_q(\II)$ we associate a unique globally glued maximal admissible center $\AAc_{\JJ} = \AAc_{\max}(\II)$ supported on the closed maximal stratum $Z_{\max}(\II) = V(\JJ) \subseteq V(\II)$. Rescaling the grading of $\AAc_{\JJ}^{\ext}$ to $\mathbb{Z}$ by $w = \lcm(a_1, \dots, a_k)$ via $t_B := t^{1/w}$ ($t = t_B^w$, $s := t_B^{-1} = t^{-1/w}$) gives $\AAc_{\JJ}^{\ext} = \bigoplus_{m \in \mathbb{Z}} J_{m/w} \, t_B^m$ on the same underlying $\OO_X$-algebra, and setting $x'_i := x_i t_B^{w_i} = x_i s^{-w_i}$ with $w_i = w/a_i \in \mathbb{Z}_{\ge 1}$ defines the \emph{full cobordant blow-up} \cite{Wlo23, Wlo}:
\[
\sigma : B \;:=\; \Spec_X\big(\AAc_{\JJ}^{\ext}\big) \;=\; \Spec_X\big(\OO_X[t_B^{-1}, \, x_1 t_B^{w_1}, \dots, x_k t_B^{w_k}]\big) \longrightarrow X,
\]
which carries a faithful action of $\mathbb{G}_m = \Spec(\mathbb{Q}[t_B^{\pm 1}])$ ($\deg(s) = -1$, $\deg(x'_i) = w_i > 0$).

Geometrically, the center support $Z_{\max}(\II) = V(\JJ)$ represents the worst singularities of $\II$ on $X$ (where the maximal invariant $w_{\max}$ is attained), and correspondingly the \emph{vertex} $V := \operatorname{Vert}(B) = V_B(x'_1, \dots, x'_k)$ above $V(\JJ)$ represents the locus on $B$ where the controlled transform retains the same worst invariant $w_{\max}$. Removing $V$ yields the \emph{cobordant blow-up}
\[
\sigma_+ : B_+ \;:=\; B \setminus V \longrightarrow X
\]
\cite{Wlo23, Wlo}, which is covered by the $k$ $\mathbb{G}_m$-invariant regular charts $U_i = D(x'_i)$ ($1 \le i \le k$). On the other hand, the exceptional locus of $B$ is the principal divisor $D := D_{\mathrm{exc}} = V_B(s)$, and its complement is the trivial part $B_- := B \setminus D \simeq X \times \mathbb{G}_m$ (Figure~\ref{fig:cobordant-blowup}). Taking the geometric and stack-theoretic quotients of $B_+$ by $\mathbb{G}_m$ recovers both the classical weighted projective blow-up and a regular global presentation of the \emph{stack-theoretic weighted blow-up} \cite{ATW24, McQ20} (also studied in \cite{QR22}):
\[
B_+ / \mathbb{G}_m \;=\; \Proj_X(\AAc_{\JJ}) \longrightarrow X, \qquad
\mathcal{X}' \;:=\; \cProj_X(\AAc_{\JJ}) \;\simeq\; \big[B_+ / \mathbb{G}_m\big] \longrightarrow X.
\]

\begin{figure}[ht]
\centering
\begin{tikzpicture}[scale=1.08, every node/.style={font=\small}, >=Latex]

\begin{scope}[shift={(0,0)}]
\foreach \x in {-1.3, 1.3} {
  \draw[thick] (\x,-0.5) -- (\x,0.65);
  \draw[thick, ->] (\x,0.65) -- (\x,1.15);
  \draw[thick] (\x,1.15) -- (\x,1.8);
}
\draw[blue, thick, ->] (0,-0.2) -- (0,0.78);
\node[blue] at (0,0.4) {$V$ vertex};
\foreach \angle in {140, 120, 90, 60, 40}
  \draw[green!50!black, thick, ->] (0,0.8) -- ++(\angle:1.2);
\node[green!50!black] at (1.1,2.0) {$D$ exc.\ divisor};
\draw[very thick] (-1.5,-0.8) -- (1.5,-0.8);
\fill[red] (0,-0.8) circle (1.5pt);
\node[below, red] at (0,-0.8) {$V(\JJ)$ center};
\node at (0,-1.85) {$B$ full cobord.\ blow-up};
\end{scope}

\begin{scope}[shift={(3.7,0)}]
\foreach \x in {-1.3, 1.3} {
  \draw[thick] (\x,-0.5) -- (\x,0.65);
  \draw[thick, ->] (\x,0.65) -- (\x,1.15);
  \draw[thick] (\x,1.15) -- (\x,1.8);
}
\foreach \angle in {140, 120, 90, 60, 40}
  \draw[green!50!black, thick, ->] (0,0.8) -- ++(\angle:1.2);
\node[green!50!black] at (1.1,2.0) {$D$ exc.\ divisor};
\node[green!50!black, very thick, draw, circle, inner sep=1.5pt] at (0,0.8) {};
\draw[very thick] (-1.5,-0.8) -- (1.5,-0.8);
\fill[red] (0,-0.8) circle (1.5pt);
\node[below, red] at (0,-0.8) {$V(\JJ)$ center};
\node at (0,-1.85) {$B_+ = B \setminus V$ cob.\ blow-up};
\end{scope}

\begin{scope}[shift={(7.4,0)}]
\foreach \x in {-1.3, -0.9, -0.5, 0.5, 0.9, 1.3} {
  \draw[thick] (\x,-0.5) -- (\x,0.65);
  \draw[thick, ->] (\x,0.65) -- (\x,1.15);
  \draw[thick] (\x,1.15) -- (\x,1.8);
}
\draw[blue, thick, ->] (0,-0.2) -- (0,0.8) node[above right, blue] {$V$};
\draw[very thick] (-1.5,-0.8) -- (1.5,-0.8);
\fill[red] (0,-0.8) circle (1.5pt);
\node[below, red] at (0,-0.8) {$V(\JJ)$ center};
\node at (0,-1.85) {$B_- = B \setminus D \simeq X \times \mathbb{G}_m$};
\end{scope}

\end{tikzpicture}
\caption{Cobordant blow-up: the vertex $V$, the exceptional divisor $D = V(s)$, and the trivial part $B_- = B \setminus D \simeq X \times \mathbb{G}_m$ (reproduced from \cite{Wlo}).}
\label{fig:cobordant-blowup}
\end{figure}

\begin{remark}[Properties of the Cobordant Blow-Up]
\label{rem:cobordant_features}
Extending the classical extended Rees algebra $\OO_X[t^{-1}, \II t]$ of a smooth center \cite{Rees56, Eis95, HS06} to rational weighted centers, the cobordant blow-up \cite{Wlo23, Wlo} gives a regular scheme-theoretic model for stack-theoretic weighted blow-ups \cite{ATW24, QR22} with the following properties:
\begin{enumerate}
    \item \emph{Birational cobordism:} The scheme $B$  is a regular birational cobordism as in the Weak Factorization Theorem \cite{Wlo00, Wlo03, AKMW02}. The torus action connects the lower boundary $B_-/\mathbb{G}_m = (X \times \mathbb{G}_m)/\mathbb{G}_m \simeq X$ to the upper boundary $B_+/\mathbb{G}_m$ (or $[B_+/\mathbb{G}_m]$), representing the weighted blow-up via a $\mathbb{G}_m$-action.
    \item \emph{Regularity on a single affine chart:} Because $B$ is nonsingular and $B \to X$ is affine, transforms of ideals, derivations, and boundary divisors are computed on a single local chart $(s, x'_1, \dots, x'_k)$, which is also useful for foliations \cite{AdSTW25} and positive characteristic.
    \item \emph{Extension to relative Cox rings of morphisms:} The cobordant blow-up $B_+ \subset B$ extends to relative Cox rings of arbitrary proper birational morphisms $\pi : Y \to X$ of normal Noetherian schemes (and general locally monomial centers) \cite{Wlo23b}: setting $\mathcal{C}_{Y/X} := \bigoplus_{L \in \operatorname{Cl}(Y/X)} \OO_Y(L)$, the torus $T = \Spec\mathbb{Z}[\operatorname{Cl}(Y/X)]$ acts on $B_+=\Spec_Y(\mathcal{C}_{Y/X}) \to B=\Spec_X(\pi_*\mathcal{C}_{Y/X})$ so that $\pi$ is recovered via good $T$-quotients.
    \item \emph{Weighted deformation to the normal bundle:} The natural projection $B = \Spec_X(\AAc_{\JJ}^{\ext}) \to \mathbb{A}^1 = \Spec(\mathbb{Q}[t_B^{-1}])$ ($s = t_B^{-1}$) defines a regular weighted deformation to the normal bundle, extending the classical weight-$1$ extended Rees construction $\Spec_X\big(\OO_X[t^{-1}, (x_1, \dots, x_k)t]\big) \to \mathbb{A}^1$ of the regular center $Z := V(\AAc_{\JJ}) = V(x_1, \dots, x_k)$ \cite{Mat, Eis95, Ful98}: its general fibers over $\mathbb{A}^1 \setminus \{0\} = \mathbb{G}_m$ are isomorphic to $X$, while its central fiber over $s = 0$ is the weighted normal bundle
    \[
    D \;=\; V_B(s) \;=\; N_{\JJ}(X) \;:=\; \Spec_X\big(\gr_{\AAc_{\JJ}}(\OO_X)\big) \;\cong\; \mathbb{A}^k_Z,
    \]
    where $\gr_{\AAc_{\JJ}}(\OO_X) := \bigoplus_{m \ge 0} (J_{m/w}/J_{(m+1)/w})\, t_B^m = \AAc_{\JJ}^{\ext}/(s\AAc_{\JJ}^{\ext}) \cong \OO_Z[\bar{x}_1 t_B^{w_1}, \dots, \bar{x}_k t_B^{w_k}]$.
\end{enumerate}
\end{remark}

\begin{figure}[ht]
\centering
\begin{tikzpicture}[scale=1.25, yscale=-1, every node/.style={font=\small}, >=Latex]

  \draw[very thick, red!75!black] (-0.25, 4.0) -- (4.2, 4.0)
    node[above left, red!75!black] {$X$};
  \filldraw[red!75!black] (0, 4.0) circle (1.4pt)
    node[below right, red!75!black] {$V(\JJ)$ center};

  \draw[very thick, blue] (0, 0) -- (0, 3.0);
  \draw[->, thick, blue] (0, 2.2) -- (0, 1.75);
  \node[blue, below] at (0.05, 3.05) {$V$ vertex};

  \draw[very thick, ->, green!50!black] (0, 0) -- (4.2, 0);
  \node[green!50!black] at (2.25, -0.32)
    {$\pi_{\mathbb{A}^1}^{-1}(0) = D = W = N_{\JJ}(X)$};

  \draw[thick, green!50!black, dashed] (0, 2.0) -- (4.1, 2.0);
  \node[green!50!black, fill=white, inner sep=1.5pt] at (2.4, 2.28)
    {$\pi_{\mathbb{A}^1}^{-1}(s_0) \simeq X$};

  \draw[very thick] (-1.55, 0) -- (-1.55, 3.0);
  \filldraw[black] (-1.55, 0) circle (1.2pt) node[above left] {$0$};
  \filldraw[black] (-1.55, 2.0) circle (1.2pt) node[left] {$s_0$};
  \node[black, align=center, below] at (-1.75, 3.05)
    {$\mathbb{A}^1 = \Spec(\mathbb{Q}[s])$\\{\scriptsize ($s = t_B^{-1}$)}};

  \draw[->, thick] (-0.38, 0) -- (-1.15, 0);
  \draw[->, thick] (-0.38, 1.0) -- (-1.15, 1.0);
  \draw[->, thick] (-0.38, 2.0) -- (-1.15, 2.0);
  \node at (-0.76, 2.48) {\scriptsize $\pi_{\mathbb{A}^1}$};

  \draw[thick, ->] plot[domain=0.22:0.80, samples=25] (\x, {0.55/\x});
  \draw[thick]     plot[domain=0.78:3.70, samples=35] (\x, {0.55/\x});

  \draw[thick, ->] plot[domain=0.40:1.10, samples=25] (\x, {1.10/\x});
  \draw[thick]     plot[domain=1.08:3.70, samples=35] (\x, {1.10/\x});

  \draw[thick, ->] plot[domain=0.65:1.45, samples=25] (\x, {1.80/\x});
  \draw[thick]     plot[domain=1.43:3.70, samples=35] (\x, {1.80/\x});

  \node at (3.65, 1.25) {\footnotesize $\mathbb{G}_m$-orbits};

  \node at (3.25, 1.72) {\large $B$};

  \draw[->, thick, red!75!black] (1.30, 2.95) -- (0.90, 3.80);
  \node[red!75!black, align=left, anchor=west] at (1.38, 3.38)
    {$\sigma : B \to X = B /\!/ \mathbb{G}_m$\\[-1pt]
     {\scriptsize ($B_-/\mathbb{G}_m \simeq X$ along $\mathbb{G}_m$-orbits)}};

\end{tikzpicture}
\caption{Weighted deformation to the normal bundle $\pi_{\mathbb{A}^1} : B \to \mathbb{A}^1$ ($s = t_B^{-1}$): as $s \to 0$, the hyperbolic $\mathbb{G}_m$-orbits ($x'_i s^{w_i} = x_i$) stretch an infinitesimal neighborhood of $V(\JJ)$ in $\pi_{\mathbb{A}^1}^{-1}(s_0) \simeq X$ onto the weighted normal bundle $D = W = N_{\JJ}(X) \cong \mathbb{A}^k_{V(\JJ)}$ while pushing points away from $V(\JJ)$ to infinity.}
\label{fig:normal-bundle-deformation}
\end{figure}

When $V(\AAc_{\JJ}) \neq \emptyset$, $a_1 = \ord_p(\II) \in \mathbb{Z}_{\ge 1}$ gives $w = w_1 a_1 \in \mathbb{Z}_{\ge 1}$, and admissibility $\II t = \II t_B^w \subseteq \AAc_{\JJ}^{\ext}$ means $\II\OO_B \subseteq s^w\OO_B$ on $B$. This defines the \emph{controlled transform} of $\II$ (and, for a closed subscheme $Y = V(\II_Y) \subset X$, the \emph{strict transform}):
\[
\sigma^c(\II) \;:=\; s^{-w}(\II\OO_B), \qquad
\sigma_+^c(\II) \;:=\; \sigma^c(\II)\big|_{B_+} \;\subseteq\; \sigma_+^s(\II_Y) \;:=\; \bigcup_{m \ge 0} \big(\II_Y\OO_{B_+} : s^m\big).
\]
By the Resolution Principle \cite{Wlo} (Section~\ref{sec:blowups}), for every $p' \in B$ over $p \in V(\AAc_{\JJ})$ one has $\inv_{p'}(\sigma^c(\II)) \le_{\mathrm{lex}} \inv_p(\II)$, with equality holding only along the vertex $V = V_B(x'_1, \dots, x'_k)$. Removing $V$ therefore forces a strict drop on $B_+ = B \setminus V$ (and on $\mathcal{X}' = [B_+/\mathbb{G}_m]$):
\[
\max_{p' \in B_+} \inv_{p'}\big(\sigma_+^c(\II)\big) \;<_{\mathrm{lex}}\; \max_{p \in X} \inv_p(\II).
\]

\begin{example}[Examples of Decrease of the Invariant on $B_+$]
\label{ex:intro_cobordant_examples}
\leavevmode
\begin{enumerate}
    \item \emph{Brieskorn hypersurfaces \cite{Bri66}:} For $Y = V(c_1 x_1^{b_1} + \dots + c_n x_n^{b_n}) \subset \mathbb{A}^n$ ($c_i \in \mathbb{Q}^\times$, $2 \le b_1 \le \dots \le b_n$, $E = \emptyset$), the Brieskorn exponent tuple coincides with the canonical invariant $\inv_0(\II_Y) = (b_1, \dots, b_n)$, with maximal center $\AAc = \OO_{\mathbb{A}^n}[x_1 t^{1/b_1}, \dots, x_n t^{1/b_n}]^{\inte}$ ($w = \lcm(b_1, \dots, b_n)$, $w_i = w/b_i$) and monomial approximation $\JJ = (x_1^{b_1}, \dots, x_n^{b_n})^{\inte}$. On $B$, substituting $x_i = x'_i s^{w_i}$ ($x_i^{b_i} = (x'_i)^{b_i} s^w$) gives the total, controlled, and strict transforms on $B_+ = B \setminus V_B(x'_1, \dots, x'_n)$:
    \begin{align*}
    \II_Y \OO_{B_+} &\;=\; s^w \big(c_1 (x'_1)^{b_1} + \dots + c_n (x'_n)^{b_n}\big)\OO_{B_+}, \\
    \sigma_+^s(\II_Y) \;=\; \sigma_+^c(\II_Y) &\;=\; \big(c_1 (x'_1)^{b_1} + \dots + c_n (x'_n)^{b_n}\big)\OO_{B_+}.
    \end{align*}
    Since $\sigma_+^s(Y)$ is regular and transverse to $D = V(s)$ on $B_+$, this single cobordant blow-up gives an embedded resolution of $Y$ (and blowing up $\sigma_+^s(Y)$ once more, of invariant $(1)$, makes the total transform of $\II_Y$ purely monomial).

    \item \emph{Transition from divisorial to free:} Consider $f = (x_1 + x_2)^2 + x_3^7$ on $\mathbb{A}^3$ with SNC boundary $E = V(x_1 x_2)$, so $x_1, x_2$ are divisorial and $x_3$ is free. At the origin, $\ord_0(f) = 2$, and the linear part $x_1 + x_2$ lies in the span of the boundary equations $x_1, x_2$, so no free maximal contact of weight $1/2$ exists; instead $\inv_0(f) = (2_+, 2_+, 7)$ with center $\AAc = \OO_{\mathbb{A}^3}[x_1 t^{1/2}, x_2 t^{1/2}, x_3 t^{1/7}]^{\inte}$ ($w = 14$, $w_1 = w_2 = 7$, $w_3 = 2$). On $B_+$, the transformed boundary is $E_+ = V(s x'_1 x'_2)$ and
    \[
    f' \;:=\; s^{-14} f \;=\; (x'_1 + x'_2)^2 + (x'_3)^7.
    \]
    Along $V(x'_1 + x'_2, x'_3) \subset B_+$ (where $x'_1 \neq 0$ and $x'_2 = -x'_1 \neq 0$), neither $V(x'_1)$ nor $V(x'_2)$ passes through $p'$, so $u := x'_1 + x'_2$ is a \emph{free} coordinate transverse to $E_+ = V(s)$. Thus $\tord_{p'}(f')$ drops from $2_+$ to $2$, and the invariant becomes
    \[
    \inv_{p'}(f') \;=\; (2, 7) \;<_{\mathrm{lex}}\; (2_+, 2_+, 7).
    \]
    {Notice that the ordinary order remains equal to $2$. It is the passage from divisorial to free maximal contact that accounts for the strict decrease of the first symbol.}
\end{enumerate}
\end{example}

\subsection{Outline of the Method}

{We indicate how the local construction of the center, its descent and the spreading of maximal admissibility enter the proof of the main theorems.}

\begin{enumerate}[label=\textbf{(P\arabic*)}, ref=(P\arabic*)]
    \item \label{prin:functoriality} \emph{Uniqueness and Formal Calculus via the G-Ring Axiom (Sections~\ref{sec:formal_centers}--\ref{sec:abundance}):}
    On the formal completion $\widehat{X}_p = \Spec(\widehat{\OO}_{X,p})$, derivations are abundant and ensure that every $\II$-admissible center attaining $\inv_p(\II)$ contains all inductively constructed graded maximal contacts $x_i t^{1/a_i}$ and coefficient algebras. Because $\pi_p : \widehat{X}_p \to X_p$ is regular (the G-ring property), invariants pull back under completion and satisfy generization semicontinuity: $\inv_\nu(\II) \le_{\mathrm{lex}} \inv_p(\II)$ for $p \in \overline{\{\nu\}}$.

    \item \label{prin:blowups} \emph{Decrease of the Invariant on Cobordant Blow-Ups (Section~\ref{sec:blowups}):}

    On the full cobordant blow-up $B \to X$ of the maximal center, {above a point of its support,} the invariant of the controlled transform can remain unchanged only along the vertex $V = V_B(x'_1, \dots, x'_k)$. For $p$ in the center and $p'$ over $p$, removing $V$ yields $\inv_{p'}(\sigma_+^c(\II)) <_{\mathrm{lex}} \inv_p(\II)$ on $B_+ = B \setminus V$, while iterated cobordant blow-ups admit proper birational geometric quotients $B_{m+}/T_m \to X$.

    \item \label{prin:descent} \emph{Local Algebraization by Flat Descent on the Punctured Spectrum (Section~\ref{sec:descent}):}
    Working by ascending Noetherian induction from an open locus $U \subsetneq X$ to a generic point $p$ of $X \setminus U$ (so $X_p^\circ := X_p \setminus \{p\} \subseteq U$), the formal center $\widehat{\AAc}_p(\II)$ is either supported at $\{p\}$ or agrees on $\widehat{X}_p^\circ$ with the algebraic center already constructed on $X_p^\circ$. {In the latter case we take schematic closures degree by degree. Flatness of completion and descent of the remaining finite-length quotients give the algebraic center on $X_p=\Spec(\OO_{X,p})$ (Section~\ref{sec:descent}, cf.~\cite{EGA4,Tem08,Tem25b}).}

     \item \label{prin:spreading} \emph{Zariski Spreading on the Weighted Normal Bundle (Section~\ref{sec:spreading}):}
    To spread an algebraized center $\AAc = \OO_{U_0}[x_1 t^{1/a_1}, \dots, x_k t^{1/a_k}]^{\inte}$ from $\nu$ to an open neighborhood along $Z = \overline{\{\nu\}}$ without ambient derivations, we use J-2 to make $V = V(x_1, \dots, x_k) \supseteq Z$ regular and pass to the associated \emph{graded center} (without $(-)^{\inte}$),
    \[
    \gr(\AAc) = \gr_{\AAc}(\OO_{U_0}) := \bigoplus_{b \in \Gamma} (J_b / J_{>b})\, t^b
    = \AAc^{\ext} \big/ \big(t^{-1/w}\AAc^{\ext}\big)
    \cong \OO_V\big[\bar{x}_1 t^{1/a_1}, \dots, \bar{x}_k t^{1/a_k}\big],
    \]
    passing geometrically from $U_0$ to the \emph{weighted normal bundle} $W = N_{\AAc}(U_0) = \Spec_V(\OO_V[\bar{x}_1, \dots, \bar{x}_k]) \cong \mathbb{A}^k_V$ (and for $Y = V(\II) \subset U_0$, to its weighted normal cone in $W$). {For $q\in V$, identified with a point of the zero section of $W$, the key equivalence is the following (Proposition~\ref{prop:graded_maximality_embedded}).
    \[
    \begin{gathered}
    \AAc \text{ is maximal admissible for } \II \text{ at } q\\
    \Updownarrow\\
    \gr(\AAc) \text{ is graded maximal admissible for }
    \init_{\AAc}(\II) \text{ at } q .
    \end{gathered}
    \]
    It suffices, therefore, to spread the latter property along $Z$.} Along the fibers of $W \to V$, the $\OO_V$-linear partials $\partial_{\bar{x}_1}, \dots, \partial_{\bar{x}_k}$ provide global homogeneous derivations, spreading maximal admissibility to an open subset $U_\nu \cap Z$ in $k$ algebraic steps (Theorem~\ref{thm:graded_spreading}).

    \item \label{prin:termination} \emph{Global Termination and Non-Embedded Resolution (Sections~\ref{sec:stratification}--\ref{sec:non_embedded}):}

    Although $\dim X$ (and invariant lengths) may be unbounded globally, lengths above any point $\nu$ are bounded by $\dim \OO_{X,\nu} < \infty$ and the corresponding invariant values satisfy the descending chain condition; properness of $B_{m+}/T_m \to X$ spreads finite termination to an open neighborhood of $\nu$, and Noetherianity gives global termination. In the non-embedded case, although $Y$ need not embed locally into a regular scheme, its weighted normal cone $C_{\AAc_Y}(Y) = \Spec_V(\gr_{\AAc_Y}(\OO_Y))$ embeds algebraically into a regular weighted normal bundle $W \cong \mathbb{A}^r_V$ recovered from degrees $\le 1$, reducing non-embedded spreading directly to \ref{prin:spreading}, while normalization and separation into clopen components remove any formal equidimensionality assumption.
\end{enumerate}

\subsection{Main Theorems}

Throughout, all schemes and Deligne--Mumford stacks
are assumed to be quasi-excellent and Noetherian
over $\mathbb{Q}$. No restriction on their Krull
dimension is imposed.

Let $(X,E)$ be regular with an SNC divisor $E$.
A regular closed subscheme $Y\subset X$ is
\emph{transverse to $E$} if locally it is cut out
by a subset of the free parameters of a regular
system of parameters adapted to $E$.
We denote by $(Y\subset X,E)_{\reg}$ the open
locus of $Y$ where $Y$ is regular and transverse
to $E$, and set
\[
U_Y := (X\setminus Y)\cup(Y\subset X,E)_{\reg}.
\]

A sequence of $N$ cobordant blow-ups
\[
X_N \longrightarrow X_{N-1}\longrightarrow
\cdots\longrightarrow X_0=X
\]
determines a sequence of stack-theoretic weighted
blow-ups with final stack
\[
\mathcal{X}_N=[X_N/T_N],
\qquad T_N=\mathbb{G}_m^N,
\]
and a proper birational geometric quotient
$X_N/T_N\to X$.
We say that the sequence is \emph{trivial over}
an open subset $U\subseteq X$ if all its centers
are disjoint from the inverse image of $U$.
In this case $X_N\to X$ is a $T_N$-torsor over $U$
and both quotient morphisms are isomorphisms
over $U$.

\begin{theorem}[Canonical Stratification and Centers]
\label{thm:intro_stratification}
Let $\II\subseteq\OO_X$ be a coherent ideal.
\begin{enumerate}
    \item The invariant $p\mapsto\inv_p(\II)$
    is Zariski upper semicontinuous and takes
    finitely many values.

    \item If $V(\II)\neq\emptyset$, the maximal
    stratum
    \[
    Z_{\max}(\II):=
    \{p\in X\mid\inv_p(\II)=\max_X\inv(\II)\}
    \]
    is regular and carries a unique maximal
    admissible algebraic SNC Rees center
    $\AAc_{\max}(\II)$.

    \item Under any relatively affine action
    of a split torus $T$ preserving $E$ and $\II$,
    the center $\AAc_{\max}(\II)$ is $T$-invariant
    and locally generated by $T$-semi-invariant
    parameters.
\end{enumerate}
\end{theorem}

\begin{theorem}[Functorial SNC Principalization
and Embedded Resolution]
\label{thm:intro_main}
Let $(X,E)$ be as above.
\begin{enumerate}

    \item \emph{Principalization.}
    Let $\II\subseteq\OO_X$ be a coherent ideal
    nonzero at every generic point of $X$.
    The sequence of cobordant blow-ups at the
    maximal admissible centers
    $\AAc_{\max}(\II_i)$, with controlled transforms
    \[
    \II_0=\II,\qquad
    \II_{i+1}=\sigma_{i+1,+}^c(\II_i),
    \]
    is finite and trivial over $X\setminus V(\II)$.
    It terminates with $\II_N=\OO_{X_N}$.
    In particular, $\II\OO_{X_N}$ is invertible
    and monomial in the transformed SNC boundary
    $E_N$.

    \item \emph{Embedded resolution.}
    Let $Y\subset X$ be a reduced closed subscheme
    such that $Y\setminus E$ is dense in $Y$.
    The sequence of cobordant blow-ups at the
    maximal admissible centers of the ideals
    of the successive strict transforms
    \[
    Y_0=Y,\qquad
    Y_{i+1}=\sigma_{i+1,+}^s(Y_i),
    \]
    separating the resolved components in increasing
    order of codimension, is finite and trivial
    over $U_Y$.
    The final strict transform $Y_N$ is regular
    and transverse to $E_N$.

    No equidimensionality assumption on $Y$
    is required.

    \item \emph{Classical principalization and
    embedded resolution.}
    If $X$ is a scheme, the constructions in
    \textup{(1)} and \textup{(2)} induce functorial
    projective birational morphisms
    \[
    f\colon (X',E')\longrightarrow (X,E),
    \]
    with $X'$ regular and $E'$ an SNC divisor,
    satisfying, respectively,
    \begin{enumerate}
        \item[(a)] $\II\OO_{X'}$ is invertible
        and monomial in $E'$, and $f$ is an
        isomorphism over $X\setminus V(\II)$;

        \item[(b)] the strict transform $Y'\subset X'$
        is regular and transverse to $E'$, and
        $f$ is an isomorphism over $U_Y$.
    \end{enumerate}
    In both cases $E'$ contains the strict
    transform of $E$ and the exceptional divisors
    of $f$.

    \item \emph{Functoriality.}
    The above constructions commute with regular
    morphisms, up to omission of trivial steps
    in the corresponding blow-up sequences.
    In particular, they are equivariant under
    group actions preserving the data and commute
    with extensions of the ground field.
\end{enumerate}

The corresponding sequences of stack-theoretic
weighted blow-ups in \textup{(1)} and \textup{(2)}
give SNC principalization and embedded SNC
resolution on the quotient stacks.
\end{theorem}

\begin{theorem}[Functorial Non-Embedded
SNC Resolution]
\label{thm:intro_non_embedded}
Let $X$ be reduced and let
$D=(D_1,\dots,D_s)$ be a collection of effective
Cartier divisors on $X$, possibly empty.
Denote by $(X,D)_{\reg}$ the open locus where
$X$ is regular and $D$ has simple normal crossings.

\begin{enumerate}

    \item \emph{Formally equidimensional case.}
    Assume that $X$ is formally equidimensional.
    The intrinsic invariant
    \[
    p\longmapsto\widetilde{\inv}_p(X,D)
    \]
    is Zariski upper semicontinuous and takes
    finitely many values.
    Its maximal stratum carries a canonical
    intrinsic center $\AAc_{X,\max}$.

    The sequence of cobordant blow-ups at the
    successive canonical centers is finite and
    trivial over $(X,D)_{\reg}$.
    It terminates with $X_N$ regular and the
    transformed boundary $D_N$ having simple
    normal crossings.

    The corresponding sequence of stack-theoretic
    weighted blow-ups gives an SNC resolution
    of $(X,D)$.

    \item \emph{General case.}
    For any reduced scheme $X$, let
    $\nu\colon X^{\norm}\to X$ be its normalization.
    There exists a functorial projective birational
    morphism
    \[
    f\colon (X',D')
    \xrightarrow{\,g\,}(X^{\norm},\nu^*D)
    \xrightarrow{\,\nu\,}(X,D),
    \]
    where $X'$ is regular and $D'$ is an SNC
    divisor supporting
    $f^{-1}(D)\cup\operatorname{Exc}(g)$.
    The morphism $g$ is an isomorphism over
    $(X^{\norm},\nu^*D)_{\reg}$, and $f$ is an
    isomorphism over $(X,D)_{\reg}$.

\end{enumerate}

Both constructions are functorial with respect
to regular morphisms, in the sense of
Theorem~\ref{thm:intro_main}\textup{(4)}.
\end{theorem}

The classical resolutions in
Theorems~\ref{thm:intro_main}\textup{(3)} and
\ref{thm:intro_non_embedded}\textup{(2)}
are obtained from the corresponding weighted
resolutions by functorial destackification
\cite{Ber17,BR19} or locally toric resolution
\cite{Wlo22}. The latter, formulated in
\cite{Wlo22} for varieties over a field, extends
to the present setting by the same combinatorial
sequence of blow-ups.

\noindent\textbf{Acknowledgments.} Generative AI tools were used for \LaTeX{} formatting, editorial revision, reference formatting, and notation checks. The author bears sole responsibility for the paper.

\section{Rational Rees Algebras, Maximal Contact, and Coefficient Reduction}
\label{sec:formal_centers}

Let $X$ be a regular locally quasi-excellent scheme over $\mathbb{Q}$ with an SNC divisor $E$ (with ordered components), and let $\II \subset \OO_X$ be a coherent ideal ($\RR = \OO_X[\II t]$).

\subsection{Extended Rational Rees Algebras and Rees Centers Adapted to \texorpdfstring{$E$}{E}}

\begin{definition}[Extended Rational Rees Algebras and Rees Centers {\cite[\S 2.2]{Wlo}; cf.\ \cite{ATW24}}]

\label{def:rees_centers}
\leavevmode
\begin{enumerate}
    \item A \emph{rational Rees algebra} on $X$ is a finitely generated $\mathbb{Q}_{\ge 0}$-graded $\OO_X$-algebra $\RR = \bigoplus_{a \in \Gamma_{\RR}} R_a t^a \subset \OO_X[t^{1/w_{\RR}}]$ ($\Gamma_{\RR} = \frac{1}{w_{\RR}}\mathbb{Z}_{\ge 0}$, $w_{\RR} \in \mathbb{Q}_{>0}$, $R_0 = \OO_X$), with integral closure $\RR^{\inte}$ in $\OO_X[t^{1/w_{\RR}}]$. Its \emph{order} at $p \in X$ is
    \[
    \ord_p(\RR) := \min_{b \in (\Gamma_{\RR})_{>0}} \frac{\ord_p(R_b)}{b} = \min_{f_j t^{b_j}} \frac{\ord_p(f_j)}{b_j} \in \mathbb{Q}_{\ge 0} \cup \{\infty\}; \qquad \ord_p(\OO_X[\II t]) = \ord_p(\II).
    \]
    \item Given partial regular parameters $x_1, \dots, x_k \in \OO_X(U)$ on $U \subseteq X$ (or on $\widehat{X}_p = \Spec\widehat{\OO}_{X,p}$) and $0 < a_1 \le \dots \le a_k \in \mathbb{Q}$, set $w := \lcm(a_1, \dots, a_k) \in \mathbb{Q}_{>0}$ and coprime weights $w_i := w/a_i \in \mathbb{Z}_{\ge 1}$. The \emph{extended Rees center} and \emph{Rees center} are
    \begin{align*}
    \AAc_{\JJ}^{\ext} &\;:=\; \OO_U\big[t^{-1/w}, \, x_1 t^{1/a_1}, \dots, x_k t^{1/a_k}\big] \;=\; \bigoplus_{a \in \frac{1}{w}\mathbb{Z}} J_a \, t^a, \\
    \AAc_{\JJ} &\;:=\; \big(\AAc_{\JJ}^{\ext}\big)_{\ge 0} \;=\; \OO_U\big[x_1 t^{1/a_1}, \dots, x_k t^{1/a_k}\big]^{\inte} \;=\; \bigoplus_{a \in \Gamma} J_a \, t^a \qquad \Big(\Gamma := \tfrac{1}{w}\mathbb{Z}_{\ge 0}\Big),
    \end{align*}
    where $(-)^{\inte}$ is integral closure in $\OO_U[t^{1/w}]$ (or $\widehat{\OO}_{X,p}[t^{1/w}]$), $J_a = \big(x^\alpha : \sum_{i=1}^k \alpha_i/a_i \ge a\big)$ ($J_a = \OO_U$ for $a \le 0$; $J_b \subseteq J_{b'}$ for $b' \le b$), $\JJ := J_1$, and $V(\AAc_{\JJ}) = V(x_1, \dots, x_k)$ (replacing $w$ by an integer multiple refines $\Gamma$ without changing existing $J_a$). Since $1/a_1 \ge \dots \ge 1/a_k$, $\AAc_{\JJ}$ depends only on $x_i \bmod (x_1, \dots, x_{i-1})$.
    \item $\AAc_{\JJ}$ is \emph{admissible} for $\RR$ on $U$ (resp.\ \emph{admissible for $\RR$ at a point $p \in U$}) if $R_b|_U \subseteq J_b$ for all $b \in (\Gamma_{\RR})_{>0}$, i.e., $\RR|_U \subseteq \AAc_{\JJ}$, equivalently $\RR|_U \subseteq \AAc_{\JJ}^{\ext}$, in $\OO_U[t^{1/\lcm(w_{\RR}, w)}]$ (resp.\ $\RR_p \subseteq \AAc_{\JJ, p}$ in $\OO_{X,p}[t^{1/\lcm(w_{\RR}, w)}]$, i.e., inclusion holds in an open neighborhood of $p$). For $\RR = \OO_X[\II t]$, this reduces to $\II|_U t \subseteq \AAc_{\JJ} \Leftrightarrow \II|_U \subseteq J_1$ (resp.\ $\II_p t \subseteq \AAc_{\JJ, p} \Leftrightarrow \II_p \subseteq J_{1,p}$), implying $V(\AAc_{\JJ}) \subseteq V(\RR|_U)$.
\end{enumerate}
\end{definition}

\begin{definition}[The Ordered Set $\mathbb{Q}_+$ and Center Invariant {\cite[\S 2.4.4]{Wlo}; cf.\ \cite{ATW24}}]

\label{def:Q_plus}
Define $\mathbb{Q}_+ := \mathbb{Q} \amalg \{a_+ \mid a \in \mathbb{Q}\}$ with $a < a_+ < b$ whenever $a < b$ in $\mathbb{Q}$. A Rees center $\AAc_{\JJ} = \OO_U[x_1 t^{1/a_1}, \dots, x_k t^{1/a_k}]^{\inte}$ is \emph{adapted to $E$} if $(x_1, \dots, x_k)$ extends to regular parameters adapted to $E$ (each $x_i$ free or defining a component of $E$). Assign
\[
\tilde{a}_i := \begin{cases}
a_i \in \mathbb{Q} & \text{if } x_i \text{ is free}, \\
a_{i+} \in \mathbb{Q}_+ & \text{if } x_i \text{ is divisorial},
\end{cases}
\qquad (\tilde{a}_1 \le \dots \le \tilde{a}_k),
\]
and set $\inv(\AAc_{\JJ}) := (\tilde{a}_1, \dots, \tilde{a}_k) \in (\mathbb{Q}_+)^k$. Tuples in $\bigcup_{k \ge 0} (\mathbb{Q}_+)^k$ are ordered lexicographically via $(\tilde{a}_1, \dots, \tilde{a}_k) \leftrightarrow (\tilde{a}_1, \dots, \tilde{a}_k, \infty, \infty, \dots)$ ($\infty > c$ for all $c \in \mathbb{Q}_+$), so
\begin{equation}
\label{eq:lex_padding}
(\tilde{a}_1, \dots, \tilde{a}_k) >_{\mathrm{lex}} (\tilde{a}_1, \dots, \tilde{a}_k, \tilde{a}_{k+1}, \dots, \tilde{a}_r).
\end{equation}
\end{definition}

\begin{lemma}[Replacement Lemma and Invariance of Presentations {\cite[\S 2.4]{Wlo}, \cite{ATW24}}]
\label{lem:replacement}
Let $\widehat{\AAc} = \widehat{\OO}_{X,p}[x_1 t^{1/a_1}, \dots, x_k t^{1/a_k}]^{\inte}$ ($\tilde{a}_1 \le \dots \le \tilde{a}_k$) be adapted to $E$ at $p \in V(\widehat{\AAc})$.
\begin{enumerate}
    \item \emph{Parameter replacement:} If $x'_1 \in \widehat{\m}_p \setminus \widehat{\m}_p^2$ is adapted to $E$ with $x'_1 t^{1/a_1} \in \widehat{\AAc}$, then after reordering $a_1 = \dots = a_m < a_{m+1}$ and an adapted linear change in $(x_1, \dots, x_m)$,
    \[
    \widehat{\AAc} \;=\; \widehat{\OO}_{X,p}\big[x'_1 t^{1/a_1}, x_2 t^{1/a_2}, \dots, x_k t^{1/a_k}\big]^{\inte} \qquad (\tilde{a}'_1 \le \tilde{a}_1).
    \]
    Moreover, if $\AAc$ is algebraic on an open $U \ni p$ and $x'_1 \in J_{1/a_1}(U)$ has independent linear part at $p$, the equality $\AAc|_{U'} = \OO_{U'}[x'_1 t^{1/a_1}, x_2 t^{1/a_2}, \dots, x_k t^{1/a_k}]^{\inte}$ holds on a smaller open neighborhood $U' \subseteq U$ of $p$.
    \item \emph{Invariance of presentations:} Any two adapted presentations of $\widehat{\AAc}$ have the same invariant $(\tilde{a}_1, \dots, \tilde{a}_k)$.
\end{enumerate}
\end{lemma}

\begin{proof}
Since $\widehat{\AAc}_{1/a_1} \subseteq (x_1, \dots, x_m) + \widehat{\m}_p^2$, $x'_1 \bmod \widehat{\m}_p^2 \in \operatorname{span}(x_1, \dots, x_m) \bmod \widehat{\m}_p^2$. After an adapted linear change in $(x_1, \dots, x_m)$, $x'_1 = x_1 + g$ with $g \in \widehat{\AAc}_{1/a_1} \cap \widehat{\m}_p^2$ (and $\tilde{a}'_1 \le \tilde{a}_1$), so the formal automorphism $x_1 \mapsto x_1 + g$, $x_i \mapsto x_i$ ($i \ge 2$) preserves $\widehat{\AAc}$ (and if $x'_1 \in J_{1/a_1}(U)$ is algebraic, both sides agree in $\widehat{\OO}_{X,p}$, hence on an open $U' \ni p$ by faithful flatness and coherence), proving (1). Comparing two presentations in (2), $a_1 = \ord_p(\widehat{\AAc}) = a'_1$; matching $x'_1$ via (1) and restricting to $V(x'_1)$ proves invariance of $\inv$ by induction on $k$.
\end{proof}

\subsection{Canonical Invariant, Maximal Contact, and Coefficient Reduction}

\begin{definition}[Canonical Invariant, Formal and Algebraic Maximal Admissible Centers, and Maximal Contact {\cite[\S 2.4]{Wlo}; cf.\ \cite{ATW24}}]
\label{def:maximality}
Let $\RR$ be a Rees algebra on $(X, E)$ and $p \in X$ with $\widehat{\RR}_p := \RR\widehat{\OO}_{X,p}$.
\begin{enumerate}
    \item 
\emph{Canonical invariant and formal maximal admissible center at $p$:} For $p \notin V(\RR)$, set $\inv_p(\RR) := (0)$ and $\tord_p(\RR) := 0$; for $\widehat{\RR}_{>0,p} = 0$, set $\inv_p(\RR) := \emptyset = (\infty, \dots)$ and $\tord_p(\RR) := \infty$ with center $\widehat{\OO}_{X,p}$. For $p \in V(\RR)$ with $0 < \ord_p(\widehat{\RR}_p) < \infty$, define the \emph{canonical invariant}
    \[
    \inv_p(\RR) \;:=\; \max_{\mathrm{lex}} \Big\{ \inv(\widehat{\AAc}) = (\tilde{c}_1, \dots, \tilde{c}_k) \;\Big|\; \widehat{\RR}_p \subseteq \widehat{\AAc}, \;\; \widehat{\AAc} \text{ adapted to } E \text{ at } p \Big\},
    \]
    and denote the unique maximizing formal center on $\widehat{X}_p = \Spec(\widehat{\OO}_{X,p})$ (Theorem~\ref{thm:equivalence-centers}) by $\widehat{\AAc}_p(\RR)$ (or $\widehat{\AAc}_p(\II)$), called the \emph{canonical formal maximal admissible center}. An $\RR_p$-admissible Rees center $\AAc_p$ over the local ring $\OO_{X,p}$ (or $\AAc$ on an open neighborhood of $p$) satisfying $\AAc_p\widehat{\OO}_{X,p} = \widehat{\AAc}_p(\RR)$ is called the \emph{(algebraic) maximal admissible center} for $\RR$ at $p$ and denoted $\AAc_p(\RR)$ (or $\AAc_p(\II)$). The first entry of $\inv_p(\RR)$, the maximum first symbol among all $\widehat{\RR}_p$-admissible centers adapted to $E$, is the \emph{adapted order} $\tord_p(\RR) := \tilde{a}_1 \in \mathbb{Q}_+$.
    \item \emph{Graded maximal contact:} A weighted regular parameter $x_1 t^{1/a_1}$ adapted to $E$ of symbol $\tilde{a}_1 = \tord_p(\RR)$ is called a \emph{graded maximal contact} for $\RR$ at $p$ if $x_1 t^{1/a_1} \in \widehat{\AAc}$ for every $\widehat{\RR}_p$-admissible center $\widehat{\AAc}$ adapted to $E$ whose first symbol equals $\tilde{a}_1$. In particular, $x_1 t^{1/a_1} \in \widehat{\AAc}_p(\RR)$, and by Lemma \ref{lem:replacement}(1) every such center admits an adapted presentation starting with $x_1 t^{1/a_1}$.
\end{enumerate}
\end{definition}

We next state differential stability, computation of maximal contact, and admissibility reduction via the coefficient algebra for separating derivations (used for formal derivations below, abundant derivations in Section \ref{sec:abundance}, cobordant blow-ups in Section \ref{sec:blowups}, and graded derivations on $\gr_{\AAc}(\OO_U)$ in Section \ref{sec:spreading}):

\begin{lemma}[Differential Stability Under Separating Derivations {\cite[\S 3.1]{Wlo}; cf.\ \cite{ATW24}}]
\label{lem:diff_stability_rees}
Let $R$ be a regular ring over $\mathbb{Q}$ (such as $\widehat{\OO}_{X,p}$ or $\OO_X(U)$) with SNC divisor $E$, let $\AAc^{\ext} = R[t^{-1/w}, x_1 t^{1/a_1}, \dots, x_k t^{1/a_k}]$ ($0 < a_1 \le \dots \le a_k$, $\AAc = (\AAc^{\ext})_{\ge 0}$) be an extended Rees center adapted to $E$ at $p \in V(\AAc)$, and let $\DD = \sum_{i=1}^n R \partial_i \subseteq \Der_{\mathbb{Q}}(R, R)$ be generated by ordinary derivations $\partial_1, \dots, \partial_n$ separating adapted parameters $u_1, \dots, u_n$ at $p$ ($\partial_i(u_j) = \delta_{ij}$, for both free and divisorial parameters; denote by $\DD_{\mathrm{free}} \subseteq \DD$ the span of $\partial_i$ for free $u_i$).
\begin{enumerate}
    \item Since $1/a_1 \ge 1/a_j$ (so $t^{1/a_j - 1/a_1}$ is a power of $t^{-1/w} \in \AAc^{\ext}$), the shifted derivation operators satisfy on $\AAc^{\ext}$:
    \[
    \big(\DD t^{-1/a_1}\big)(\AAc^{\ext}) \;\subseteq\; \AAc^{\ext}, \qquad\text{and hence}\qquad \big(\partial^\alpha t^{-|\alpha|/a_1}\big)(\AAc^{\ext}) \;\subseteq\; \AAc^{\ext} \quad (\forall \, |\alpha| \ge 0).
    \]
    \item Consequently, if $\RR \subseteq \AAc$ has $0 < a_1 = \ord_p(\RR) < \infty$, then for every generator $f t^b \in \RR$ and $|\alpha| < b a_1$, we have $b - |\alpha|/a_1 > 0$ and $(\partial^\alpha f) t^{b - |\alpha|/a_1} \in (\AAc^{\ext})_{\ge 0} = \AAc$. In particular, for $m_1 := b a_1 = \ord_p(f) \in \mathbb{Z}_{>0}$ and $|\alpha| = m_1 - 1$, $(\partial^\alpha f) t^{1/a_1} \in \AAc$, which computes $\tord_p(\RR)$ and gives a graded maximal contact $x_1 t^{1/a_1}$:
    \begin{equation}
    \label{eq:tord_def}
    \tord_p(\RR) = \begin{cases}
    a_1 \in \mathbb{Q} & \begin{aligned}[t] &\text{if } \exists \, f t^b, \, |\alpha| = b a_1 - 1, \text{ free } u_i \\ &\text{with } \partial_{u_i}(\partial^\alpha f)(p) \neq 0 \;\; \big(x_1 := \partial^\alpha f\big), \end{aligned} \\[12pt]
    a_{1+} \in \mathbb{Q}_+ & \begin{aligned}[t] &\text{otherwise} \\ &\big(x_1 := z_j \text{ divisorial with } \partial_{z_j}(\partial^\alpha f)(p) \neq 0\big). \end{aligned}
    \end{cases}
    \end{equation}
\end{enumerate}
\end{lemma}

\begin{proof}
(1) Each shifted operator $\partial_i t^{-1/a_1}$ ($\partial_i \in \DD$) acts as a $\mathbb{Q}[t^{\pm 1/w}]$-derivation on $R[t^{\pm 1/w}]$. Because $\AAc^{\ext}$ is generated as an $R$-algebra by $t^{-1/w}$ and $x_1 t^{1/a_1}, \dots, x_k t^{1/a_k}$, it suffices by the Leibniz rule to verify stability on elements of $R$ and on these generators:
\begin{align*}
\big(\partial_i t^{-1/a_1}\big)(t^{-1/w}) &\;=\; 0, \\
\big(\partial_i t^{-1/a_1}\big)(r) &\;=\; \partial_i(r)\, t^{-1/a_1} \;=\; \partial_i(r)\,(t^{-1/w})^{w_1} \;\in\; R[t^{-1/w}] \subset \AAc^{\ext} \qquad (r \in R), \\
\big(\partial_i t^{-1/a_1}\big)(x_j t^{1/a_j}) &\;=\; \partial_i(x_j)\, t^{1/a_j - 1/a_1} \;=\; \partial_i(x_j)\,(t^{-1/w})^{(w_1 - w_j)} \;\in\; R[t^{-1/w}] \subset \AAc^{\ext},
\end{align*}
since $1/a_1 \ge 1/a_j$ implies $w_1 - w_j = w(1/a_1 - 1/a_j) \in \mathbb{Z}_{\ge 0}$. Thus $(\DD t^{-1/a_1})(\AAc^{\ext}) \subseteq \AAc^{\ext}$, and iterating gives $(\partial^\alpha t^{-|\alpha|/a_1})(\AAc^{\ext}) \subseteq \AAc^{\ext}$ for all $|\alpha| \ge 0$.

(2) Suppose $\RR \subseteq \AAc$ with $0 < a_1 = \ord_p(\RR) < \infty$. For any $f t^b \in \RR \subseteq \AAc^{\ext}$ and $|\alpha| < b a_1$, part (1) gives $(\partial^\alpha f) t^{b - |\alpha|/a_1} \in \AAc^{\ext}$ of positive degree $b - |\alpha|/a_1 > 0$, so $(\partial^\alpha f) t^{b - |\alpha|/a_1} \in (\AAc^{\ext})_{\ge 0} = \AAc$.

To determine $\tord_p(\RR)$ and graded maximal contact on $\widehat{X}_p$, let $\widehat{\AAc}$ be any adapted $\widehat{\RR}_p$-admissible center at $p$ of first symbol $\tilde{c}_1 \in \{c_1, c_{1+}\}$. Since $1/c_1 \ge 1/c_j$, we have $\widehat{\RR}_p \subseteq \widehat{\AAc} \subseteq \widehat{\OO}_{X,p}[\widehat{\m}_p t^{1/c_1}]^{\inte}$, so $\ord_p(g) \ge b c_1$ for every $g t^b \in \widehat{\RR}_p$, giving $c_1 \le \ord_p(\RR) = a_1$ (with $c_1 = a_1$ attained by $\widehat{\OO}_{X,p}[\widehat{\m}_p t^{1/a_1}]^{\inte}$).

Now assume $c_1 = a_1$. For every generator $f t^b \in \RR$ attaining $\ord_p(f)/b = a_1$ ($m_1 := b a_1 = \ord_p(f) \in \mathbb{Z}_{>0}$) and every $|\alpha| = m_1 - 1$, applying part (1) to $\widehat{\AAc}$ gives $(\partial^\alpha f) t^{1/a_1} \in \widehat{\AAc}$. Write the adapted parameters at $p$ as divisorial $z_1, \dots, z_s$ and free $u_{s+1}, \dots, u_n$:
\begin{itemize}
    \item If $\partial_{u_i}(\partial^\alpha f)(p) \neq 0$ for some $f t^b$, $|\alpha| = b a_1 - 1$, and free $u_i$, then $x_1 := \partial^\alpha f \in \widehat{\m}_p \setminus \widehat{\m}_p^2$ is a free adapted parameter satisfying $x_1 t^{1/a_1} \in \widehat{\AAc}$. By Lemma~\ref{lem:replacement}(1), $\widehat{\AAc}$ admits an adapted presentation starting with $x_1 t^{1/a_1}$, forcing $\tilde{c}_1 = a_1 < a_{1+}$; hence $\tord_p(\RR) = a_1$ with graded maximal contact $x_1 t^{1/a_1}$.
    \item 
Otherwise, $\partial_{u_i}(\partial^\alpha f)(p) = 0$ for all free $u_i$, all order-realizing $f t^b$, and all $|\alpha| = b a_1 - 1$. Then the leading homogeneous form of degree $m_1$ of every such $f$ lies in $\kappa(p)[z_1, \dots, z_s]_{m_1}$. For each generator $g t^{b'}$, every monomial of $g$ of total degree $d>b'a_1$ has $d\geq\lfloor b'a_1\rfloor+1$. Choose a rational $\varepsilon>0$ so small that
\[
 b'(a_1+\varepsilon)<\lfloor b'a_1\rfloor+1
 \qquad\text{for every generator }g t^{b'}.
\]
This is possible by finite generation. Give each divisorial parameter weight $1/a_1$ and each free parameter weight $1/(a_1+\varepsilon)$. A monomial as above has weight at least $d/(a_1+\varepsilon)>b'$, while monomials of degree $b'a_1$ involve only divisorial parameters and have weight $b'$. Hence
\[
\widehat{\OO}_{X,p}
[z_1 t^{1/a_1},\dots,z_s t^{1/a_1},
 u_{s+1}t^{1/(a_1+\varepsilon)},\dots,u_nt^{1/(a_1+\varepsilon)}]^{\inte}
\]
is $\widehat{\RR}_p$-admissible with first symbol $a_{1+}$, giving $\tord_p(\RR)=a_{1+}$. Moreover, picking $f t^b$, $|\alpha| = m_1 - 1$, and divisorial $z_j$ with $\partial_{z_j}(\partial^\alpha f)(p) \neq 0$, the element $h := \partial^\alpha f$ has linear part $\sum_{\ell=1}^s \partial_{z_\ell}(h)(p) z_\ell$ supported purely on the divisorial coordinates and satisfies $h t^{1/a_1} \in \widehat{\AAc}$. If $\widehat{\AAc}$ attains $\tilde{c}_1 = a_{1+}$, all weight-$1/a_1$ generators of $\widehat{\AAc}$ are divisorial, so $\widehat{\AAc}_{1/a_1} \bmod \widehat{\m}_p^2$ is spanned by a subset of $\{z_1, \dots, z_s\}$; since $\partial_{z_j}(h)(p) \neq 0$, this forces $z_j \in \widehat{\AAc}_{1/a_1} \bmod \widehat{\m}_p^2$ and hence $z_j t^{1/a_1} \in \widehat{\AAc}$. Thus $x_1 t^{1/a_1} := z_j t^{1/a_1}$ is a graded maximal contact for $\RR$ at $p$.
\end{itemize}
\end{proof}

\begin{definition}[Coefficient Rees Algebra With Respect to $(x_1, \partial_1)$ {\cite[\S 3.1]{Wlo}; cf.\ \cite{ ATW24}}]
\label{def:coeff_rees}
Let $x_1$ be a regular parameter adapted to $E$ ($H_1 := V(x_1)$ with induced boundary $E|_{H_1}$), and let $\partial_1$ be a derivation satisfying $\partial_1(x_1) = 1$ (including when $x_1$ is divisorial). For any Rees algebra $\RR$ generated by $\{f_j t^{b_j}\}$, the \emph{coefficient Rees algebra of $\RR$ on $H_1$ with respect to $(x_1 t^{1/a_1}, \partial_1)$} is
\begin{equation}
\label{eq:coeff_rees}
\CC_{x_1 t^{1/a_1}, \partial_1}(\RR) := \OO_{H_1}\!\left[ c_{j,\ell} \, t^{\,b_j - \ell/a_1} \;\big|\; f_j t^{b_j} \text{ a generator},\; 0 \le \ell < b_j a_1 \right],
\end{equation}
where $c_{j,\ell} := \left.\frac{1}{\ell!}\partial_1^\ell(f_j)\right|_{H_1}$ (written $\CC_{x_1 t^{1/a_1}}(\RR)$ when $\partial_1 = \partial_{x_1}$ is clear from context).
\end{definition}

\begin{lemma}[Admissibility Reduction via the Coefficient Algebra {\cite[Lem.~3.1.10]{Wlo}}]
\label{lem:coef_admissibility}
Let $\RR = R[f_j t^{b_j}]$ be a Rees algebra of adapted order $\tilde{a}_1 = \tord_p(\RR) \in \{a_1, a_{1+}\}$ ($0 < a_1 = \ord_p(\RR) < \infty$) with adapted graded maximal contact $x_1 t^{1/a_1}$ of symbol $\tilde{a}_1$, let $\AAc = R[x_1 t^{1/a_1}, x_2 t^{1/a_2}, \dots, x_k t^{1/a_k}]^{\inte}$ ($\tilde{a}_1 \le \tilde{a}_2 \le \dots \le \tilde{a}_k$) be an adapted Rees center on $R$ (formal, local, or affine around $H_1 := V(x_1)$), and let $\partial_1 \in \Der_{\mathbb{Q}}(R, R)$ be any derivation satisfying $\partial_1(x_1) = 1$. Then (on a smaller open neighborhood of $H_1$ in the affine case):
\begin{equation}
\label{eq:universal_coef_equiv}
\RR \subseteq \AAc \quad\Longleftrightarrow\quad \CC_{x_1 t^{1/a_1}, \partial_1}(\RR) \subseteq \AAc\big|_{H_1} = (R/(x_1))\big[x_2|_{H_1} t^{1/a_2}, \dots, x_k|_{H_1} t^{1/a_k}\big]^{\inte},
\end{equation}
where $\AAc|_{H_1}$ has invariant $(\tilde{a}_2, \dots, \tilde{a}_k)$ adapted to $E|_{H_1}$ (with $(-)^{\inte}$ taken in $(R/(x_1))[t^{1/w'}]$ for $w' = \lcm(w_{\RR}, a_1, \dots, a_k)$).
Moreover, let $\widehat{\partial}_1$ denote the continuous extension of $\partial_1$ to the $(x_1)$-adic completion $\widehat{R}^{(x_1)}$. Under the Taylor splitting determined by $\widehat{\partial}_1$, reduction modulo $x_1$ identifies $\ker\widehat{\partial}_1$ with $R/(x_1)$ (Matsumura \cite[Thm.~30.1]{Mat}), and we have
\[
\widehat{R}^{(x_1)} \;\cong\; (R/(x_1))[[x_1]], \qquad
\widehat{\AAc}^{(x_1)} \;=\; \widehat{R}^{(x_1)}\big[x_1 t^{1/a_1}, \, \AAc|_{H_1}\big]^{\inte}.
\]
\end{lemma}

\begin{proof}
($\Rightarrow$) Assume $\RR \subseteq \AAc$. Since $\tilde{a}_1 \le \tilde{a}_2 \le \dots \le \tilde{a}_k$ implies $a_1 \le a_2 \le \dots \le a_k$, Lemma~\ref{lem:diff_stability_rees}(1)--(2) gives for every generator $f_j t^{b_j} \in \RR$ and $0 \le \ell < b_j a_1$:
\[
\frac{1}{\ell!}\big(\partial_1 t^{-1/a_1}\big)^\ell(f_j t^{b_j}) \;=\; \frac{1}{\ell!}\partial_1^\ell(f_j) \, t^{b_j - \ell/a_1} \;\in\; \big(\AAc^{\ext}\big)_{\ge 0} \;=\; \AAc.
\]
Restricting to $H_1 = V(x_1)$ gives $c_{j,\ell} t^{b_j - \ell/a_1} \in \AAc|_{H_1}$ for all $j$ and $0 \le \ell < b_j a_1$, hence $\CC_{x_1 t^{1/a_1}, \partial_1}(\RR) \subseteq \AAc|_{H_1}$.

($\Leftarrow$) Conversely, assume $\CC_{x_1 t^{1/a_1}, \partial_1}(\RR) \subseteq \AAc|_{H_1}$. Fix any prime $\q \in H_1 = V(x_1)$. Since $\partial_1(x_1) = 1$ and $\mathbb{Q} \subseteq R_\q$, the $(x_1)$-adic completion of $R_\q$ admits the Taylor splitting $\widehat{R_\q}^{(x_1)} \cong (R_\q/(x_1))[[x_1]]$ with $\ker(\partial_1) = R_\q/(x_1)$ (Matsumura \cite[Thm.~30.1]{Mat}). Because $(x_1, \dots, x_k)$ is adapted to $E$, $x_2|_{H_1}, \dots, x_k|_{H_1}$ are adapted to $E|_{H_1}$ with symbols $(\tilde{a}_2, \dots, \tilde{a}_k)$. Writing $x_i = \bar{x}_i + x_1 g_i$ with $\bar{x}_i := x_i|_{H_1} \in \ker(\partial_1)$ ($i \ge 2$) and using $1/a_1 \ge 1/a_i$ (so $x_1 t^{1/a_i} \in \widehat{J}_{\q, 1/a_1}^{(x_1)} t^{1/a_i} \subseteq \widehat{\AAc_\q}^{(x_1)}$), we obtain
\[
\widehat{\AAc_\q}^{(x_1)} \;=\; \widehat{R_\q}^{(x_1)}\big[x_1 t^{1/a_1}, \, \AAc|_{H_1}\big]^{\inte} \;=\; \bigoplus_{b \in \Gamma} \widehat{J}_{\q, b}^{(x_1)} \, t^b.
\]
Set $m_j := \lceil b_j a_1 \rceil \in \mathbb{Z}_{>0}$. Expanding $f_j$ in powers of $x_1$ via $\partial_1$ up to order $m_j$ gives
\[
f_j t^{b_j} \;=\; \sum_{0 \le \ell < b_j a_1} \big(c_{j,\ell} \, t^{b_j - \ell/a_1}\big)\big(x_1 t^{1/a_1}\big)^\ell \;+\; x_1^{m_j} h_j \, t^{b_j} \qquad \big(h_j \in \widehat{R_\q}^{(x_1)}\big).
\]
In the sum, each $c_{j,\ell} t^{b_j - \ell/a_1} \in \CC_{x_1 t^{1/a_1}, \partial_1}(\RR) \subseteq \AAc|_{H_1} \subseteq \widehat{\AAc_\q}^{(x_1)}$ and $x_1 t^{1/a_1} \in \widehat{\AAc_\q}^{(x_1)}$. For the remainder term, $m_j / a_1 \ge b_j$ gives
\[
x_1^{m_j} h_j \;\in\; \widehat{J}_{\q, \, m_j/a_1}^{(x_1)} \;\subseteq\; \widehat{J}_{\q, \, b_j}^{(x_1)},
\]
so $x_1^{m_j} h_j t^{b_j} \in \widehat{\AAc_\q}^{(x_1)}$ as well. Thus $f_j t^{b_j} \in \widehat{\AAc_\q}^{(x_1)}$, and faithful flatness of $R_\q \to \widehat{R_\q}^{(x_1)}$ yields $f_j t^{b_j} \in \AAc_\q$ for all $\q \in H_1$ (hence $\RR \subseteq \AAc$ after shrinking around $H_1$ in the affine case).
\end{proof}

\begin{definition}[Inductive Construction of the Canonical Center {\cite[\S 3.1]{Wlo}}]
\label{def:inductive}
In $\widehat{\OO}_{X,p} = K[[u_1, \dots, u_r]]$ (or on an open $U \ni p$ whenever separating derivations exist), given $\RR$ with $0 < a_1 = \ord_p(\RR) < \infty$:
\begin{enumerate}
    \item Choose a graded maximal contact $x_1 t^{1/a_1}$ of symbol $\tilde{a}_1 = \tord_p(\RR)$ via \eqref{eq:tord_def}.
    \item Form $\RR_2 := \CC_{x_1 t^{1/a_1}, \partial_1}(\RR)$ on $H_1 = V(x_1)$ for a derivation $\partial_1$ satisfying $\partial_1(x_1) = 1$.
    \item Repeat on $H_1$ until $\RR_{k+1, >0} = 0$, lifting the resulting parameters to obtain $(\tilde{a}_1, \dots, \tilde{a}_k)$ and $\widehat{\AAc}_p = \widehat{\OO}_{X,p}[x_1 t^{1/a_1}, \dots, x_k t^{1/a_k}]^{\inte}$.
\end{enumerate}
\end{definition}

\begin{theorem}[Uniqueness and Functoriality of Centers {\cite[\S\S 3.2--3.3]{Wlo}}]
\label{thm:equivalence-centers}
\leavevmode
\begin{enumerate}
    \item Regardless of the choices of separating derivations $\partial_i$, maximal contacts $x_i$, and $\partial_1$ in Definition~\ref{def:inductive}, $\widehat{\AAc}_p$ coincides with the unique formal maximal admissible center $\widehat{\AAc}_p(\RR)$ of Definition~\ref{def:maximality}, satisfying for any maximal contact $x_1 t^{1/a_1}$ and any derivation $\partial_1$ with $\partial_1(x_1) = 1$:
    \begin{equation}
    \label{eq:inductive_inv_formula}
    \inv_p(\RR) = \Bigl(\tord_p(\RR), \; \inv_p\bigl(\CC_{x_1 t^{1/a_1}, \partial_1}(\widehat{\RR}_p)\bigr)\Bigr) = (\tilde{a}_1, \dots, \tilde{a}_k).
    \end{equation}
    \item For any regular morphism
$g : (X', E') \to (X, E)$ with $E' = g^{-1}(E)$
and $p' \in g^{-1}(p)$, setting
$\RR' := \RR\OO_{X'}$,  we have $\tord_{p'}(\RR') = \tord_p(\RR)$, $\inv_{p'}(\RR') = \inv_p(\RR)$, and for $\widehat{\AAc}_p(\RR) = \widehat{\OO}_{X,p}[x_1 t^{1/a_1}, \dots, x_k t^{1/a_k}]^{\inte}$:
    \[
    \widehat{\AAc}_{p'}(\RR') \;=\; \widehat{\AAc}_p(\RR)\widehat{\OO}_{X', p'} \;=\; \widehat{\OO}_{X', p'}\big[x_1 t^{1/a_1}, \dots, x_k t^{1/a_k}\big]^{\inte} \;\subset\; \widehat{\OO}_{X', p'}\big[t^{1/w}\big].
    \]
\end{enumerate}
\end{theorem}

\begin{proof}
Induct on $r = \dim \widehat{\OO}_{X,p}$ for (1), assuming $0 < a_1 = \ord_p(\widehat{\RR}_p) < \infty$. By Lemma~\ref{lem:diff_stability_rees}(2) and Lemma~\ref{lem:replacement}(1), $\tilde{a}_1 = \tord_p(\RR)$ is the largest attainable first symbol, $x_1 t^{1/a_1}$ is a graded maximal contact contained in every $\widehat{\RR}_p$-admissible center $\widehat{\AAc}$ attaining first symbol $\tilde{a}_1$, and $\widehat{\AAc} = \widehat{\OO}_{X,p}[x_1 t^{1/a_1}, x_2 t^{1/a_2}, \dots, x_k t^{1/a_k}]^{\inte}$. Under the splitting $\widehat{\OO}_{X,p} = \widehat{\OO}_{H_1,p}[[x_1]]$ given by $\partial_1$, Lemma~\ref{lem:coef_admissibility} gives
\[
\widehat{\RR}_p \;\subseteq\; \widehat{\OO}_{X,p}\!\left[x_1 t^{1/a_1}, \, \CC_{x_1 t^{1/a_1}, \partial_1}(\widehat{\RR}_p)\right]^{\inte} \;\subseteq\; \widehat{\OO}_{X,p}\!\left[x_1 t^{1/a_1}, \, \widehat{\AAc}\big|_{H_1}\right]^{\inte} \;=\; \widehat{\AAc}.
\]
Induction on $H_1$ gives $\widehat{\AAc}|_{H_1} = \widehat{\AAc}_p(\CC_{x_1 t^{1/a_1}, \partial_1}(\widehat{\RR}_p))$, hence $\widehat{\AAc} = \widehat{\AAc}_p(\RR)$ and \eqref{eq:inductive_inv_formula}. Part (2) follows from (1) since completion of a regular morphism extends the residue field and adjoins independent parameters annihilated by $\partial_{u_i}$ \cite[Thm.~3.2.5]{Wlo}.
\end{proof}

\section{Abundance of Derivations and Generization Semicontinuity}
\label{sec:abundance}

Let $X$ be a regular Noetherian scheme over $\mathbb{Q}$ with derivation sheaf $\DD := \Der_X = \Der_{\mathbb{Q}}(\OO_X, \OO_X)$. When $X$ has an abundance of derivations, Lemma \ref{lem:diff_stability_rees} and Lemma \ref{lem:coef_admissibility} apply on Zariski open subsets $U \subseteq X$ using local algebraic derivations $\partial_1, \dots, \partial_n \in \Der_X(U)$.

\begin{definition}[Abundance of Derivations {\cite[Thm.~30.6]{Mat}, \cite[\S 3.1.2]{Tem25a}}]
\label{def:abundance_derivations}
An $\OO_X$-submodule $\FF \subseteq \Der_X$ is \emph{separating} at $p \in X$ if $\FF_p \to (\m_p/\m_p^2)^*$, $\partial \mapsto (\bar{f} \mapsto \partial(f)(p))$, is surjective. We say $X$ has an \emph{abundance of derivations} if $\Der_X$ is separating at every $p \in X$.
\end{definition}

\begin{lemma}[Local Dual Basis {\cite[Thm.~30.6]{Mat}, \cite[Lem.~3.1.3]{Tem25a}}]
\label{lem:dual_derivations}
Let $t_1, \dots, t_n \in \OO_{X,p}$ be regular parameters and $\FF \subseteq \Der_X$. Then $\FF$ is separating at $p$ if and only if, after shrinking to an affine open neighborhood $U \ni p$, there exist $\partial_1, \dots, \partial_n \in \FF(U)$ with $\partial_i(t_j) = \delta_{ij}$ on $U$. In particular, $\FF_U := \bigoplus_{i=1}^n \OO_U \partial_i$ is free of rank $n$.
\end{lemma}
\begin{proof}
If $\delta_i(t_j) \equiv \delta_{ij} \pmod{\m_p}$, then $M = (\delta_i(t_j))$ is invertible on an affine open $U \ni p$, and setting $(\partial_1, \dots, \partial_n)^T := M^{-1}(\delta_1, \dots, \delta_n)^T$ gives $\partial_i(t_j) = \delta_{ij}$ on $U$.
\end{proof}

\begin{lemma}[Finite-Type Schemes and Completions {\cite[Thm.~30.8]{Mat}, \cite[Lem.~3.1.6]{Tem25a}}]
\label{lem:finite_type_derivations}
\leavevmode
\begin{enumerate}
    \item If $X$ has an abundance of derivations, so does every regular finite-type $X$-scheme $Y$.
    \item For any regular local ring $(R, \m)$ over $\mathbb{Q}$, its $\m$-adic completion $\widehat{X} = \Spec(\widehat{R})$, and hence every regular scheme of finite type over $\widehat{X}$, has an abundance of derivations.
\end{enumerate}
\end{lemma}

\begin{proof}
(1) Locally, $Y$ is a regular closed subscheme of an open subscheme of $\mathbb{A}^m_X$ (with $X = \Spec A$). For $\mathbb{A}^1_X = \Spec(A[s])$, extend $\Der_{\mathbb{Q}}(A, A)$ by $\partial(s) = 0$ and adjoin $\partial_s := \partial/\partial s$. Let $z \in \mathbb{A}^1_X$ lie over $x \in X$, with parameters $t_1, \dots, t_n \in \OO_{X,x}$ separated at $x$ by $\partial_1, \dots, \partial_n$ ($\partial_i(t_j) = \delta_{ij}$). At the generic point of $\mathbb{A}^1_{\kappa(x)}$, the images of $t_1, \dots, t_n$ generate $\m_z$; at a closed point of $\mathbb{A}^1_{\kappa(x)}$, lifting its monic irreducible polynomial $\bar{F}(s) \in \kappa(x)[s]$ to a monic polynomial $F(s) \in \OO_{X,x}[s]$ gives regular parameters $(t'_1, \dots, t'_n, t'_{n+1}) := (t_1, \dots, t_n, F(s))$ at $z$ with $\partial_s(F)(z) \neq 0$ ($\operatorname{char}\kappa(x) = 0$). On a neighborhood of $z$ where $\partial_s(F)$ is invertible, set
\[
\partial'_i \;:=\; \partial_i - \partial_i(F)\,\partial_s(F)^{-1}\partial_s \quad (1 \le i \le n), \qquad
\partial'_{n+1} \;:=\; \partial_s(F)^{-1}\partial_s.
\]
Then $\partial'_i(t'_j) = \delta_{ij}$ ($1 \le i, j \le n+1$) at $z$. By induction on $m$, $\mathbb{A}^m_X$ has an abundance of derivations; if $Y \subset \mathbb{A}^m_X$ is locally cut out around $y \in Y$ by $x_1, \dots, x_c$ inside parameters $x_1, \dots, x_d$ with dual derivations $\partial_1, \dots, \partial_d$ (Lemma~\ref{lem:dual_derivations}), then $\partial_{c+1}, \dots, \partial_d$ preserve $(x_1, \dots, x_c)$ and separate $\bar{x}_{c+1}, \dots, \bar{x}_d$ at $y$.

(2) By Cohen's structure theorem (\cite[Thm.~29.7]{Mat}), $\widehat{R} \cong K[[t_1, \dots, t_n]]$ ($\operatorname{char} K = 0$), and $F := \bigoplus_{i=1}^n \widehat{R}\partial_{t_i} \subseteq \Der_{\mathbb{Q}}(\widehat{R}, \widehat{R})$. For $Q \in \Spec(\widehat{R})$ of height $h \ge 1$, we find $g_1, \dots, g_h \in Q$ and $D_1, \dots, D_h \in F$ with $\det(D_i(g_j)) \notin Q$ by induction on $n$ (following \cite[Thm.~30.8]{Mat}). Pick $0 \neq f \in Q$; after a $K$-linear change in $(t_1, \dots, t_n)$, Weierstrass preparation gives $f = u P(t_n)$ with $u \in \widehat{R}^\times$ and Weierstrass polynomial $P \in R'[t_n] \cap Q$ over $R' := K[[t_1, \dots, t_{n-1}]]$. Since $R'[t_n]/(P) \cong \widehat{R}/(P)$ is finite free over $R'$, $Q' := Q \cap R'$ is prime of height $h - 1$ if $h \ge 2$ (and if $h = 1$ with $Q' = (0)$, set $\Delta' := 1$ with the empty set of $g_j, D_j$). In the inductive case, induction gives $g_1, \dots, g_{h-1} \in Q'$ and $D_1, \dots, D_{h-1} \in \bigoplus_{i=1}^{n-1} R'\partial_{t_i}$ with $\Delta' := \det(D_i(g_j)) \notin Q'$. Choosing $G \in Q \cap R'[t_n]$ generating the prime image of $Q \cap R'[t_n]$ in $\Frac(R'/Q')[t_n]$ (non-zero as it contains $\bar{P}$), separability gives $\partial_{t_n}(G) \notin Q$; since $\partial_{t_n}(g_j) = 0$ and $D_i(t_n) = 0$ for $i \le h - 1$, the Jacobian matrix of $(g_1, \dots, g_{h-1}, G)$ against $(D_1, \dots, D_{h-1}, \partial_{t_n})$ is block upper-triangular with diagonal blocks $(D_i(g_j))$ and $(\partial_{t_n}(G))$, hence determinant $\Delta' \cdot \partial_{t_n}(G) \notin Q$. Part (1) concludes.
\end{proof}

\begin{lemma}[Upper Semicontinuity of $\tord$ and Maximal Contact Containment {\cite[\S 3.4]{Wlo}}]
\label{lem:tord_maximal_contact}
Let $(X, E)$ be regular Noetherian over $\mathbb{Q}$ with an abundance of derivations, and let $p \in V(\RR)$ satisfy $0 < a_1 = \ord_p(\RR) < \infty$ and $\tilde{a}_1 := \tord_p(\RR) \in \{a_1, a_{1+}\}$. On an affine open $U \ni p$, Lemma \ref{lem:diff_stability_rees}(2) applied at $p$ produces an adapted maximal contact $x_1 \in \OO_X(U)$ and $\partial_1 \in \Der_X(U)$ ($\partial_1(x_1) = 1$) such that $\tord_q(\RR) \le \tilde{a}_1$ is upper semicontinuous on $U$,
\begin{equation}
\label{eq:tord_locus_containment}
\big\{ q \in U \;\big|\; \tord_q(\RR) = \tilde{a}_1 \big\} \;\subseteq\; H_1 := V(x_1),
\end{equation}
and for all $q \in U$ with $\tord_q(\RR) = \tilde{a}_1$, $x_1 t^{1/a_1}$ is a graded maximal contact at $q$ satisfying $\inv_q(\RR) = \bigl(\tilde{a}_1, \inv_q(\CC_{x_1 t^{1/a_1}, \partial_1}(\RR))\bigr)$ by \eqref{eq:inductive_inv_formula}.
\end{lemma}

\begin{proof}
By Lemma~\ref{lem:dual_derivations}, choose an affine open neighborhood $U_0 \ni p$ with adapted parameters $u_1, \dots, u_n \in \OO_X(U_0)$ at $p$ (removing any components of $E$ not passing through $p$, so each divisorial $u_j = z_j$ defines a component of $E|_{U_0}$ and every remaining $u_i$ is free on $U_0$) and separating derivations $\partial_{u_1}, \dots, \partial_{u_n} \in \Der_X(U_0)$  such that $\partial_{u_i}(u_j) = \delta_{ij}$ on  $U_0$.

Since $a_1 = \ord_p(\RR)$, some homogeneous generator $f t^b$ of $\RR$ attains $\ord_p(f) = m_1 := b a_1 \in \mathbb{Z}_{>0}$, so there exist a multi-index $\alpha$ with $|\alpha| = m_1 - 1$ and an index $i_0 \in \{1, \dots, n\}$ such that $\partial_{u_{i_0}}(\partial_u^\alpha f)(p) \neq 0$ (choosing $u_{i_0}$ free when $\tilde{a}_1 = a_1$, and divisorial $u_{i_0} = z_j$ when $\tilde{a}_1 = a_{1+}$). 

Shrink $U_0$ to a principal affine open neighborhood $U \subseteq U_0$ of $p$ on which $\partial_{u_{i_0}}(\partial_u^\alpha f) \in \OO_X(U)^\times$ is invertible; then $\ord_q(f) \le m_1$ and $\ord_q(\RR) \le \ord_q(f)/b \le m_1/b = a_1$ for all $q \in U$.

Let $\{f_\lambda t^{b_\lambda}\}_{\lambda=1}^s$ generate $\RR|_U$. For $c\in\mathbb{Q}_{\ge 0}$ and $q\in U$, the abundance of derivations gives
\[
\ord_q(\RR)\ge c \quad\Longleftrightarrow\quad
(\delta_1\cdots\delta_j f_\lambda)(q)=0
\quad (1\le\lambda\le s,\;0\le j<b_\lambda c),
\]
for all local derivations $\delta_i$ defined near $q$, the empty composition being the identity. Indeed, each derivation lowers the order by at most one, and at $q$ we may choose derivations dual to a regular system of parameters by Lemma~\ref{lem:dual_derivations}. Thus $Z_{\ge c}:=\{q\in U\mid\ord_q(\RR)\ge c\}$ is closed in $U$, since nonvanishing of any such derivative persists on a neighborhood. In particular, $Z_{a_1}=Z_{\ge a_1}$ is closed.

On $Z_{\ge c}$, for $c>0$, the condition $\tord_q(\RR)\ge c_+$ is given by the additional vanishing
\[
 (\delta\delta_1\cdots\delta_j f_\lambda)(q)=0
 \qquad (j=b_\lambda c-1\in\mathbb Z_{\ge 0}),
\]
where $\delta$ ranges over local derivations preserving the ideals of the components of $E$. Indeed, at $q$ their values span the tangent directions annihilating the local boundary equations, as one sees by choosing dual derivations for adapted parameters. The assertion follows from \eqref{eq:tord_def}. This again gives a closed locus, proving upper semicontinuity of $\tord$.

Now set $h := \partial_u^\alpha f \in \OO_X(U)$. At every $q \in Z_{a_1}$, we have $\ord_q(f) = m_1$, so $h(q) = 0$; hence $Z_{a_1} \subseteq V(h)$. We distinguish the two cases for $\tilde{a}_1 = \tord_p(\RR)$:
\begin{enumerate}
    \item \emph{Free case ($\tilde{a}_1 = a_1$):} Here $u_{i_0}$ is free and $\partial_{u_{i_0}}(h) \in \OO_X(U)^\times$. Setting $x_1 := h$ and $\partial_1 := \partial_{u_{i_0}}(x_1)^{-1}\partial_{u_{i_0}} \in \Der_X(U)$ gives $\partial_1(x_1) = 1$, and $x_1$ is transverse to $E|_U$ (since $\partial_{u_{i_0}}$ annihilates the divisorial coordinates $z_j$ while $\partial_{u_{i_0}}(x_1)$ is a unit). For every $q \in Z_{a_1}$, we have $q \in V(x_1) = H_1$, and Lemma~\ref{lem:diff_stability_rees}(2) shows that $\tord_q(\RR) = a_1$ with free graded maximal contact $x_1 t^{1/a_1}$ (whereas $\ord_q(\RR) < a_1$, so $\tord_q(\RR) < a_1$, for $q \in U \setminus Z_{a_1}$). Thus $\tord_q(\RR) \le a_1$ on $U$ and $\{q \in U \mid \tord_q(\RR) = a_1\} = Z_{a_1} \subseteq H_1$.

    \item \emph{Divisorial case ($\tilde{a}_1 = a_{1+}$):} Here $\ord_q(\RR) \le a_1$ already implies $\tord_q(\RR) \le a_{1+}$ on $U$, and $u_{i_0} = z_j$ is divisorial with $\partial_{z_j}(h) \in \OO_X(U)^\times$. Set $x_1 := z_j$ and $\partial_1 := \partial_{z_j} \in \Der_X(U)$, so $\partial_1(x_1) = 1$ and $H_1 = V(x_1)$ is a component of $E|_U$. If $q \in Z_{a_1} \setminus H_1$, then $x_1(q) \neq 0$, so $V(x_1)$ does not pass through $q$; hence $x_1 - x_1(q)$ is a \emph{free} parameter at $q$ with $\partial_{x_1}(h)(q) \neq 0$ and $h(q) = 0$, making $h$ a free maximal contact at $q$ by Lemma~\ref{lem:diff_stability_rees}(2) and forcing $\tord_q(\RR) = a_1 < a_{1+}$. Therefore $\tord_q(\RR) = a_{1+}$ implies $q \in Z_{a_1} \cap H_1 \subseteq H_1$, and at every such $q$, Lemma~\ref{lem:diff_stability_rees}(2) shows that $x_1 t^{1/a_1}$ is a divisorial graded maximal contact since $\partial_{x_1}(h)(q) \neq 0$.
\end{enumerate}
Finally, at every $q \in U$ with $\tord_q(\RR) = \tilde{a}_1$, $\partial_1$ extends continuously to $\widehat{\OO}_{X,q}$ with $\partial_1(x_1) = 1$ and $\CC_{x_1 t^{1/a_1}, \partial_1}(\RR)\widehat{\OO}_{H_1, q} = \CC_{x_1 t^{1/a_1}, \partial_1}(\widehat{\RR}_q)$, so Theorem~\ref{thm:equivalence-centers}(1) gives \eqref{eq:inductive_inv_formula}.
\end{proof}

\begin{theorem}[Canonical Stratification under Abundance of Derivations]
\label{thm:abundance_centers}
If $(X, E)$ has an abundance of derivations and $\II \subset \OO_X$ is coherent, then around every $p \in V(\II)$ ($\inv_p(\II) = (\tilde{a}_1, \dots, \tilde{a}_k)$) there is an affine open $U \ni p$ carrying an $\II|_U$-admissible SNC center $\AAc_U = \OO_U[x_1 t^{1/a_1}, \dots, x_k t^{1/a_k}]^{\inte}$ such that $\inv_q(\II) \le_{\mathrm{lex}} \inv_p(\II)$ on $U$ with equality precisely on $V(\AAc_U)$, where $\AAc_U\widehat{\OO}_{X,q} = \widehat{\AAc}_q(\II)$. Consequently, $\inv$ is Zariski upper semicontinuous and takes finitely many values on $X$, and $\AAc_{\max}(\II)$ glues on $Z_{\max}(\II)$.
\end{theorem}

\begin{proof}

We prove the local assertion for an arbitrary coherent Rees algebra $\RR$ on $(X, E)$ by induction on $\dim \OO_{X,p}$ (the case $\RR = \OO_X[\II t]$ giving the statement for $\II$). If $\RR_{>0,p} = 0$, then $\RR_{>0}|_U = 0$ on an affine open neighborhood $U \ni p$, so $\inv_q(\RR) = \emptyset = \inv_p(\RR)$ and $\AAc_U = \OO_U$ ($k = 0$, $V(\AAc_U) = U$) on $U$.

Assume $0 < a_1 = \ord_p(\RR) < \infty$ with $\tilde{a}_1 = \tord_p(\RR)$. By Lemma~\ref{lem:tord_maximal_contact}, on an affine open neighborhood $U_0 \ni p$ there exist an adapted parameter $x_1 \in \OO_X(U_0)$ and a derivation $\partial_1 \in \Der_X(U_0)$ with $\partial_1(x_1) = 1$ such that $\tord_q(\RR) \le \tilde{a}_1$ for all $q \in U_0$, $\{q \in U_0 \mid \tord_q(\RR) = \tilde{a}_1\} \subseteq H_1 := V(x_1)$, and $\inv_q(\RR) = (\tilde{a}_1, \inv_q(\RR_2))$ at every point $q \in H_1$ with $\tord_q(\RR) = \tilde{a}_1$, where $\RR_2 := \CC_{x_1 t^{1/a_1}, \partial_1}(\RR)$ on $(H_1, E|_{H_1})$. Shrinking $U_0$ around $p$, choose separating derivations $\partial_1, \dots, \partial_n \in \Der_X(U_0)$ at $p$ (Lemma~\ref{lem:dual_derivations}); then the modified derivations $(\partial_i - \partial_i(x_1)\partial_1)|_{H_1}$ ($2 \le i \le n$) annihilate $x_1$ and restrict to separating derivations on $H_1$ around $p$, so $H_1$ has an abundance of derivations near $p$.

Since $\dim \OO_{H_1, p} = \dim \OO_{X,p} - 1$, the induction hypothesis applied to $\RR_2$ on $(H_1, E|_{H_1})$ yields an affine open neighborhood $U \subseteq U_0$ of $p$ such that $H_1 \cap U$ carries an $\RR_2$-admissible SNC center $\AAc_{H_1} = \OO_{H_1 \cap U}[\bar{x}_2 t^{1/a_2}, \dots, \bar{x}_k t^{1/a_k}]^{\inte}$ satisfying $\inv_q(\RR_2) \le_{\mathrm{lex}} (\tilde{a}_2, \dots, \tilde{a}_k)$ on $H_1 \cap U$, with equality precisely on $V(\AAc_{H_1})$, where $\AAc_{H_1}\widehat{\OO}_{H_1, q} = \widehat{\AAc}_q(\RR_2)$. Lifting $\bar{x}_2, \dots, \bar{x}_k$ to adapted parameters $x_2, \dots, x_k \in \OO_X(U)$ (taking the defining equations of the corresponding components of $E$ for divisorial $\bar{x}_i$) and shrinking $U$ around $p$ so that $(x_1, \dots, x_k)$ remains part of an adapted regular system of parameters on $U$, set
\[
\AAc_U \;:=\; \OO_U\big[x_1 t^{1/a_1}, \dots, x_k t^{1/a_k}\big]^{\inte}.
\]
By Lemma~\ref{lem:coef_admissibility}, shrinking $U$ further around $p$ ensures $\RR|_U \subseteq \AAc_U$, which implies $\inv_q(\RR) \ge_{\mathrm{lex}} (\tilde{a}_1, \dots, \tilde{a}_k)$ for all $q \in V(\AAc_U) = V(x_1, \dots, x_k)$. Conversely, for $q \in U \setminus H_1$ we have $\tord_q(\RR) < \tilde{a}_1$, while for $q \in H_1 \cap U$ either $\tord_q(\RR) < \tilde{a}_1$ or $\tord_q(\RR) = \tilde{a}_1$, in which case
\[
\inv_q(\RR) \;=\; \big(\tilde{a}_1, \inv_q(\RR_2)\big) \;\le_{\mathrm{lex}}\; (\tilde{a}_1, \dots, \tilde{a}_k),
\]
with equality precisely on $V(\AAc_{H_1}) = V(\AAc_U)$. At every $q \in V(\AAc_U)$, $\AAc_U\widehat{\OO}_{X,q}$ is an $\widehat{\RR}_q$-admissible center attaining $\inv_q(\RR) = (\tilde{a}_1, \dots, \tilde{a}_k)$, so $\AAc_U\widehat{\OO}_{X,q} = \widehat{\AAc}_q(\RR)$ by uniqueness (Theorem~\ref{thm:equivalence-centers}(1)).

Finally, since $X$ is Noetherian (hence quasi-compact) and every locus $\{q \in U \mid \inv_q(\II) <_{\mathrm{lex}} w\}$ is open by induction on a finite cover, $\inv(\II)$ takes finitely many values and is Zariski upper semicontinuous on $X$. On two overlapping charts $U, U'$ covering $Z_{\max}(\II)$, $\AAc_U$ and $\AAc_{U'}$ have the same formal completions $\widehat{\AAc}_q(\II)$ at all $q \in U \cap U' \cap Z_{\max}(\II)$, hence agree on a neighborhood of $U \cap U' \cap Z_{\max}(\II)$ by faithful flatness of completion and glue to $\AAc_{\max}(\II)$.
\end{proof}

\begin{corollary}[Pullback via the G-Ring Property and Generization Semicontinuity]
\label{cor:generization_semicontinuity}
Let $(X, E)$ be a regular locally quasi-excellent scheme over $\mathbb{Q}$ and $\II \subset \OO_X$ coherent.
\begin{enumerate}
    \item On $\widehat{X}_p = \Spec(\widehat{\OO}_{X,p})$, $Q \mapsto \inv_Q(\II\widehat{\OO}_{X,p})$ is upper semicontinuous and takes finitely many values, with maximum $\inv_p(\II) = (\tilde{a}_1, \dots, \tilde{a}_k)$ attained on $V(\widehat{\AAc}_p(\II))$ for $\widehat{\AAc}_p(\II) = \widehat{\OO}_{X,p}[x_1 t^{1/a_1}, \dots, x_k t^{1/a_k}]^{\inte}$, where at every $Q \in V(\widehat{\AAc}_p(\II))$:
    \[
    \widehat{\AAc}_p(\II)\widehat{\OO}_{\widehat{X}_p, Q} \;=\; \widehat{\OO}_{\widehat{X}_p, Q}\big[x_1 t^{1/a_1}, \dots, x_k t^{1/a_k}\big]^{\inte} \;=\; \widehat{\AAc}_Q\big(\II\widehat{\OO}_{X,p}\big).
    \]
    \item For every $Q \in \widehat{X}_p$ over $\nu = \pi_p(Q) \in X_p$, regularity of $\pi_p$ and Theorem~\ref{thm:equivalence-centers}(2) give $\inv_Q(\II\widehat{\OO}_{X,p}) = \inv_\nu(\II)$, and if $\AAc_\nu = \OO_{X,\nu}[y_1 t^{1/b_1}, \dots, y_r t^{1/b_r}]^{\inte}$ is the maximal admissible center over $\OO_{X,\nu}$ ($\AAc_\nu\widehat{\OO}_{X,\nu} = \widehat{\AAc}_\nu(\II)$), then
    \[
    \AAc_\nu \widehat{\OO}_{\widehat{X}_p, Q} \;=\; \widehat{\OO}_{\widehat{X}_p, Q}\big[y_1 t^{1/b_1}, \dots, y_r t^{1/b_r}\big]^{\inte} \;=\; \widehat{\AAc}_Q\big(\II\widehat{\OO}_{X,p}\big).
    \]
    \item Whenever $p \in \overline{\{\nu\}}$ in $X$, $\inv_\nu(\II) \le_{\mathrm{lex}} \inv_p(\II)$; on $X_p^\circ = X_p \setminus \{p\}$, $\inv$ takes finitely many values.
\end{enumerate}
\end{corollary}

\begin{proof}
(1) By Lemma \ref{lem:finite_type_derivations}(2) (Matsumura \cite[Thm.~30.8]{Mat}), the completed local scheme $\widehat{X}_p = \Spec(\widehat{\OO}_{X,p})$ is a regular Noetherian scheme over $\mathbb{Q}$ with an abundance of derivations, and $\widehat{E}_p := \pi_p^{-1}(E)$ is an SNC divisor on $\widehat{X}_p$. Applying Theorem \ref{thm:abundance_centers} to $\II\widehat{\OO}_{X,p}$ on $(\widehat{X}_p, \widehat{E}_p)$ shows that $Q \mapsto \inv_Q(\II\widehat{\OO}_{X,p})$ is Zariski upper semicontinuous and takes finitely many values on $\widehat{X}_p$. Since every non-empty closed subset of $\widehat{X}_p$ contains the closed point $\widehat{\m}_p$, the maximum on $\widehat{X}_p$ is $\inv_p(\II)$, attained on $V(\widehat{\AAc}_p(\II)) = V(x_1, \dots, x_k)$, where $\widehat{\AAc}_p(\II)\widehat{\OO}_{\widehat{X}_p, Q} = \widehat{\OO}_{\widehat{X}_p, Q}[x_1 t^{1/a_1}, \dots, x_k t^{1/a_k}]^{\inte} = \widehat{\AAc}_Q(\II\widehat{\OO}_{X,p})$.

(2) Because $X$ is locally quasi-excellent (Definition \ref{def:quasi_excellent}(1) and \cite[$\mathrm{IV}_2$, 7.8.3]{EGA4}), the completion morphism $\pi_p : \widehat{X}_p \to X_p = \Spec(\OO_{X,p})$ is regular. For any prime $Q \in \widehat{X}_p$ lying over $\nu = \pi_p(Q) \in X_p$, the induced local homomorphism $\OO_{X,\nu} \to (\widehat{\OO}_{X,p})_Q$ is regular (with $\widehat{E}_{p,Q}$ equal to the pullback of $E_\nu$), and passing to completions induces a regular morphism $\Spec\widehat{(\widehat{\OO}_{X,p})_Q} \to \widehat{X}_\nu$ (\cite[$\mathrm{IV}_2$, 7.8.3(v)]{EGA4}). Theorem \ref{thm:equivalence-centers}(2) gives $\inv_Q(\II\widehat{\OO}_{X,p}) = \inv_\nu(\II)$, and if $\AAc_\nu = \OO_{X,\nu}[y_1 t^{1/b_1}, \dots, y_r t^{1/b_r}]^{\inte}$ is the algebraic maximal admissible center on $X_\nu$ satisfying $\AAc_\nu\widehat{\OO}_{X,\nu} = \widehat{\AAc}_\nu(\II)$, then $y_1, \dots, y_r$ pull back to adapted partial regular parameters on $\widehat{\OO}_{\widehat{X}_p, Q}$, giving $\AAc_\nu\widehat{\OO}_{\widehat{X}_p, Q} = \widehat{\OO}_{\widehat{X}_p, Q}[y_1 t^{1/b_1}, \dots, y_r t^{1/b_r}]^{\inte} = \widehat{\AAc}_Q(\II\widehat{\OO}_{X,p})$.

(3) If $p \in \overline{\{\nu\}}$ in $X$, then $\nu \in X_p = \Spec(\OO_{X,p})$. By faithful flatness of $\OO_{X,p} \to \widehat{\OO}_{X,p}$, the fiber $\pi_p^{-1}(\nu)$ is non-empty; picking $Q \in \pi_p^{-1}(\nu) \subseteq \widehat{X}_p$, parts (2) and (1) yield
\[
\inv_\nu(\II) \;=\; \inv_Q\big(\II\widehat{\OO}_{X,p}\big) \;\le_{\mathrm{lex}}\; \inv_p(\II).
\]
Finally, surjectivity of $\pi_p : \widehat{X}_p^\circ \to X_p^\circ$ together with (1) and (2) implies that $\{\inv_\nu(\II) \mid \nu \in X_p^\circ\} = \{\inv_Q(\II\widehat{\OO}_{X,p}) \mid Q \in \widehat{X}_p^\circ\}$ is finite.
\end{proof}

\section{Principle (P2): Cobordant Blow-Ups, Torus Quotients, and Decrease of the Invariant}
\label{sec:blowups}

Let $\AAc = \bigoplus_{a \in \Gamma} J_a t^a \subset \OO_X[t^{1/w}]$ be an algebraic SNC Rees center on $(X, E)$ of invariant $(\tilde{a}_1, \dots, \tilde{a}_k)$ on $Z = V(\AAc)$, locally of the form $\AAc|_U = \OO_U[x_1 t^{1/a_1}, \dots, x_k t^{1/a_k}]^{\inte}$, where $w := \lcm(a_1, \dots, a_k) \in \mathbb{Q}_{>0}$ and $w_i := w/a_i \in \mathbb{Z}_{\ge 1}$. Rewriting the $\frac{1}{w}\mathbb{Z}$-grading of the extended center $\AAc^{\ext}$ (locally $\AAc^{\ext}|_U = \OO_U[t^{-1/w}, x_1 t^{1/a_1}, \dots, x_k t^{1/a_k}]$) as a $\mathbb{Z}$-grading via $t_B := t^{1/w}$ ($s := t_B^{-1} = t^{-1/w}$), we express the same underlying $\OO_X$-algebra in integral degrees as
\[
\AAc^{\ext} \;=\; \bigoplus_{m \in \mathbb{Z}} J'_m \, t_B^m \;\subset\; \OO_X[s^{\pm 1}], \qquad J'_m := J_{m/w} \quad (J'_m = \OO_X \text{ for } m \le 0),
\]
so that locally $\AAc^{\ext}|_U = \OO_U[t_B^{-1}, x_1 t_B^{w_1}, \dots, x_k t_B^{w_k}]$.

\subsection{Cobordant Blow-Ups, Torus Quotients, and Semi-Invariant Parameters}

\begin{definition}[Cobordant and Stack-Theoretic Weighted Blow-Ups {\cite[\S 4]{Wlo23}}]
\label{def:cobordant_blowup}
The \emph{full cobordant blow-up} is $\sigma : B := \Spec_X(\AAc^{\ext}) \to X$ with $\mathbb{G}_m$-action ($\deg s = -1$, $\deg t_B = 1$). Removing the vertex $V(\AAc_{>0})$ ($\AAc_{>0} := \bigoplus_{m \ge 1} J'_m t_B^m$, locally cut out on $B|_U$ by $x'_1, \dots, x'_k$ where $x'_i := x_i t_B^{w_i} = x_i s^{-w_i}$) gives the \emph{cobordant blow-up} $\sigma_+ : B_+ := B \setminus V(\AAc_{>0}) \to X$ with SNC boundary $E_+ := \sigma_{+\,\mathrm{strict}}^{-1}(E) \cup V(s)$, and the \emph{stack-theoretic weighted blow-up}
\[
\pi : \mathcal{X}' := \big[B_+/\mathbb{G}_m\big] = \cProj_X(\AAc) \longrightarrow X.
\]
\end{definition}

\begin{lemma}[Regular Charts and SNC Boundary {\cite[\S 4]{Wlo23}, \cite[\S 4]{Wlo}}]
\label{lem:cobordant_charts}
Over $U \subseteq X$ where $\AAc^{\ext}|_U = \OO_U[t_B^{-1}, x_1 t_B^{w_1}, \dots, x_k t_B^{w_k}]$, the chart
\[
B|_U \;=\; \Spec\Big(\OO(U)[s, x'_1, \dots, x'_k] \big/ (x'_1 s^{w_1} - x_1, \dots, x'_k s^{w_k} - x_k)\Big) \qquad (x'_i = x_i s^{-w_i})
\]
is regular, and $B_+|_U = \bigcup_{i=1}^k U_i$ ($U_i := D(x'_i)$) is regular quasi-excellent with SNC boundary $E_+$, making $\mathcal{X}' = [B_+/\mathbb{G}_m]$ a regular quasi-excellent tame Deligne--Mumford stack proper over $X$.
\end{lemma}

\begin{definition}[Good and Geometric Quotients {\cite{MFK94, Wlo}}]
\label{def:good_geometric_quotient}
For a split torus $T = \mathbb{G}_m^r$ ($\Lambda = \operatorname{Hom}(T, \mathbb{G}_m)$) acting on $W$, $\phi : W \to Z$ is a \emph{good quotient} ($Z = W \operatorname{/\!/}T$) if $\phi$ is affine, $T$-invariant, surjective, $\OO_Z \xrightarrow{\sim} (\phi_*\OO_W)^T$, and $\phi$ maps $T$-invariant closed sets to closed sets separating disjoint ones; it is a \emph{geometric quotient} ($Z = W/T$) if every fiber is a single $T$-orbit. An element $f \in \OO_W(U)$ is \emph{$T$-semi-invariant} of weight $\chi \in \Lambda$ if $t \cdot f = \chi(t) f$.
\end{definition}

\begin{proposition}[Semi-Invariant Parameters and Proper Geometric Quotients {\cite[\S 4]{Wlo}}]
\label{prop:semi_invariant_parameters}
\leavevmode
\begin{enumerate}
    \item If $T = \mathbb{G}_m^r$ acts relatively affinely on $(W, E)$ preserving $\II$, then on each $T$-invariant affine chart $U = \Spec A$ ($A = \bigoplus_{\chi \in \Lambda} A_\chi$), $\II$ is generated by $T$-semi-invariants and $\AAc_{\max}(\II)$ is $T$-invariant and locally generated by $T$-semi-invariant SNC parameters $x_i \in A_{\chi_i}$.
    \item In any sequence $X = B_{0+} \leftarrow B_{1+} \leftarrow \cdots \leftarrow B_{n+}$ of cobordant blow-ups at $T_{i-1}$-invariant centers $\AAc_i$: (i) $B_{n+}$ has a faithful relatively affine $T_n = \mathbb{G}_m^n$-action with finite stabilizers; (ii) $\mathcal{X}_n = [B_{n+}/T_n]$ is a proper birational Deligne--Mumford stack over $X$; and (iii) $B_{n+}$ admits a geometric quotient $X_n := B_{n+}/T_n$ (coarse moduli space of $\mathcal{X}_n$) proper and birational over $X$.
\end{enumerate}
\end{proposition}

\begin{proof}
(1) Functoriality for regular morphisms (Theorem~\ref{thm:equivalence-centers}(2)) implies that $\AAc_{\max}(\II)$ is $T$-invariant whenever $T$ preserves $\II$ and $E$. On a $T$-invariant chart $U = \Spec A$ ($A = \bigoplus_{\chi \in \Lambda} A_\chi$) in characteristic zero, weight-space decomposition of the ideal and Rees filtration lets one choose $T$-semi-invariant SNC parameters $x_i \in A_{\chi_i}$ generating $\AAc_{\max}(\II)$ locally (after replacing any non-homogeneous parameters by their semi-invariant components preserving independence in $\m_p/\m_p^2$ where $T$ fixes $p$).

(2) We induct on $n \ge 0$, the base case $n = 0$ being immediate ($T_0 = 1$, $\mathcal{X}_0 = X_0 = X$). Assume the claims hold for $B_{(n-1)+} \to X$ with $T_{n-1} = \mathbb{G}_m^{n-1}$, and consider the cobordant blow-up $\sigma_{n,+} : B_{n+} \to B_{(n-1)+}$ along the $T_{n-1}$-invariant center $\AAc_n$.

\emph{(i) Faithful relatively affine action and finite stabilizers:} By part~(1), $\AAc_n$ and its extended algebra $\AAc_n^{\ext}$ are $T_{n-1}$-invariant, so $B_n = \Spec_{B_{(n-1)+}}(\AAc_n^{\ext})$ and its open subscheme $B_{n+} = B_n \setminus V(\AAc_{n,>0})$ inherit a relatively affine action of $T_n := T_{n-1} \times \mathbb{G}_m = \mathbb{G}_m^n$, where the new $\mathbb{G}_m$-factor acts with $\deg(s_n) = -1$ and $\deg(x'_{n,i}) = w_{n,i} > 0$ (and trivially on $B_{(n-1)+}$). On each affine chart $U_{n,i} = D(x'_{n,i}) \subseteq B_{n+}|_U$ (Lemma~\ref{lem:cobordant_charts}), $x'_{n,i}$  are units of $\mathbb{G}_m$-weights $w_{n,i}$, so the $\mathbb{G}_m$-action has finite stabilizers contained in $\boldsymbol{\mu}_{w_{n,i}}$. Combined with the inductive hypothesis on $T_{n-1}$ and the fact that $\sigma_{n,+}$ is $T_{n-1}$ and $\mathbb{G}_m$-equivariant, $T_n$ acts faithfully with finite stabilizers on $B_{n+}$.

\emph{(ii) Proper birational Deligne--Mumford stack:} Because $T_n$ acts relatively affinely with finite stabilizers (in characteristic zero, hence tamely), the quotient stack $\mathcal{X}_n = [B_{n+}/T_n]$ is a regular quasi-excellent tame Deligne--Mumford stack. Moreover, the $\mathbb{G}_m$-quotient $[B_{n+}/\mathbb{G}_m] = \cProj_{B_{(n-1)+}}(\AAc_n) \to B_{(n-1)+}$ is proper and birational (Lemma~\ref{lem:cobordant_charts}), and the induced morphism $\mathcal{X}_n = [B_{n+}/T_n] \to [B_{(n-1)+}/T_{n-1}] = \mathcal{X}_{n-1}$ is proper and birational. Composing with $\mathcal{X}_{n-1} \to X$ yields that $\mathcal{X}_n \to X$ is proper and birational.

\emph{(iii) Geometric quotient and coarse moduli space:} On each chart $U_{n,i} = D(x'_{n,i})$, the weights $w_{n,i} > 0$ and $-1$ force all $\mathbb{G}_m$-orbits in $B_{n+}$ to be closed, so $B_{n+} \to \Proj_{B_{(n-1)+}}(\AAc_n) = B_{n+}/\mathbb{G}_m$ is a geometric quotient and projective over $B_{(n-1)+}$ (and is the coarse moduli space of $[B_{n+}/\mathbb{G}_m]$). Passing to the $T_{n-1}$-quotient inductively using that good/geometric quotients of proper birational morphisms by split tori with finite stabilizers remain proper and birational (Definition~\ref{def:good_geometric_quotient}) yields a geometric quotient $X_n := B_{n+}/T_n$ acting as the coarse moduli space of $\mathcal{X}_n$, proper and birational over $X$.
\end{proof}

\subsection{Controlled Transforms and Decrease of the Invariant}

\begin{definition}[Controlled and Strict Transforms {\cite[\S 4.3]{Wlo}; cf.\ \cite{ATW24}}]
\label{def:transforms}
Because $x^\alpha = (x')^\alpha s^{w \sum \alpha_i/a_i}$ on $B|_U$, $\RR = \bigoplus_{b \in \Gamma} R_b t^b \subseteq \AAc$ (with $w$ a multiple of $w_{\RR}$, which holds for $\RR = \OO_X[\II t]$ since $w = w_1 a_1 \in \mathbb{Z}_{\ge 1}$) implies $b w \in \mathbb{Z}_{\ge 0}$ and $R_b\OO_B \subseteq s^{b w}\OO_B$. The \emph{controlled transform} on $B$ (and $B_+$) and the \emph{strict transform} of $Y = V(\II_Y) \subset X$ are
\[\begin{gathered}
\sigma^c(\RR) := \bigoplus_{b \in \Gamma} s^{-b w}(R_b\OO_B) t^b, \qquad
\sigma^c(\II) := s^{-w}(\II\OO_B), \\
\sigma_+^s(\II_Y) := \bigcup_{m \ge 0} (\II_Y\OO_{B_+} : s^m) \supseteq \sigma_+^c(\II_Y).
\end{gathered}\]
\end{definition}

\begin{lemma}[Transformation of Derivations, Maximal Contact, and Coefficient Algebras on $B$ {\cite[\S 4.3]{Wlo}; cf.\ \cite{ATW24}}]
\label{lem:cobordant_derivations_transform}
Suppose $(U, E)$ has an abundance of derivations with canonical center $\AAc_{\JJ} = \OO_U[x_1 t^{1/a_1}, \dots, x_k t^{1/a_k}]^{\inte}$ at $p$, dual derivations $\partial_{x_1}, \dots, \partial_{x_n}$, and full cobordant blow-up $\sigma : B \to U$.
\begin{enumerate}
    \item $s^{w_i}\partial_{x_i} = \partial_{x'_i}$ on $\OO_B$ ($1 \le i \le k$, $\partial_{x'_i}(x'_j) = \delta_{ij}$), so $s^{w_1}\partial_{x_i} = s^{w_1 - w_i}\partial_{x'_i} \in \Der_B$.
    \item On $H'_1 := V_B(x'_1) \xrightarrow{\sigma_{H_1}} H_1 := V_U(x_1)$, the coefficient algebra \eqref{eq:coeff_rees} commutes with controlled transform:
    \[
    \sigma_{H_1}^c\Big(\CC_{x_1 t^{1/a_1}, \partial_{x_1}}(\RR)\Big) \;=\; \CC_{x'_1 t^{1/a_1}, \partial_{x'_1}}\big(\sigma^c(\RR)\big).
    \]
    \item For every $p' \in B$ over $p \in V(\AAc_{\JJ})$, $\tord_{p'}(\sigma^c(\RR)) \le \tord_p(\RR) = \tilde{a}_1$, and equality $\tord_{p'}(\sigma^c(\RR)) = \tilde{a}_1$ implies $p' \in H'_1 = V_B(x'_1)$ where $x'_1 t^{1/a_1}$ is a graded maximal contact for $\sigma^c(\RR)$ at $p'$.
\end{enumerate}
\end{lemma}

\begin{proof}
(1) and (2) follow from $x_i = s^{w_i} x'_i$ and $\frac{1}{\ell!}\partial_{x'_1}^\ell(s^{-b w} f)|_{H'_1} = s^{-(b - \ell/a_1)w} \frac{1}{\ell!}\partial_{x_1}^\ell(f)|_{H_1}$. For (3), pick $f t^b \in \RR$ ($m_1 = b a_1$) and $|\alpha| = m_1 - 1$ with $\partial_{x_1}(\partial_x^\alpha f)(p) \neq 0$. Setting $f' = s^{-b w} f$ and $h' := \partial_{x'}^\alpha(f') = s^{-w_1}\partial_x^\alpha(f)$, we have $\partial_{x'_1}(h')(p') \neq 0$, so $\ord_{p'}(\sigma^c(\RR)) \le a_1$. If $\ord_{p'}(\sigma^c(\RR)) = a_1$, then $h'(p') = 0$: if $\tilde{a}_1 = a_1$, $x'_1 = h'$ (up to a unit) vanishes at $p'$ and is a free maximal contact by Lemma \ref{lem:diff_stability_rees}(2); if $\tilde{a}_1 = a_{1+}$ and $x'_1(p') \neq 0$, $\partial_{x'_1}$ is free at $p'$ so $h'$ is a free maximal contact giving $\tord_{p'}(\sigma^c(\RR)) = a_1 < a_{1+}$. Thus $\tord_{p'}(\sigma^c(\RR)) = \tilde{a}_1$ implies $p' \in V_B(x'_1)$ with maximal contact $x'_1 t^{1/a_1}$.
\end{proof}

\begin{theorem}[Resolution Principle under Abundance of Derivations {\cite[Thm.~4.3.7]{Wlo}; cf.\ \cite{ATW24}}]

\label{thm:drop_abundance}
Under the hypotheses of Lemma \ref{lem:cobordant_derivations_transform}, for every $p' \in B$ over $p \in V(\AAc_{\JJ})$, $\inv_{p'}(\sigma^c(\II)) \le_{\mathrm{lex}} \inv_p(\II)$ with equality iff $p' \in V := V_B(x'_1, \dots, x'_k)$. Hence on $B_+ = B \setminus V$ (and $[B_+/\mathbb{G}_m]$):
\[
\inv_{p'}\big(\sigma_+^s(\II)\big) \;\le_{\mathrm{lex}}\; \inv_{p'}\big(\sigma_+^c(\II)\big) \;<_{\mathrm{lex}}\; \inv_p(\II).
\]
\end{theorem}

\begin{proof}
Induct on $k$. Either $\tord_{p'}(\sigma^c(\RR)) < \tilde{a}_1$, or $\tord_{p'}(\sigma^c(\RR)) = \tilde{a}_1$, which by Lemma \ref{lem:cobordant_derivations_transform}(2)--(3) and \eqref{eq:inductive_inv_formula} gives $p' \in H'_1 = V_B(x'_1)$ and reduces to $\sigma_{H_1} : H'_1 \to H_1$ of length $k - 1$, restricting equality to $V_{H'_1}(x'_2, \dots, x'_k) = V$.
\end{proof}

\begin{corollary}[Decrease of the Invariant on Quasi-Excellent Schemes]
\label{cor:drop_qe}
On any regular locally quasi-excellent $(X, E)$, if $\AAc\widehat{\OO}_{X,p} = \widehat{\AAc}_p(\II)$ at $p \in V(\AAc)$, then for every $p' \in \sigma_+^{-1}(p) \subset B_+$ (resp.\ $p' \in Y' \cap \sigma_+^{-1}(p)$):
\[
\inv_{p'}\big(\sigma_+^c(\II)\big) \;<_{\mathrm{lex}}\; \inv_p(\II) \qquad \Big(\text{resp.\ } \inv_{p'}\big(\sigma_+^s(\II_Y)\big) \;<_{\mathrm{lex}}\; \inv_p(\II_Y)\Big).
\]
In particular, blowing up $\AAc_{\max}(\II)$ yields $\max_{B_+} \inv(\sigma_+^c(\II)) <_{\mathrm{lex}} \max_X \inv(\II)$.
\end{corollary}

\begin{proof}
Pick $\hat{p}' \in \widehat{B}_{+,p} := B_+ \times_X \widehat{X}_p$ over $p'$ and $p$. Since $X$ is a G-ring, $\widehat{B}_{+,p} \to B_+$ is regular \cite[$\mathrm{IV}_2$, Prop.~6.8.3]{EGA4}; Theorems \ref{thm:equivalence-centers}(2) and \ref{thm:drop_abundance} give $\inv_{p'}(\sigma_+^c(\II)) = \inv_{\hat{p}'}(\widehat{\sigma}_+^c(\II\widehat{\OO}_{X,p})) <_{\mathrm{lex}} \inv_p(\II)$.
\end{proof}

\section{Principle (P3): Flat Descent and Schematic Closure}
\label{sec:descent}

To pass from the formal canonical center $\widehat{\AAc}_p(\II)$ on $\widehat{X}_p = \Spec(\widehat{\OO}_{X,p})$ to an algebraic center on the local scheme $X_p := \Spec(\OO_{X,p})$, we use flat descent on the punctured spectrum as in Grothendieck \cite[$\mathrm{IV}_2$, \S 7]{EGA4} (see also \cite{Hir64, Mat}) and Temkin \cite{Tem08, Tem11, Tem12, Tem18, Tem25b} (cf.\ \cite{McQ20}). Let $j : X_p^\circ := X_p \setminus \{p\} \hookrightarrow X_p$, and let $\pi_p : \widehat{X}_p \to X_p$ be the flat completion morphism with punctured preimage $\widehat{X}_p^\circ := \pi_p^{-1}(X_p^\circ)$.

\begin{lemma}[Punctual Descent]
\label{lem:punctual_descent}
Let $\GG$ be a coherent $\OO_{X_p}$-module and $\widehat{\FF} \subseteq \pi_p^*\GG$ a coherent $\OO_{\widehat{X}_p}$-submodule such that $\Supp(\pi_p^*\GG / \widehat{\FF}) \subseteq \{\widehat{\m}_p\}$. Then $\FF := \ker\big(\GG \to \pi_{p*}(\pi_p^*\GG / \widehat{\FF})\big) \subseteq \GG$ is the unique coherent $\OO_{X_p}$-submodule satisfying $\pi_p^*\FF = \widehat{\FF}$.
\end{lemma}

\begin{proof}
Since $\Supp(\pi_p^*\GG / \widehat{\FF}) \subseteq \{\widehat{\m}_p\}$, $\pi_p^*\GG / \widehat{\FF}$ has finite length and is annihilated by $\widehat{\m}_p^N$ for some $N \ge 1$. Because $\OO_{X,p}/\m_p^N \xrightarrow{\sim} \widehat{\OO}_{X,p}/\widehat{\m}_p^N$, the quotient $Q := \pi_p^*\GG / \widehat{\FF}$ is already a finitely generated $\OO_{X,p}$-module satisfying $Q \otimes_{\OO_{X,p}} \widehat{\OO}_{X,p} \xrightarrow{\sim} Q$. Pulling back the exact sequence $0 \to \FF \to \GG \to Q \to 0$ along the faithfully flat morphism $\pi_p$ yields $\pi_p^*\FF = \widehat{\FF}$.
\end{proof}

\begin{proposition}[Flat Descent on the Punctured Spectrum]
\label{prop:punctured_descent}
If $\GG$ is coherent on $X_p$ and $\widehat{\FF} \subseteq \pi_p^*\GG$ satisfies $\widehat{\FF}|_{\widehat{X}_p^\circ} = \pi_p^*(\FF^\circ)$ for coherent $\FF^\circ \subseteq \GG|_{X_p^\circ}$, then $\widehat{\FF}$ descends uniquely to $\FF \subseteq \GG$ with $\pi_p^*\FF = \widehat{\FF}$ and $\FF|_{X_p^\circ} = \FF^\circ$. In particular, if $\widehat{J} \subseteq \widehat{\OO}_{X,p}$ pulls back $\JJ^\circ \subseteq \OO_{X_p^\circ}$ on $\widehat{X}_p^\circ$, then $J := \widehat{J} \cap \OO_{X,p}$ satisfies $J\widehat{\OO}_{X,p} = \widehat{J}$.
\end{proposition}

\begin{proof}
Let $\FF^c \subseteq \GG$ be the schematic closure of $\FF^\circ$. By flat base change \cite[Prop.~III.9.3]{Har77}, $\pi_p^*(\FF^c)$ is the schematic closure of $\widehat{\FF}|_{\widehat{X}_p^\circ}$, so $\widehat{\FF} \subseteq \pi_p^*(\FF^c)$ with $\Supp(\pi_p^*(\FF^c)/\widehat{\FF}) \subseteq \{\widehat{\m}_p\}$, and Lemma \ref{lem:punctual_descent} yields $\FF$.
\end{proof}

\section{Principle (P4): Graded Centers and Graded Derivations on the Weighted Normal Bundle}
\label{sec:spreading}

We first note that the J-2 property implies that local partial regular parameters at a point extend to define a regular subscheme on an open neighborhood, even when $\OO_X$ has no derivations:

\begin{lemma}[Extension of Local Parameters]
\label{lem:j2_parameters}
Let $X$ be a regular locally Noetherian scheme satisfying J-2, and let $u_1, \dots, u_k$ be part of a regular system of parameters at $p \in X$. Then there exists an open neighborhood $U$ of $p$ on which the functions $u_1, \dots, u_k$ define a regular closed subscheme of codimension $k$. In particular, they form part of a regular system of parameters at every point of their common zero locus in $U$ (and remain adapted to an SNC divisor $E$ on $U$ when applied together with the local defining equations of the components of $E$ passing through $p$).
\end{lemma}

\begin{proof}
Represent $u_1, \dots, u_k$ by functions on a neighborhood of $p$ and set $Z = V(u_1, \dots, u_k)$. Since $Z$ is regular of codimension $k$ at $p$, by the J-2 condition, after shrinking around $p$, $Z$ is regular. Shrinking further, the immersion $Z \hookrightarrow X$ is regular of codimension $k$ (and applying the same to $(u_1, \dots, u_k)$ augmented by any remaining local equations of components of $E$ through $p$, while removing components of $E$ missing $p$, preserves adaptation to $E$).
\end{proof}

Let $U_0 \subseteq X$ be an affine open subset on which $x_1, \dots, x_k \in \OO_X(U_0)$ form partial regular parameters adapted to $E$ cutting out a regular closed subscheme $V := V(x_1, \dots, x_k) \subseteq U_0$, and let $\AAc = \OO_{U_0}[x_1 t^{1/a_1}, \dots, x_k t^{1/a_k}]^{\inte} = \bigoplus_{b \in \Gamma} J_b t^b$ ($0 < a_1 \le \dots \le a_k$, $\Gamma = \frac{1}{w}\mathbb{Z}_{\ge 0}$) be an $\RR$-admissible SNC Rees center on $U_0$. Even when $\OO_X(U_0)$ admits no non-zero derivations, passing to the associated graded algebra of $\AAc$ produces a weighted polynomial ring over $\OO_V$ equipped with global $\OO_V$-linear partial derivatives $\partial_{\bar{x}_1}, \dots, \partial_{\bar{x}_k}$.

\subsection{Graded Centers, Normal-Bundle Centers, and the Graded Maximality Criterion}

\begin{definition}[Graded Center $\gr(\AAc)$, Induced Center $\AAc_W$, and Graded Calculus]
\label{def:center_associated_graded}
For $\AAc = \OO_{U_0}[x_1 t^{1/a_1}, \dots, x_k t^{1/a_k}]^{\inte} = \bigoplus_{b \in \Gamma} J_b t^b$ ($V = V(\AAc) = V(x_1, \dots, x_k)$), set $J_{>b} := \bigcup_{c > b} J_c = J_{b + 1/w}$ for each $b \in \Gamma = \frac{1}{w}\mathbb{Z}_{\ge 0}$.
\begin{enumerate}
    \item \emph{Graded center $\gr(\AAc)$ and weighted normal bundle $W$:}
    Because $x_1, \dots, x_k$ form a regular sequence cutting out $V \subset U_0$, quotienting $J_b$ by $J_{>b}$ kills all strictly higher-weight monomials $x^\alpha$ ($\sum \alpha_i/a_i > b$) introduced by $(-)^{\inte}$ (which are multiples of $t^{-1/w}$ in $\AAc^{\ext}$), so the associated graded $\OO_V$-algebra of $\AAc$ is the weighted polynomial ring without $(-)^{\inte}$:
    \begin{equation}
    \label{eq:gr_A_poly}
    \begin{aligned}
    \gr(\AAc) \;=\; \gr_{\AAc}(\OO_{U_0}) &\;:=\; \bigoplus_{b \in \Gamma} (J_b / J_{>b})\, t^b \\
    &\;=\; \AAc^{\ext} \big/ \big(t^{-1/w}\AAc^{\ext}\big)
    \;\cong\; \OO_V\big[\bar{x}_1 t^{1/a_1}, \dots, \bar{x}_k t^{1/a_k}\big],
    \end{aligned}
    \end{equation}
    called the \emph{graded center} associated to $\AAc$, where $\bar{x}_i := x_i \bmod J_{>1/a_i} \in J_{1/a_i}/J_{>1/a_i}$. Viewing $\bar{x}_1, \dots, \bar{x}_k$ as independent coordinates over $\OO_V$ (forgetting $t$) defines the $\Gamma$-graded coordinate ring of the \emph{weighted normal bundle} $W := N_{\AAc}(U_0) = \Spec_V(\OO_W) \cong \mathbb{A}^k_V$,
    \[
    \OO_W \;:=\; \OO_V[\bar{x}_1, \dots, \bar{x}_k] \;=\; \bigoplus_{c \in \Gamma} \OO_{W,c}, \qquad
    \OO_{W,c} := J_c / J_{>c} = \bigoplus_{\sum \alpha_i/a_i = c} \OO_V \, \bar{x}^\alpha,
    \]
    which is a regular scheme equipped with the graded regular parameters $(\bar{x}_1, \dots, \bar{x}_k)$ ($\deg \bar{x}_i = 1/a_i$), zero section $V = V_W(\bar{x}_1, \dots, \bar{x}_k) \hookrightarrow W$, and graded SNC boundary $E_W := \gr_{\AAc}(E)$ formed by $E|_V$ together with $V_W(\bar{x}_i)$ for divisorial $x_i$. Placing each coordinate $\bar{x}_i \in \OO_{W, 1/a_i}$ on $W$ in $t$-gradation $1/a_i$ inside $\OO_W[t^{1/w}]$ (and more generally placing each homogeneous piece $\OO_{W,b}$ in $t$-gradation $b$ via $F \mapsto F t^b$) embeds $\gr(\AAc) = \bigoplus_{b \in \Gamma} \OO_{W,b}\, t^b \subset \OO_W[t^{1/w}]$ as an $\OO_V$-subalgebra, generating the \emph{induced Rees center on $W$}:
    \begin{align*}
    \AAc_W &\;:=\; \big(\OO_W \cdot \gr(\AAc)\big)^{\inte}
    \;=\; \big(\OO_W[t^{-1/w}] \cdot \gr(\AAc)\big)_{\ge 0} \\
    &\;=\; \OO_W\big[\bar{x}_1 t^{1/a_1}, \dots, \bar{x}_k t^{1/a_k}\big]^{\inte}
    \;=\; \bigoplus_{b \in \Gamma} \overline{J}_b \, t^b \;\subset\; \OO_W\big[t^{1/w}\big],
    \end{align*}
    where $\overline{J}_b = \bigoplus_{c \ge b} \OO_{W,c} = \OO_{W,b} \oplus \overline{J}_{>b}$ ($\overline{J}_{>b} = \bigoplus_{c > b} \OO_{W,c}$). Thus $\gr_{\AAc_W}(\OO_W) = \gr(\AAc)$ recovers $\gr(\AAc)$ as the exact-weight initial part of $\AAc_W$.

    \item \emph{Graded admissibility and initial algebras:}
    For a homogeneous $\OO_V$-submodule $I^\circ \subseteq \OO_{W,1}$ (or a finitely generated graded $\OO_V$-subalgebra $\RR^\circ = \bigoplus_{b \in \Gamma} R_b^\circ t^b$ with exact-weight pieces $R_b^\circ \subseteq \OO_{W,b}$), we say that $I^\circ$ (resp.\ $\RR^\circ$) is \emph{$\gr(\AAc)$-admissible} if $I^\circ t \subseteq \gr(\AAc)$ (resp.\ $\RR^\circ \subseteq \gr(\AAc)$). Extending scalars from $\OO_V$ to $\OO_W$ yields $\II_W := I^\circ \OO_W \subset \OO_W$ (resp.\ $\RR_W := \OO_W \cdot \RR^\circ \subset \OO_W[t^{1/w}]$) on $W$; since $\OO_{W,b} = \overline{J}_b \cap \OO_{W,b} \subseteq \overline{J}_b$, $\gr(\AAc)$-admissibility is equivalent to $\AAc_W$-admissibility on $W$:
    \[
    \RR^\circ \;\subseteq\; \gr(\AAc)
    \qquad\Longleftrightarrow\qquad
    \RR_W \;=\; \OO_W \cdot \RR^\circ \;\subseteq\; \AAc_W.
    \]
    In particular, for any $\AAc$-admissible Rees algebra $\RR = \bigoplus_{b \in \Gamma} R_b t^b \subseteq \AAc$ on $U_0$ (refining $w$ if needed so $\Gamma_{\RR} \subseteq \Gamma$), $R_b \subseteq J_b$ defines the exact-weight initial $\OO_V$-submodule
    \[
    \init_{\AAc, b}(R_b) \;:=\; (R_b + J_{>b}) / J_{>b} \;\subseteq\; J_b / J_{>b} \;=\; \OO_{W,b}.
    \]
    Placing $\init_{\AAc, b}(R_b)$ in $t$-gradation $b$ generates the $\gr(\AAc)$-admissible \emph{graded initial algebra} over $\OO_V$ and its \emph{induced Rees algebra} over $\OO_W$:
    \[
    \init_{\AAc}(\RR) \;:=\; \OO_V\Big[\init_{\AAc, b}(R_b)\, t^b \;\big|\; b \in \Gamma_{>0}\Big] \;\subseteq\; \gr(\AAc), \qquad
    \RR_W \;:=\; \OO_W \cdot \init_{\AAc}(\RR) \;\subseteq\; \AAc_W.
    \]
    When $\RR = \OO_{U_0}[\II t]$ for an $\AAc$-admissible ideal $\II \subseteq J_1$, its \emph{graded initial module} is $\init_{\AAc}(\II) := (\II + J_{>1})/J_{>1} \subseteq \OO_{W,1}$, with $\init_{\AAc}(\RR) = \OO_V[\init_{\AAc}(\II) t] \subseteq \gr(\AAc)$ and $\RR_W = \OO_W[\II_W t] \subseteq \AAc_W$ ($\II_W := \init_{\AAc}(\II)\OO_W$).

    \item \emph{Graded maximal admissibility, maximal contact, and coefficient algebra:}
    We say that $\gr(\AAc)$ is \emph{(graded) maximal admissible} for $\init_{\AAc}(\RR)$ (or for $\init_{\AAc}(\II)$) at $q \in V$ if the induced Rees center $\AAc_W$ on $W$ is maximal admissible for $\RR_W$ (or for $\II_W$) at $q \in V \subset W$, that is, $\AAc_W\widehat{\OO}_{W,q} = \widehat{\AAc}_q(\RR_W)$. Likewise, an exact-weight element $\tilde{\bar{x}}_1 t^{1/a_1} \in (\gr(\AAc))_{1/a_1} = \OO_{W, 1/a_1} t^{1/a_1}$ adapted to $E_W$ is a \emph{graded maximal contact} for $\init_{\AAc}(\RR)$ at $q \in V$ if it is a graded maximal contact for $\RR_W$ on $W$ at $q$.

    To compute maximal contacts and coefficient algebras algebraically over $\OO_V$, note that the $\OO_V$-linear partial derivatives
    \[
    \partial_{\bar{x}_1}, \dots, \partial_{\bar{x}_k} \;\in\; \Der_{\OO_V}(\OO_W, \OO_W) \qquad \big(\partial_{\bar{x}_i}(\bar{x}_j) = \delta_{ij}, \;\; \partial_{\bar{x}_i}(\OO_V) = 0\big)
    \]
    are global homogeneous derivations of weight $-1/a_i$ ($\partial_{\bar{x}_i}(\OO_{W,c}) \subseteq \OO_{W, c - 1/a_i}$). Given a graded maximal contact $\tilde{\bar{x}}_1 t^{1/a_1} \in \OO_{W, 1/a_1} t^{1/a_1}$ satisfying $\partial_{\bar{x}_{i_1}}(\tilde{\bar{x}}_1) = 1$ ($a_{i_1} = a_1$), let $\bar{x}'_2, \dots, \bar{x}'_k$ denote the coordinates $\bar{x}_j$ for $j \neq i_1$, so that $\overline{H}_1 := V_W(\tilde{\bar{x}}_1) = \Spec_V(\OO_V[\bar{x}'_2, \dots, \bar{x}'_k])$ and $\gr(\AAc)|_{\tilde{\bar{x}}_1 = 0} = \OO_V[\bar{x}'_2 t^{1/a_2}, \dots, \bar{x}'_k t^{1/a_k}]$. For any finite set of homogeneous generators $\{F_j t^{b_j}\}$ of $\init_{\AAc}(\RR)$ ($F_j \in \OO_{W, b_j}$), the derivatives $\bar{c}_{j,\ell} := \frac{1}{\ell!}\partial_{\bar{x}_{i_1}}^\ell(F_j)\big|_{\tilde{\bar{x}}_1 = 0}$ ($0 \le \ell < b_j a_1$) have exact weight $b_j - \ell/a_1$ in $(\bar{x}'_2, \dots, \bar{x}'_k)$ and define the \emph{graded coefficient algebra}
    \[
    \CC^{\gr}_{\tilde{\bar{x}}_1 t^{1/a_1}, \, \partial_{\bar{x}_{i_1}}}\!\big(\init_{\AAc}(\RR)\big)
    \;:=\; \OO_V\!\left[ \bar{c}_{j,\ell} \, t^{\,b_j - \ell/a_1} \;\big|\; 0 \le \ell < b_j a_1 \right] \;\subseteq\; \gr(\AAc)\big|_{\tilde{\bar{x}}_1 = 0},
    \]
    whose scalar extension to $\OO_{\overline{H}_1}$ coincides with the coefficient Rees algebra of $\RR_W$ on $\overline{H}_1$:
    \[
    \OO_{\overline{H}_1} \cdot \CC^{\gr}_{\tilde{\bar{x}}_1 t^{1/a_1}, \, \partial_{\bar{x}_{i_1}}}\!\big(\init_{\AAc}(\RR)\big) \;=\; \CC_{\tilde{\bar{x}}_1 t^{1/a_1}, \, \partial_{\bar{x}_{i_1}}}(\RR_W).
    \]
\end{enumerate}
\end{definition}

\begin{remark}[Geometric Interpretation on the Cobordant Blow-Up]
\label{rem:normal_bundle_cobordant}
Under $t_B = t^{1/w}$ ($s = t_B^{-1} = t^{-1/w}$, $w_i = w/a_i$), the weighted normal bundle $W = \Spec_V(\OO_V[\bar{x}_1, \dots, \bar{x}_k])$ is the exceptional divisor $D = V_B(s) = \Spec_{U_0}(\AAc^{\ext}/s\AAc^{\ext})$ of the full cobordant blow-up $B = \Spec_{U_0}(\AAc^{\ext}) \to U_0$, serving as a weighted normal approximation of $U_0$ along $V(\AAc)$ whose zero section $V = V_W(\bar{x}_1, \dots, \bar{x}_k) \subset W$ corresponds to the vertex intersection $V_B(x'_1, \dots, x'_k) \cap D$.
\end{remark}

\begin{proposition}[Graded Maximality Criterion]
\label{prop:graded_maximality_embedded}
Let $\AAc = \OO_{U_0}[x_1 t^{1/a_1}, \dots, x_k t^{1/a_k}]^{\inte}$ be an $\RR$-admissible SNC Rees center adapted to $E$ on $U_0$, with $V = V(\AAc) \hookrightarrow W = \Spec_V(\OO_V[\bar{x}_1, \dots, \bar{x}_k])$. At every point $q \in V$, the following are equivalent:
\begin{enumerate}
    \item[(i)] $\AAc$ is maximal admissible for $\RR$ at $q$ on $(U_0, E)$, i.e., $\AAc\widehat{\OO}_{X,q} = \widehat{\AAc}_q(\RR)$;
    \item[(ii)] $\gr(\AAc)$ is graded maximal admissible for $\init_{\AAc}(\RR)$ at $q$;
    \item[(iii)] $\AAc_W = (\OO_W \cdot \gr(\AAc))^{\inte}$ is maximal admissible for $\RR_W = \OO_W \cdot \init_{\AAc}(\RR)$ at $q \in V \subset W$ on $(W, E_W)$:
    \begin{equation}
    \label{eq:graded_maximality_equiv}
    \AAc\widehat{\OO}_{X,q} = \widehat{\AAc}_q(\RR) \;\text{ on }\; (U_0, E)
    \quad\Longleftrightarrow\quad
    \AAc_W\widehat{\OO}_{W,q} = \widehat{\AAc}_q(\RR_W) \;\text{ on }\; (W, E_W).
    \end{equation}
\end{enumerate}
When these hold, $\inv_q(\RR) = \inv_q(\RR_W) = (\tilde{a}_1, \dots, \tilde{a}_k)$.
\end{proposition}

\begin{proof}
Equivalence $\mathrm{(ii)} \Leftrightarrow \mathrm{(iii)}$ holds by Definition~\ref{def:center_associated_graded}(3). For $\mathrm{(i)} \Leftrightarrow \mathrm{(iii)}$, fix $q \in V$ and pass to $\widehat{\OO}_{X,q} \cong \widehat{\OO}_{V,q}[[x_1, \dots, x_k]]$ and $\widehat{\OO}_{W,q} \cong \widehat{\OO}_{V,q}[[\bar{x}_1, \dots, \bar{x}_k]]$. Note that $\AAc_W\widehat{\OO}_{W,q}$ is filtered by $\overline{J}_{q,b} := (\AAc_W\widehat{\OO}_{W,q})_b$ with $\overline{J}_{q,b} / \overline{J}_{q,>b} \cong \widehat{J}_b / \widehat{J}_{>b}$. We induct on $k \ge 0$ ($k = 0$ is immediate since $\widehat{R}_b = 0 \Leftrightarrow \init_{\AAc, b}(R_b) = 0$ for $b > 0$).

Suppose $k \ge 1$, and let $a_1 = \dots = a_m < a_{m+1}$ be the block of minimal weight. Write any $f \in R_b \subseteq \widehat{J}_b$ ($b \in \Gamma_{>0}$) as $f = f_{[b]} + f_{>b}$, where $f_{[b]} = \sum_{\sum \alpha_i/a_i = b} c_\alpha x^\alpha$ ($c_\alpha \in \widehat{\OO}_{V,q}$, $\init_{\AAc, b}(f) = f_{[b]}(\bar{x}) \in \overline{J}_{q,b}$) and $f_{>b} \in \widehat{J}_{>b}$. Because $0 < a_1 \le \dots \le a_k$, every monomial $g_\gamma x^\gamma$ in $f_{>b} \in \widehat{J}_{>b}$ has $\sum \gamma_i/a_i > b$, hence $|\gamma| > b a_1$. Thus $\ord_q(f_{>b}) > b a_1$, and when $m_1 := b a_1 \in \mathbb{Z}_{>0}$ and $|\beta| = m_1 - 1$, $\partial^\beta(f_{>b}) \in \widehat{\m}_q^2$ vanishes in $\widehat{\m}_q/\widehat{\m}_q^2$, whereas in $f_{[b]}$ equality $|\alpha| = m_1$ holds iff $\alpha$ is supported on $\{1, \dots, m\}$ and $c_\alpha(q) \neq 0$. Consequently, $\tord_q(\RR) = \tilde{a}_1 \Longleftrightarrow \tord_q(\RR_W) = \tilde{a}_1$.

Assume now that $\tord_q(\RR) = \tord_q(\RR_W) = \tilde{a}_1$, attained by $f \in R_b$ ($m_1 = b a_1$) and $|\beta| = m_1 - 1$ supported on $\{1, \dots, m\}$. After reordering and an adapted linear change in $(x_1, \dots, x_m)$ so that the linear part of $\frac{1}{\beta!}\partial_x^\beta(f)$ at $q$ is $x_1$ when $\tilde{a}_1 = a_1$, define the maximal contacts $\tilde{x}_1$ of $\RR$ and $\tilde{\bar{x}}_1$ of $\RR_W$:
\begin{itemize}
    \item if $\tilde{a}_1 = a_{1+}$ is divisorial, set $\tilde{x}_1 := x_1$ and $\tilde{\bar{x}}_1 := \bar{x}_1$;
    \item if $\tilde{a}_1 = a_1$ is free, $\frac{1}{\beta!}\partial_{\bar{x}}^\beta(f_{[b]}(\bar{x}))$ is homogeneous of exact minimal weight $1/a_1$, with linear part in $\bar{x}_1, \dots, \bar{x}_m$ over $\widehat{\OO}_{V,q}$ with coefficient of $\bar{x}_1$ equal to $c_{1,0} \in \widehat{\OO}_{V,q}^\times$; setting $\tilde{x}_1 := c_{1,0}^{-1}\frac{1}{\beta!}\partial_x^\beta(f)$ and $\tilde{\bar{x}}_1 := c_{1,0}^{-1}\frac{1}{\beta!}\partial_{\bar{x}}^\beta(f_{[b]}(\bar{x}))$, we have $\partial_{\bar{x}_1}(\tilde{\bar{x}}_1) = 1$ and $\tilde{x}_1 - \tilde{\bar{x}}_1(x) \in \widehat{J}_{>1/a_1}$.
\end{itemize}
In both cases, Lemma~\ref{lem:diff_stability_rees}(2) gives $\tilde{x}_1 \in \widehat{J}_{1/a_1}$ and $\tilde{\bar{x}}_1 = \init_{\AAc, 1/a_1}(\tilde{x}_1) \in \overline{J}_{q, 1/a_1}$. By Lemma~\ref{lem:replacement}(1), $\tilde{x}_1 t^{1/a_1}$ replaces $x_1 t^{1/a_1}$ in $\AAc\widehat{\OO}_{X,q}$ and $\tilde{\bar{x}}_1 t^{1/a_1}$ replaces $\bar{x}_1 t^{1/a_1}$ in $\AAc_W\widehat{\OO}_{W,q}$, cutting out $\widetilde{H}_1 := V(\tilde{x}_1)$ and $\widetilde{\overline{H}}_1 := V_W(\tilde{\bar{x}}_1)$. Moreover, $\partial_{\bar{x}_1}(\tilde{\bar{x}}_1) = 1$ on $W$, while on $\widehat{\OO}_{X,q}$,
\[
c_1 \;:=\; \partial_{x_1}(\tilde{x}_1) \;\equiv\; 1 \pmod{\widehat{J}_{>0}}
\]
since $\partial_{x_1}(\widehat{J}_{>1/a_1}) \subseteq \widehat{J}_{>0} \subseteq \widehat{\m}_q$. Rescaling $\tilde{\partial}_1 := c_1^{-1}\partial_{x_1}$ gives $\tilde{\partial}_1(\tilde{x}_1) = 1$ with $(\tilde{\partial}_1 - \partial_{x_1})(\widehat{J}_b) \subseteq \widehat{J}_{> b - 1/a_1}$, so restricting $\frac{1}{\ell!}\tilde{\partial}_1^\ell(f)$ ($0 \le \ell < b a_1$) along $\tilde{x}_1 = 0$ and $\tilde{\bar{x}}_1 = 0$ yields
\[
\init_{\AAc|_{\widetilde{H}_1}}\!\Big(\CC_{\tilde{x}_1 t^{1/a_1}, \, \tilde{\partial}_1}(\RR)\Big) \;=\; \CC^{\gr}_{\tilde{\bar{x}}_1 t^{1/a_1}, \, \partial_{\bar{x}_1}}\!\big(\init_{\AAc}(\RR)\big),
\]
and hence $\OO_{\widetilde{\overline{H}}_1} \cdot \init_{\AAc|_{\widetilde{H}_1}}\!\big(\CC_{\tilde{x}_1 t^{1/a_1}, \, \tilde{\partial}_1}(\RR)\big) = \CC_{\tilde{\bar{x}}_1 t^{1/a_1}, \, \partial_{\bar{x}_1}}(\RR_W)$ on $\widetilde{\overline{H}}_1$ by Definition~\ref{def:center_associated_graded}(3). Theorem~\ref{thm:equivalence-centers}(1) and induction on $\widetilde{H}_1$ (codimension $k - 1$) complete the proof.
\end{proof}

\subsection{Spreading Maximal Admissibility Along \texorpdfstring{$Z$}{Z} via Graded Derivations}

\begin{theorem}[Openness of Maximal Admissibility Along $Z$ via Graded Derivations]
\label{thm:graded_spreading}
Let $\RR = \bigoplus_{b \in \Gamma} R_b t^b$ be a coherent Rees algebra on $U_0$, let $\AAc = \OO_{U_0}[x_1 t^{1/a_1}, \dots, x_k t^{1/a_k}]^{\inte}$ be an $\RR$-admissible SNC Rees center adapted to $E$ with regular support $V = V(\AAc) \subseteq U_0$, and let $Z = V(I_Z) \subseteq V$ be an integral closed subscheme with generic point $\nu$. If $\AAc$ is \emph{maximal admissible at $\nu$} ($\AAc\widehat{\OO}_{X,\nu} = \widehat{\AAc}_\nu(\RR)$), then there exists a principal affine open neighborhood $U_\nu = D(g) \subseteq U_0$ of $\nu$ ($g \in \OO_X(U_0) \setminus I_Z$) such that
\[
\AAc\widehat{\OO}_{X,q} \;=\; \widehat{\AAc}_q(\RR) \qquad \text{and} \qquad \inv_q(\RR) \;=\; \inv_\nu(\RR) \;=\; (\tilde{a}_1, \dots, \tilde{a}_k) \qquad (\forall \, q \in U_\nu \cap Z).
\]
\end{theorem}

\begin{proof}
Pass to the graded center $\gr(\AAc) = \OO_V[\bar{x}_1 t^{1/a_1}, \dots, \bar{x}_k t^{1/a_k}]$ and the graded initial algebra $\RR^\circ := \init_{\AAc}(\RR) \subseteq \gr(\AAc)$, with induced Rees algebras $\RR_W = \OO_W \cdot \RR^\circ \subseteq \AAc_W = (\OO_W \cdot \gr(\AAc))^{\inte}$ on $W = \Spec_V(\OO_V[\bar{x}_1, \dots, \bar{x}_k])$. By Proposition~\ref{prop:graded_maximality_embedded}, $\gr(\AAc)$ is graded maximal admissible for $\RR^\circ$ at $\nu$ ($\AAc_W\widehat{\OO}_{W,\nu} = \widehat{\AAc}_\nu(\RR_W)$). We prove by induction on $k \ge 0$, for any finitely generated graded $\OO_V$-subalgebra $\RR^\circ \subseteq \gr(\AAc)$ for which $\gr(\AAc)$ is graded maximal admissible at $\nu$, that there exists a principal affine open $U_\nu = D(g) \subseteq U_0$ ($g \notin I_Z$) such that $\gr(\AAc)$ is graded maximal admissible for $\RR^\circ$ at every $q \in U_\nu \cap Z$.

\emph{Inductive step $k \ge 1$:} Let $a_1 = \dots = a_m < a_{m+1}$ be the minimal-weight block, so the linear part of $(\gr(\AAc))_{1/a_1} = \OO_{W, 1/a_1} t^{1/a_1}$ is given by  $\bigoplus_{j=1}^m \OO_V \bar{x}_j t^{1/a_1}$,  and every $h t^{1/a_1} \in (\gr(\AAc))_{1/a_1}$ has  the linear part which is a linear combination of $\bar{x}_1, \dots, \bar{x}_m$ over $\OO_V$ ($\partial_{\bar{x}_j}(h) \in \OO_V$ for $1 \le j \le m$): \[
h = \sum_{j=1}^{m} c_j \bar{x}_j + P(\bar{x}_{m+1}, \dots, \bar{x}_k), \quad \ord(P)>1
.\]
 Since $\tord_\nu(\RR_W) = \tilde{a}_1$, the lowest degree part of some homogeneous generator $F(\bar{x}) t^b \in \RR^\circ$ ($F \in \OO_{W,b}$, $m_1 := b a_1$), $|\alpha| = m_1 - 1$ supported on $\{1, \dots, m\}$, and $i_1 \in \{1, \dots, m\}$ ($\bar{x}_{i_1}$ free if $\tilde{a}_1 = a_1$, and divisorial if $\tilde{a}_1 = a_{1+}$, where all free coefficients $\partial_{\bar{x}_j}(h_1)|_Z$ vanish identically on the integral scheme $Z$) satisfy for $h_1 := \frac{1}{\alpha!}\partial_{\bar{x}}^\alpha(F) \in \OO_{W, 1/a_1}$ that $c_1 := \partial_{\bar{x}_{i_1}}(h_1) \in \OO_V$ is non-zero at $\nu$ (hence non-zero on $Z$).

Shrink $U_0$ to a principal open $U_1 = D(g_1) \subseteq U_0$ of $\nu$ ($g_1 \notin I_Z$) on which $c_1 \in \OO_V(V_1)^\times$ ($V_1 := V \cap U_1$) is a unit, and set on $W_1 := W|_{V_1}$:
\[
\tilde{\bar{x}}_1 \;:=\; \begin{cases}
c_1^{-1} h_1 \in \OO_{W_1, 1/a_1} & \text{if } \tilde{a}_1 = a_1, \\
\bar{x}_{i_1} & \text{if } \tilde{a}_1 = a_{1+}.
\end{cases}
\]
Since $\tilde{\bar{x}}_1 - \bar{x}_{i_1}$ is independent of $\bar{x}_{i_1}$, we have $\partial_{\bar{x}_{i_1}}(\tilde{\bar{x}}_1) = 1$ and $\partial_{\bar{x}_{i_1}}(\bar{x}_j) = 0$ for $j \neq i_1$. Letting $(\bar{x}'_2, \dots, \bar{x}'_k)$ denote the remaining $k - 1$ coordinates $\bar{x}_j$ ($j \neq i_1$) with symbols $(\tilde{a}'_2, \dots, \tilde{a}'_k)$ obtained by deleting $\tilde{a}_{i_1} = \tilde{a}_1$ from $(\tilde{a}_1, \dots, \tilde{a}_k)$, we obtain $\OO_{W_1} = \OO_{V_1}[\tilde{\bar{x}}_1, \bar{x}'_2, \dots, \bar{x}'_k]$ and
\[\begin{gathered}
\gr(\AAc)\big|_{V_1} \;=\; \OO_{V_1}\big[\tilde{\bar{x}}_1 t^{1/a_1}, \, \bar{x}'_2 t^{1/a'_2}, \dots, \bar{x}'_k t^{1/a'_k}\big], \\
\AAc_{W_1} \;=\; \OO_{W_1}\big[\tilde{\bar{x}}_1 t^{1/a_1}, \, \bar{x}'_2 t^{1/a'_2}, \dots, \bar{x}'_k t^{1/a'_k}\big]^{\inte}.
\end{gathered}\]
At every $q \in U_1 \cap Z$, admissibility $\RR_{W_1} \subseteq \AAc_{W_1}$ gives $\ord_q(\RR_{W_1}) \ge a_1$, while $\partial_{\bar{x}_{i_1}}(h_1)(q) = c_1(q) \neq 0$ forces $\ord_q(\RR_{W_1}) = a_1$; moreover, when $\tilde{a}_1 = a_1$, $\tilde{\bar{x}}_1 \in \widehat{\AAc}_q(\RR_{W_1})$ is free so $\tord_q(\RR_{W_1}) = a_1$, whereas when $\tilde{a}_1 = a_{1+}$, all free derivatives of order $b' a_1 - 1$ of generators of $\RR^\circ$ have coefficients in $\OO_{V_1}$ vanishing at $\nu$ and therefore vanishing at every $q \in U_1 \cap Z$, forcing $\tord_q(\RR_{W_1}) = a_{1+}$. By Lemma~\ref{lem:diff_stability_rees}(2), $\tilde{\bar{x}}_1 t^{1/a_1}$ is a graded maximal contact for $\RR_{W_1}$ at every $q \in U_1 \cap Z$.

Now restrict along $\overline{H}_1 := V_{W_1}(\tilde{\bar{x}}_1) = \Spec_{V_1}(\OO_{V_1}[\bar{x}'_2, \dots, \bar{x}'_k]) \cong \mathbb{A}^{k-1}_{V_1}$ (with boundary $E_{\overline{H}_1} = E_{W_1}|_{\overline{H}_1}$) to the length-$(k-1)$ polynomial graded center $\gr(\AAc') := \gr(\AAc)|_{\tilde{\bar{x}}_1 = 0} = \OO_{V_1}[\bar{x}'_2 t^{1/a'_2}, \dots, \bar{x}'_k t^{1/a'_k}]$ (inducing $\AAc_{\overline{H}_1} = \AAc_{W_1}|_{\overline{H}_1} = \OO_{\overline{H}_1}[\bar{x}'_2 t^{1/a'_2}, \dots, \bar{x}'_k t^{1/a'_k}]^{\inte}$) and form the graded coefficient algebra
\[
\RR_2^\circ \;:=\; \CC^{\gr}_{\tilde{\bar{x}}_1 t^{1/a_1}, \, \partial_{\bar{x}_{i_1}}}(\RR^\circ) \;\subseteq\; \gr(\AAc'), \qquad
\OO_{\overline{H}_1} \cdot \RR_2^\circ \;=\; \CC_{\tilde{\bar{x}}_1 t^{1/a_1}, \, \partial_{\bar{x}_{i_1}}}(\RR_{W_1})
\]
(Definition~\ref{def:center_associated_graded}(3)). By Theorem~\ref{thm:equivalence-centers}(1), for every $q \in U_1 \cap Z$ (and in particular at $q = \nu$), we have
\[
\AAc_{W_1}\widehat{\OO}_{W_1, q} \;=\; \widehat{\AAc}_q(\RR_{W_1})
\quad\Longleftrightarrow\quad
\AAc_{\overline{H}_1}\widehat{\OO}_{\overline{H}_1, q} \;=\; \widehat{\AAc}_q\Big(\CC_{\tilde{\bar{x}}_1 t^{1/a_1}, \, \partial_{\bar{x}_{i_1}}}(\RR_{W_1})\Big).
\]
In particular, $\gr(\AAc')$ is graded maximal admissible for $\RR_2^\circ$ at $\nu$. By the induction hypothesis for $k - 1$, there exists a principal affine open $U_\nu = D(g) \subseteq U_1$ of $\nu$ ($g \notin I_Z$) such that $\gr(\AAc')$ is graded maximal admissible for $\RR_2^\circ$ at all $q \in U_\nu \cap Z$. The equivalence above shows that $\gr(\AAc)$ is graded maximal admissible for $\RR^\circ$ at all $q \in U_\nu \cap Z$, and Proposition~\ref{prop:graded_maximality_embedded} yields $\AAc\widehat{\OO}_{X,q} = \widehat{\AAc}_q(\RR)$ and $\inv_q(\RR) = (\tilde{a}_1, \dots, \tilde{a}_k)$ for all $q \in U_\nu \cap Z$.
\end{proof}

\section{Global Stratification and Proof of Theorem~\ref{thm:intro_stratification}}
\label{sec:stratification}

While algebraizing the formal center $\widehat{\AAc}_p(\II)$ on the local scheme $X_p = \Spec(\OO_{X,p})$ follows flat descent on the punctured spectrum as in Grothendieck and Temkin \cite{EGA4, Mat, Tem08, Tem12, Tem18, Tem25b} (distinguishing the punctual case $V(\widehat{\AAc}_p(\II)) = \{\widehat{\m}_p\}$ from the non-punctual case $V(\widehat{\AAc}_p(\II)) \neq \{\widehat{\m}_p\}$, Section \ref{sec:descent}), the main task on a general quasi-excellent scheme without ambient derivations is spreading the algebraized center from $X_p$ to a Zariski open neighborhood $U_p \subseteq X$ along $Z_p = \overline{\{p\}}$. Theorem \ref{thm:graded_spreading} gives this spreading via the graded differential calculus on $\gr_{\AAc}(\OO_{U_0})$ (Section \ref{sec:spreading}):

\begin{proposition}[Inductive Extension Step from $U$ to $U \cup U_p$]
\label{prop:inductive_step}
Suppose $U \subsetneq X$ is open on which $\inv(\II)$ takes finitely many values, is upper semicontinuous, and carries canonical algebraic SNC centers on all strata, and let $p$ be a generic point of $X \setminus U$ ($Z_p := \overline{\{p\}}$, $X_p^\circ \subseteq U$).
\begin{enumerate}
    \item $\widehat{\AAc}_p(\II) = \bigoplus_{a \in \Gamma} \widehat{J}_{p,a} t^a$ ($\inv_p(\II) = w_p = (\tilde{a}_1, \dots, \tilde{a}_k)$) descends via $J_{p,a} := \widehat{J}_{p,a} \cap \OO_{X,p}$ to $\AAc_p(\II) = \OO_{X,p}[x_1 t^{1/a_1}, \dots, x_k t^{1/a_k}]^{\inte}$ on $X_p$ with $\AAc_p(\II)\widehat{\OO}_{X,p} = \widehat{\AAc}_p(\II)$, matching the center of invariant $w_p$ on $X_p^\circ$.
    \item There exists an affine open neighborhood $U_p \subseteq X$ of $p$ ($U_p \setminus Z_p \subseteq U$, $Z_p \cap U_p$ regular) to which $x_1, \dots, x_k$ extend as partial SNC parameters adapted to $E$ such that $\AAc_{U_p} := \OO_{U_p}[x_1 t^{1/a_1}, \dots, x_k t^{1/a_k}]^{\inte}$ is $\II|_{U_p}$-admissible, matches the center of invariant $w_p$ on $U_p \setminus Z_p$, and satisfies $\inv_q(\II) = w_p$ and $\AAc_{U_p}\widehat{\OO}_{X,q} = \widehat{\AAc}_q(\II)$ for all $q \in U_p \cap Z_p$.
\end{enumerate}
\end{proposition}

\begin{proof}
(1) For $a \in \Gamma \cap (0, 1]$, Lemma \ref{lem:punctual_descent} (when $V(\widehat{\AAc}_p(\II)) = \{\widehat{\m}_p\}$) or Corollary \ref{cor:generization_semicontinuity} and Proposition \ref{prop:punctured_descent} (when $V(\widehat{\AAc}_p(\II)) \neq \{\widehat{\m}_p\}$) gives $J_{p,a}\widehat{\OO}_{X,p} = \widehat{J}_{p,a}$, and approximating formal generators modulo $\widehat{\m}_p^2$ yields SNC parameters $x_1, \dots, x_k \in \OO_{X,p}$ generating $\AAc_p(\II)$.

(2) By Lemma \ref{lem:j2_parameters} and Corollary \ref{cor:generization_semicontinuity}(3), choose an affine open neighborhood $U_0 \subseteq X$ of $p$ with $U_0 \setminus Z_p \subseteq U$ such that every stratum $S_i \subseteq U$ meeting $U_0$ satisfies $p \in \overline{S_i}$ (so $\inv_{S_i} \le_{\mathrm{lex}} w_p$), and $x_1, \dots, x_k$ extend to partial SNC parameters $(x_1, \dots, x_k, u_{k+1}, \dots, u_r)$ on $U_0$ adapted to $E$ cutting out the regular subschemes $Z_p \cap U_0 = V(x_1, \dots, x_k, u_{k+1}, \dots, u_r)$ and $V(x_1, \dots, x_k)$. Set
\[
\AAc_{U_0} \;:=\; \OO_{U_0}\big[x_1 t^{1/a_1}, \dots, x_k t^{1/a_k}\big]^{\inte} \;=\; \bigoplus_{a \in \Gamma} \JJ_{U_0,a} \, t^a,
\]
so that $(\AAc_{U_0})_p = \AAc_p(\II)$. Since $\II|_{U_0}$ is coherent and $\II_p \subseteq J_{p,1} = (\JJ_{U_0,1})_p$, shrinking $U_0$ around $p$ ensures $\II|_{U_0} t \subseteq \AAc_{U_0}$. Moreover, by (1), $\AAc_{U_0}|_{U_0 \setminus Z_p}$ agrees on $X_p^\circ$ with the canonical center on the stratum of invariant $w_p$ in $U_0 \setminus Z_p$; since both centers are determined by finitely many coherent graded pieces in degrees $\le 1$, the support of their difference on $U_0 \setminus Z_p$ misses $X_p^\circ$, so its closure in $U_0$ misses $p$, and shrinking $U_0$ around $p$ makes them equal on $U_0 \setminus Z_p$. Applying Theorem \ref{thm:graded_spreading} to $\RR = \OO_{U_0}[\II t]$ and $\AAc_{U_0}$ along $Z_p \cap U_0$ yields an affine open $U_p \subseteq U_0$ of $p$ on which $\AAc_{U_p} := \AAc_{U_0}|_{U_p}$ satisfies $\AAc_{U_p}\widehat{\OO}_{X,q} = \widehat{\AAc}_q(\II)$ and $\inv_q(\II) = w_p$ for all $q \in U_p \cap Z_p$.
\end{proof}

\begin{proof}[Proof of Theorem \ref{thm:intro_stratification}]
Starting from $U := X \setminus V(\II)$ ($\inv \equiv (0)$), Proposition \ref{prop:inductive_step} enlarges $U \mapsto U \cup U_p$ while preserving upper semicontinuity (since $\inv_{S_i} \le_{\mathrm{lex}} w_p$ on $U_p \setminus Z_p$ and $\inv \equiv w_p$ on $U_p \cap Z_p$), reaching $U = X$ in finitely many steps by Noetherianity. Faithful flatness glues $\AAc_{\max}(\II)$ on $Z_{\max}(\II)$, and Proposition \ref{prop:semi_invariant_parameters}(1) gives $T$-semi-invariant generation (extending to Deligne--Mumford stacks by \'etale descent via Theorem \ref{thm:equivalence-centers}(2)).
\end{proof}

\section{Global Termination and Proof of Theorem~\ref{thm:intro_main}}
\label{sec:termination}

\begin{proposition}[Pointwise Bound on Invariant Length and Descending Chain Condition {\cite[\S 5.1]{Wlo}; cf.\ \cite{ATW24}}]

\label{prop:pointwise_finiteness}
\leavevmode
\begin{enumerate}
    \item Above any $p \in V(\II) \subset X$, $d_p := \dim \widehat{X}_p = \dim \OO_{X,p} < \infty$. On the $n$-th cobordant blow-up $\widehat{B}_{n+}$ over $\widehat{X}_p$ ($T_n = \mathbb{G}_m^n$), $\dim \widehat{B}_{n+} - \dim T_n = d_p$, and since $T_n$ acts with finite stabilizers preserving $V(\AAc)$, every center $\AAc$ has length
    \begin{equation}
    \label{eq:word_length_bound}
    k = \codim_{\widehat{B}_{n+}} V(\AAc) \;\le\; \dim \widehat{B}_{n+} - \dim T_n \;=\; d_p.
    \end{equation}
    \item For every fixed $d \ge 1$, $\mathcal{I}\mathrm{nv}_{\le d} \subset \bigcup_{k=0}^d (\mathbb{Q}_+)^k$ is well-ordered under $<_{\mathrm{lex}}$.
    \item Consequently, the canonical algorithm over $\widehat{X}_p$ and along any sequence of points over $p \in X$ terminates in finitely many steps.
\end{enumerate}
\end{proposition}

\begin{proof}
(1) Each cobordant blow-up increments both $\dim \widehat{B}_{n+}$ and $\dim T_n$ by $1$, while any $n$-dimensional $T_n$-orbits remain inside $V(\AAc)$, preserving the quotient-dimension control along the tower.

(2) With $a_1 \in \mathbb{Z}_{>0}$ and $L_i := \operatorname{lcm}(a_1,\dots,a_i)$, induction gives $\RR_i = \OO_X[f\, t^b \mid b \in B_i] \subseteq \OO_X[t^{1/L_i}]$ with generators in degrees $b \in B_i$ and the weight-lattice law
\[
a_1 \in \mathbb{Z}_{>0}, \qquad a_{i+1} \in \frac{1}{\operatorname{lcm}(B_i)}\mathbb{Z}_{>0}, \qquad L_i := \operatorname{lcm}(a_1,\dots,a_i).
\]
Each coefficient reduction along $a_{i+1} = \ord_p(\RR_i) \in \frac{1}{\operatorname{lcm}(B_i)}\mathbb{Z}_{>0}$ shifts generator degrees $B_i \subset \frac{1}{L_i}\mathbb{Z}_{>0}$ into
\[
B_{i+1} := C_{1/a_{i+1}}(B_i) = \bigl\{ b - n/a_{i+1} \;\big|\; b \in B_i,\; n \in \mathbb{N},\; n < b a_{i+1} \bigr\} \subseteq \Bigl(\mathbb{Z}\frac{1}{L_i} + \mathbb{Z}\frac{1}{a_{i+1}}\Bigr)_{>0} = \frac{1}{L_{i+1}}\mathbb{Z}_{>0}
\]
(with $L_{i+1} = \operatorname{lcm}(L_i, a_{i+1})$). Hence the set of values of $\mathcal{I}\mathrm{nv}_{\le d}$ given by tuples $(\tilde{a}_1,\dots,\tilde{a}_d)$ of bounded length $d$ satisfies the DCC.

(3) Each effective step strictly decreases the invariant by Corollary~\ref{cor:drop_qe} (cf.\ Corollary~4.8), whereas a step missing the local base contributes only a trivial torus factor.

\end{proof}

\begin{remark}[Unbounded Global Invariant Lengths]
\label{rem:unbounded_word_length}
When $\dim X = \infty$, $d_p = \dim \OO_{X,p}$ is unbounded globally and $\bigcup_{k \ge 0} (\mathbb{Q}_+)^k$ is not well-ordered under \eqref{eq:lex_padding}; global termination therefore combines Proposition \ref{prop:pointwise_finiteness} with ascending Noetherian induction via properness of $B_{m+}/T_m \to X$.
\end{remark}

\begin{lemma}[Clopen Component Separation in Embedded Resolution]
\label{lem:clopen_separation}
For reduced $Y = V(\II_Y) \subset (X, E)$, set $c_{\min} := \min_{\eta \in \Gen(Y)} \codim_X(\eta)$, $Y_{\min}$ the union of components of codimension $c_{\min}$, $Y_{\rem} := \overline{Y \setminus Y_{\min}}$, and $\mathbf{1}_c := (1, \dots, 1)$ ($c$ free $1$'s). Whenever $\max_{q \in Y} \inv_q(\II_Y) \le_{\mathrm{lex}} \mathbf{1}_{c_{\min}}$, we have $\inv_p(\II_Y) = \mathbf{1}_{c_{\min}}$ on $Y_{\min}$, $Y_{\min}$ is regular and SNC with $E$, and $Y = Y_{\min} \amalg Y_{\rem}$.
\end{lemma}

\begin{proof}
For $p \in Y_{\min}$ ($p \in \overline{\{\eta\}}$, $\codim_X(\eta) = c_{\min}$), Corollary \ref{cor:generization_semicontinuity}(3) gives $\mathbf{1}_{c_{\min}} \le_{\mathrm{lex}} \inv_\eta(\II_Y) \le_{\mathrm{lex}} \inv_p(\II_Y) \le_{\mathrm{lex}} \mathbf{1}_{c_{\min}}$, so $\II_Y\widehat{\OO}_{X,p} = (x_1, \dots, x_{c_{\min}})$ is generated by $c_{\min}$ free parameters transverse to $E$, making $Y$ regular, SNC with $E$, and analytically irreducible of codimension $c_{\min}$ at $p$ (so $p \notin Y_{\rem}$).
\end{proof}

\begin{proof}[Proof of Theorem~\ref{thm:intro_main}]
We call a blow-up in the canonical sequence \emph{effective} over a locus $U$ if its center is non-trivial over $U$; we count only effective steps and ignore trivial or inactive restrictions.

Because the algorithm commutes with surjective regular morphisms, and with arbitrary regular morphisms (in particular open embeddings) up to trivial blow-ups, any open cover $\{U_i\}$ of $X$ induces a surjective regular morphism $\bigsqcup_i U_i \to X$. Hence the number of effective blow-ups on $X$ is at most the sum of those on the $U_i$, and every effective step restricts to a non-trivial blow-up on at least one chart.

To prove global termination on $X$ (even when $\dim X = \infty$), take $U \subseteq X$ maximal among the open subsets over which the algorithm admits only finitely many effective steps, starting from $U := X \setminus V(\II)$ in~(1) (and $U := U_Y$ in~(2)). If $U \subsetneq X$, pick a generic point $\nu$ of $X \setminus U$; by pointwise finiteness (Proposition~\ref{prop:pointwise_finiteness}), the algorithm has only finitely many effective steps over $\nu$. Choose an open set $U' \subseteq X$ with $U \cup \{\nu\} \subseteq U'$. At each stage let $w$ be the maximum of the invariant over $U\cup\{\nu\}$ on the locus still to be resolved. By upper semicontinuity the subset of the unresolved locus over $U'$ where the invariant is $>_{\mathrm{lex}} w$ is closed and torus-invariant. Its image in $U'$ is closed, since the geometric quotient is proper over $U'$, and misses $U\cup\{\nu\}$. Removing this image from $U'$, we may assume that the maximal center meets the inverse image of $U\cup\{\nu\}$.

Thus each effective step is effective over $U$ or over $\nu$, so there are only finitely many such steps. Once the locus still to be resolved misses the inverse image of $U\cup\{\nu\}$, we remove its closed image from $U'$ as well. This gives an open $U'\supsetneq U$ with finitely many effective steps, contradicting maximality. Hence $U=X$.

In~(2), Lemma~\ref{lem:clopen_separation} separates the components of codimension $c$; repeating the argument with the remaining components yields only finitely many stages, since $Y$ has finitely many irreducible components. This establishes~(1) and~(2). The same restriction argument, with clopen components omitted once resolved, gives~(4) for the weighted constructions. Finally, for~(3), applying functorial destackification~\cite{Ber17,BR19} or locally toric resolution~\cite{Wlo22} separately to the two outputs yields the classical projective birational morphisms.
\end{proof}

\section{Functorial Non-Embedded SNC Resolution}
\label{sec:non_embedded}

Let $Y$ be a reduced quasi-excellent Noetherian scheme over $\mathbb{Q}$ with effective Cartier divisors $D = (D_1, \dots, D_s)$ (plus accumulated SNC exceptional boundary $E_Y$). We say that $(Y,D)$ is SNC-regular at $p$ if $Y$ is regular at $p$ and local equations of the members of $D\cup E_Y$ passing through $p$ form part of a regular system of parameters at $p$. Because $Y$ is reduced and quasi-excellent, $(Y, D)$ is generically SNC-regular (so $(Y, D)_{\reg}$ is dense open by J-2) and remains reduced under strict transforms, allowing the resolution algorithm to run on $(Y, D)$.

\subsection{Formal Embeddings, Extensions, and Intrinsic Centers}

Assume first that $Y$ is \emph{formally equidimensional} (at every $\nu \in Y$, all minimal primes of $\widehat{\OO}_{Y,\nu}$ have coheight $\dim \widehat{\OO}_{Y,\nu}$). At each $\nu \in Y$, we embed $\widehat{Y}_\nu := \Spec(\widehat{\OO}_{Y,\nu})$ formally as follows:
\begin{enumerate}
    \item \emph{Formal SNC embeddings adapted to $D \cup E_Y$:}
    Let $f_1, \dots, f_{d_\nu} \in \m_{Y,\nu}$ define the ordered components of $D \cup E_Y$ through $\nu$. Choosing a coefficient field $K(\nu) \subset \widehat{\OO}_{Y,\nu}$ (\cite[Thm.~29.7]{Mat}) and extending to generators $f_1, \dots, f_k$ of $\widehat{\m}_{Y,\nu}$ yields a continuous $K(\nu)$-epimorphism
    \begin{equation}
    \label{eq:formal_embedding}
    \pi_\nu : \widehat{A}_\nu := K(\nu)[[u_1, \dots, u_k]] \;\twoheadrightarrow\; \widehat{\OO}_{Y,\nu}, \qquad u_i \longmapsto f_i, \qquad I_\nu := \ker(\pi_\nu) \subseteq \m_{\widehat{A}_\nu},
    \end{equation}
    embedding $\widehat{Y}_\nu = V(I_\nu) \hookrightarrow (\widehat{X}_\nu, \widehat{E}_\nu)$ ($\widehat{X}_\nu := \Spec \widehat{A}_\nu$, $\widehat{E}_\nu := V(u_1 \cdots u_{d_\nu})$, with $u_1, \dots, u_{d_\nu}$ divisorial and $u_{d_\nu+1}, \dots, u_k$ free) of pure codimension $c_\nu := k - \dim \widehat{\OO}_{Y,\nu}$. Since $\ord_\nu(I_\nu) \ge 1$, the maximal center $\widehat{\AAc}_{\JJ} = \widehat{A}_\nu[x_1 t^{1/a_1}, \dots, x_r t^{1/a_r}]^{\inte} = \bigoplus_{a \in \Gamma} \widehat{J}_a t^a$ of $I_\nu$ has $1 \le a_1 \le \dots \le a_r$.

    \item \emph{Free extensions and common domination:}
    Adjoining free variables $u_{k+1}, \dots, u_m \mapsto \bar{g}_j = \pi_\nu(g_j) \in \widehat{\m}_{Y,\nu}$ ($g_j \in \m_{\widehat{A}_\nu}$) defines a \emph{free extension} $\pi'_\nu : \widehat{A}'_\nu := \widehat{A}_\nu[[u_{k+1}, \dots, u_m]] \twoheadrightarrow \widehat{\OO}_{Y,\nu}$ with $\widehat{E}'_\nu = V(u_1 \cdots u_{d_\nu})$ and $I'_\nu := \ker(\pi'_\nu) = (I_\nu, z_{k+1}, \dots, z_m) \subset \widehat{A}_\nu[[z_{k+1}, \dots, z_m]]$, where $z_j := u_j - g_j$ are free parameters. Any two adapted formal SNC embeddings $\pi_1 : K_1[[u_1, \dots, u_k]] \twoheadrightarrow \widehat{\OO}_{Y,\nu}$ and $\pi_2 : K_2[[v_1, \dots, v_{k'}]] \twoheadrightarrow \widehat{\OO}_{Y,\nu}$ are dominated by a common free extension $\widehat{A}_{12} = K(\nu)[[w_1, \dots, w_{d_\nu}, u_{d_\nu+1}, \dots, u_k, v_{d_\nu+1}, \dots, v_{k'}]] \twoheadrightarrow \widehat{\OO}_{Y,\nu}$, after lifting $K_2 \hookrightarrow \widehat{A}_1$ by formal smoothness in $\operatorname{char} 0$ and rescaling $v_i$ by units in $\widehat{A}_2^\times$ so $\pi_1(u_i) = \pi_2(v_i)$ ($1 \le i \le d_\nu$).
\end{enumerate}

\begin{lemma}[Embedding-Independence of $\widetilde{\inv}_\nu$ and $\widehat{\AAc}_{Y,\nu}$ {\cite[\S 5]{Wlo}}]
\label{lem:embedding_independence}
For any free extension $\widehat{A}_\nu \hookrightarrow \widehat{A}'_\nu$ with maximal centers $\widehat{\AAc}_{\JJ}$ on $\widehat{X}_\nu$ and $\widehat{\AAc}_{\JJ'}$ on $\widehat{X}'_\nu$:
\begin{enumerate}
    \item Extracting the free parameters $z_{k+1}, \dots, z_m$ as free weight-$1$ maximal contacts gives
    \begin{equation}
    \label{eq:center_extension}
    \widehat{\AAc}_{\JJ'} \;=\; \widehat{A}'_\nu\big[z_{k+1} t, \dots, z_m t, \, \widehat{\AAc}_{\JJ}\big]^{\inte},
    \end{equation}
    so the \emph{non-embedded invariant} (attaining its minimum $[()_0] = [(1, \dots, 1)_c]$ precisely on $(Y, D)_{\reg}$)
    \[
    \widetilde{\inv}_\nu(Y, D) \;:=\; \big[\inv_\nu(I_\nu)\big]_{c_\nu} \quad \bmod \quad (\tilde{b}_1, \dots, \tilde{b}_r)_c \sim (\underbrace{1, \dots, 1}_{m-k}, \tilde{b}_1, \dots, \tilde{b}_r)_{c+m-k}
    \]
    is independent of the formal embedding.
    \item Since $z_j t \in I'_\nu t$ maps to $0$, the \emph{formal intrinsic center filtration} on $\widehat{Y}_\nu$,
    \[
    \widehat{\AAc}_{Y,\nu} \;:=\; \widehat{\AAc}_{\JJ}\big|_{\widehat{Y}_\nu} \;=\; \bigoplus_{a \in \Gamma} \widehat{J}_{Y,\nu,a} \, t^a, \qquad \widehat{J}_{Y,\nu,a} := (\widehat{J}_a + I_\nu)/I_\nu,
    \]
    is independent of the embedding, and the strict transform of $\widehat{Y}_\nu$ in $\widehat{B}_+$ coincides with $\widehat{B}_{Y,+} := \Spec_{\widehat{Y}_\nu}(\widehat{\AAc}_{Y,\nu}^{\ext}) \setminus V(\widehat{\AAc}_{Y,\nu,>0})$.
\end{enumerate}
\end{lemma}

\begin{remark}[Localization and Formal Equidimensionality]
\label{rem:localization_equidim}
When $Y$ is formally equidimensional, universal catenarity of $\widehat{X}_p$ gives $\codim((\widehat{Y}_p)_Q, (\widehat{X}_p)_{\widetilde{Q}}) = c_p$ for every $Q \in \widehat{Y}_p$ over $\nu \in Y_p$, so Corollary \ref{cor:generization_semicontinuity} gives $\widetilde{\inv}_\nu(Y, D) = \widetilde{\inv}_Q(\widehat{Y}_p, \widehat{D}_p) \le_{\mathrm{lex}} \widetilde{\inv}_p(Y, D)$.
\end{remark}

\subsection{Intrinsicness of \texorpdfstring{$\gr_{\widehat{\AAc}_{Y,\nu}}$}{gr(AY)} and Reduction to Section~\ref{sec:spreading}}

A formal SNC embedding $\pi_\nu : \widehat{A}_\nu \twoheadrightarrow \widehat{\OO}_{Y,\nu}$ ($I_\nu = \ker\pi_\nu$) is \emph{minimal} if $I_\nu$ contains no free linear parameter (keeping the $d_\nu$ divisorial equations of $D \cup E_Y$ and minimal free generators of $\widehat{\m}_{Y,\nu}$); every formal SNC embedding $\pi'_\nu : \widehat{A}'_\nu \twoheadrightarrow \widehat{\OO}_{Y,\nu}$ is a free extension of a minimal one by weight-$1$ free parameters $z_j \in I'_\nu$ (Lemma~\ref{lem:embedding_independence}). For a minimal embedding, the maximal center $\widehat{\AAc} := \widehat{\AAc}_\nu(I_\nu) = \widehat{A}_\nu[x_1 t^{1/a_1}, \dots, x_r t^{1/a_r}]^{\inte} = \bigoplus_{a \in \Gamma} \widehat{J}_a t^a$ ($1 \le a_1 \le \dots \le a_r$) has no free generator $x_i$ in $I_\nu$ (while any divisorial $u_i \in I_\nu$ has symbol $1_+ > 1$ and is fixed by $D \cup E_Y$). With $\widehat{V}_\nu := V(\widehat{\AAc}_{Y,\nu}) = V(\widehat{\AAc})$, $\widehat{J}_{>a} := \bigcup_{b > a} \widehat{J}_b$, $\widehat{J}_{Y,\nu,>a} := \bigcup_{b > a} \widehat{J}_{Y,\nu,b}$, ambient initial classes $\bar{x}_i := x_i \bmod \widehat{J}_{>1/a_i} \in \widehat{J}_{1/a_i}/\widehat{J}_{>1/a_i}$, and images $x_{Y,i} := \pi_\nu(x_i) \in \widehat{J}_{Y,\nu, 1/a_i}$, $\bar{x}_{Y,i} := x_{Y,i} \bmod \widehat{J}_{Y,\nu, >1/a_i}$, set
\begin{align*}
\gr(\widehat{\AAc}) \;=\; \gr_{\widehat{\AAc}}(\widehat{A}_\nu) &\;:=\; \bigoplus_{a \in \Gamma} (\widehat{J}_a/\widehat{J}_{>a})\, t^a \;\cong\; \OO_{\widehat{V}_\nu}\big[\bar{x}_1 t^{1/a_1}, \dots, \bar{x}_r t^{1/a_r}\big], \\
\gr_{\widehat{\AAc}_{Y,\nu}}(\widehat{\OO}_{Y,\nu}) &\;:=\; \bigoplus_{a \in \Gamma} (\widehat{J}_{Y,\nu,a}/\widehat{J}_{Y,\nu,>a})\, t^a.
\end{align*}

\begin{proposition}[Intrinsicness of $\gr_{\widehat{\AAc}_{Y,\nu}}$]
\label{prop:graded_intrinsic}
For any minimal formal SNC embedding $\pi_\nu : \widehat{A}_\nu \twoheadrightarrow \widehat{\OO}_{Y,\nu}$ ($I_\nu = \ker\pi_\nu$, containing no free linear parameters):
\begin{enumerate}
    \item $\gr_{\widehat{\AAc}_{Y,\nu}}(\widehat{\OO}_{Y,\nu})$ is intrinsic to $\widehat{\OO}_{Y,\nu}$ and independent of the minimal embedding. Since $I_\nu \subseteq \widehat{J}_1 \subseteq \widehat{J}_{>a}$ for $0 \le a < 1$, the map $\bar{x}_i t^{1/a_i} \mapsto \bar{x}_{Y,i} t^{1/a_i}$ induces canonical isomorphisms
    \begin{equation}
    \label{eq:grad_less_1_iso}
    \widehat{J}_a / \widehat{J}_{>a} \;\xrightarrow{\;\sim\;}\; \widehat{J}_{Y,\nu,a} / \widehat{J}_{Y,\nu,>a} \qquad (0 \le a < 1),
    \end{equation}
    Since the embedding is minimal, all free generators
have weights $1/a_i<1$ and are recovered from
\eqref{eq:grad_less_1_iso}, while the divisorial
parameters are prescribed by the components of
$D\cup E_Y$.    \item Consequently, the polynomial algebra $\gr(\widehat{\AAc}) = \OO_{\widehat{V}_\nu}[\bar{x}_1 t^{1/a_1}, \dots, \bar{x}_r t^{1/a_r}]$ together with the exact sequence of graded $\OO_{\widehat{V}_\nu}$-algebras given by $\bar{x}_i t^{1/a_i} \mapsto \bar{x}_{Y,i} t^{1/a_i}$,
    \begin{equation}
    \label{eq:gr_quotient_initial}
    0 \longrightarrow \mathcal{K}_\nu \longrightarrow \gr(\widehat{\AAc}) = \OO_{\widehat{V}_\nu}\big[\bar{x}_1 t^{1/a_1}, \dots, \bar{x}_r t^{1/a_r}\big] \longrightarrow \gr_{\widehat{\AAc}_{Y,\nu}}(\widehat{\OO}_{Y,\nu}) \longrightarrow 0
    \end{equation}
    (where $\mathcal{K}_\nu := \bigoplus_{b \ge 1} ((I_\nu \cap \widehat{J}_b + \widehat{J}_{>b})/\widehat{J}_{>b})\, t^b \subset \gr(\widehat{\AAc})$ is the graded ideal of all $\widehat{\AAc}$-initial forms of $I_\nu$, whose degree-$1$ piece is $\mathcal{K}_{\nu, 1} = \init_{\widehat{\AAc}}(I_\nu)\, t = ((I_\nu + \widehat{J}_{>1})/\widehat{J}_{>1})\, t$), depends only on $(Y, D)$ and is independent of the minimal embedding.
\end{enumerate}
\end{proposition}

\begin{proof}
(1)--(2) By Lemma~\ref{lem:embedding_independence}(2), $\widehat{\AAc}_{Y,\nu}$ and $\gr_{\widehat{\AAc}_{Y,\nu}}(\widehat{\OO}_{Y,\nu})$ depend only on $(Y, D)$. Because $I_\nu \subseteq \widehat{J}_1 \subseteq \widehat{J}_{a + 1/w} = \widehat{J}_{>a}$ for $0 \le a < 1$, quotienting by $I_\nu$ leaves $\widehat{J}_a/\widehat{J}_{>a}$ unchanged for $a < 1$, giving \eqref{eq:grad_less_1_iso} with $\bar{x}_i \mapsto \bar{x}_{Y,i}$. Since $I_\nu$ contains no free linear parameters (while divisorial boundary parameters are specified by the ordered components of $D \cup E_Y$), the free $\OO_{\widehat{V}_\nu}$-modules of indecomposable generators $\bigoplus_{a_i = a} \OO_{\widehat{V}_\nu}\bar{x}_i t^{1/a}$ in gradations $1/a \in (0, 1]$ are recovered intrinsically from $\gr_{\widehat{\AAc}_{Y,\nu}}(\widehat{\OO}_{Y,\nu})$ (via $\bar{x}_{Y,i}$ together with the Cartier components of $D \cup E_Y$), determining $\gr(\widehat{\AAc})$, the surjection $\bar{x}_i t^{1/a_i} \mapsto \bar{x}_{Y,i} t^{1/a_i}$, its kernel $\mathcal{K}_\nu$, and $\mathcal{K}_{\nu, 1} = \init_{\widehat{\AAc}}(I_\nu)\, t$ in \eqref{eq:gr_quotient_initial}.
\end{proof}

\subsection{Gradation of Algebraic Centers}

While the local schemes $Y_\nu := \Spec(\OO_{Y,\nu})$ cannot in general be embedded into regular schemes (and consequently do not carry ambient algebraic centers), their associated graded algebras can be represented algebraically as quotients of regular graded polynomial rings over their support. Geometrically, this embeds the \emph{weighted normal cone} $C_{\AAc_Y}(Y) := \Spec_V(\gr_{\AAc_Y}(\OO_Y))$ of $Y$ along $V$ into a regular \emph{weighted normal bundle} $W = \Spec_V(\OO_V[\bar{u}_1, \dots, \bar{u}_r]) \cong \mathbb{A}^r_V$ (in independent polynomial coordinates $\bar{u}_1, \dots, \bar{u}_r$ over $\OO_V$), reducing maximal admissibility of an intrinsic center on $Y$ directly to embedded maximal admissibility on the regular ambient scheme $W$.

\begin{lemma}[Algebraization and Extension of the Intrinsic Center]
\label{lem:algebraization_intrinsic_center}
Let $\widehat{\AAc}_{Y,\nu} = \bigoplus_{a \in \Gamma} \widehat{J}_{Y,\nu,a}\, t^a$ be the formal intrinsic center filtration on $\widehat{Y}_\nu = \Spec(\widehat{\OO}_{Y,\nu})$, obtained from a minimal formal SNC embedding $\pi_\nu : \widehat{A}_\nu \twoheadrightarrow \widehat{\OO}_{Y,\nu}$ with maximal center $\widehat{\AAc} = \widehat{A}_\nu[x_1 t^{1/a_1}, \dots, x_r t^{1/a_r}]^{\inte}$ ($1 \le a_1 \le \dots \le a_r$) and images $x_{Y,i} := \pi_\nu(x_i) \in \widehat{J}_{Y,\nu, 1/a_i}$. Assume that $\widehat{\AAc}_{Y,\nu}$ descends to an algebraic center filtration $\AAc_{Y,\nu} = \bigoplus_{a \in \Gamma} J_{Y,\nu,a}\, t^a$ on $Y_\nu = \Spec(\OO_{Y,\nu})$ satisfying $\widehat{\AAc}_{Y,\nu} = \AAc_{Y,\nu}\widehat{\OO}_{Y,\nu}$.

Then there exist elements $u_{Y,i} \in J_{Y,\nu, 1/a_i}$ ($1 \le i \le r$, $a_i \ge 1$)---each either a local defining equation of a divisorial component of $D \cup E_Y$ containing $\nu$, or satisfying $x_{Y,i} - u_{Y,i} \in \widehat{\m}_{Y,\nu}^2$ and approximating $\bar{x}_{Y,i}$ modulo $\widehat{\m}_{Y,\nu}\widehat{J}_{Y,\nu, 1/a_i} + \widehat{J}_{Y,\nu, >1/a_i}$---such that:
\begin{enumerate}
    \item $\AAc_{Y,\nu}^{\ext}$ is generated over $\OO_{Y,\nu}[t^{-1/w}]$ by $u_{Y,1} t^{1/a_1}, \dots, u_{Y,r} t^{1/a_r}$, and $\AAc_{Y,\nu} = (\AAc_{Y,\nu}^{\ext})_{\ge 0}$;
    \item extending $u_{Y,1}, \dots, u_{Y,r}$ to an affine open neighborhood $U_0 \subseteq Y$ of $\nu$ defines $\AAc_{Y, U_0}^{\ext} := \OO_{U_0}[t^{-1/w}, u_{Y,1} t^{1/a_1}, \dots, u_{Y,r} t^{1/a_r}]$ and $\AAc_{Y, U_0} := (\AAc_{Y, U_0}^{\ext})_{\ge 0} = \bigoplus_{a \in \Gamma} \overline{J}_{Y,a}\, t^a$ with $(\overline{J}_{Y,a})_\nu = J_{Y,\nu,a}$, such that $Z := \overline{\{\nu\}} \cap U_0$ and $V := V(\overline{J}_{Y,>0}) = V(u_{Y,1}, \dots, u_{Y,r}) \supseteq Z$ are regular closed subschemes of $U_0$. The remaining divisorial equations, i.e., those of the members of $D\cup E_Y$ not containing $V$, define an SNC boundary on $V$.
\end{enumerate}
\end{lemma}

\begin{proof}
Since $\widehat{\AAc}^{\ext} = \widehat{A}_\nu[t^{-1/w}, x_1 t^{1/a_1}, \dots, x_r t^{1/a_r}]$, its quotient $\widehat{\AAc}_{Y,\nu}^{\ext}$ is generated over $\widehat{\OO}_{Y,\nu}[t^{-1/w}]$ by $x_{Y,1} t^{1/a_1}, \dots, x_{Y,r} t^{1/a_r}$. Choosing $u_{Y,i} \in J_{Y,\nu, 1/a_i}$ as above (using the Cartier equation for divisorial components of $D \cup E_Y$ through $\nu$, and approximating free $x_{Y,i}$ modulo $\widehat{\m}_{Y,\nu}^2$ and $\widehat{J}_{Y,\nu, >1/a_i}$), Nakayama's lemma and faithful flatness of $\OO_{Y,\nu} \to \widehat{\OO}_{Y,\nu}$ imply that $u_{Y,1} t^{1/a_1}, \dots, u_{Y,r} t^{1/a_r}$ generate $\AAc_{Y,\nu}^{\ext}$ over $\OO_{Y,\nu}[t^{-1/w}]$, giving~(1). Extending them to $U_0$ yields $(\overline{J}_{Y,a})_\nu = J_{Y,\nu,a}$, and since $\sqrt{J_{Y,\nu,>0}} = (u_{Y,1}, \dots, u_{Y,r})$ at $\nu$ with $\OO_{\widehat{V}_\nu}$ regular, faithful flatness and J-2 (Lemma~\ref{lem:j2_parameters}) give~(2) after shrinking $U_0$. Indeed, the remaining divisorial equations form part of a regular system of parameters on $\widehat{V}_\nu$, hence also on $V$ at $\nu$ by faithful flatness. Applying Lemma~\ref{lem:j2_parameters} on $V$ to each subset of these equations and shrinking $U_0$ gives the last assertion.
\end{proof}

\begin{lemma}[Graded Presentation and Lifting to Minimal Formal Embeddings]
\label{prop:graded_intrinsic3}
In the setting of Lemma~\ref{lem:algebraization_intrinsic_center}, after shrinking the affine open neighborhood $U_0 \ni \nu$, sending independent variables $\bar{u}_i t^{1/a_i}$ to the initial classes $\bar{u}_{Y,i} t^{1/a_i}$ ($\bar{u}_{Y,i} := u_{Y,i} \bmod \overline{J}_{Y, >1/a_i}$) algebraizes \eqref{eq:gr_quotient_initial} over $U_0$:
\begin{equation}
\label{eq:algebraic_gr_presentation}
0 \longrightarrow \mathcal{K} \longrightarrow \gr_{\mathrm{amb}} := \OO_V\big[\bar{u}_1 t^{1/a_1}, \dots, \bar{u}_r t^{1/a_r}\big] \longrightarrow \gr_{\AAc_{Y, U_0}}(\OO_{U_0}) \longrightarrow 0,
\end{equation}
with $\mathcal{K} = \bigoplus_{b \ge 1} \mathcal{K}_b\, t^b$ concentrated in degrees $b\ge 1$. Moreover, at every point $q \in V$ (in particular, for every $q \in U_0 \cap \overline{\{\nu\}}$):
\begin{itemize}
    \item along any minimal formal SNC embedding $\pi_q:\widehat{A}_q\twoheadrightarrow\widehat{\OO}_{Y,q}$ ($I_q=\ker\pi_q$), there exist lifts $u_1,\dots,u_r$ of $u_{Y,1},\dots,u_{Y,r}$, with the divisorial equations lifted to the corresponding divisorial parameters, forming part of an adapted regular system of parameters on $\widehat{X}_q = \Spec \widehat{A}_q$ generating an $I_q$-admissible formal center $\widehat{\AAc}_q = \widehat{A}_q[u_1 t^{1/a_1}, \dots, u_r t^{1/a_r}]^{\inte}$ that restricts to $\AAc_{Y, U_0}\widehat{\OO}_{Y,q}$;
    \item $\mathcal{K}_1 \OO_{\widehat{V}_q} = \init_{\widehat{\AAc}_q}(I_q)\, t$, and $\widehat{\AAc}_q = \widehat{\AAc}_q(I_q)$ if and only if $\gr(\widehat{\AAc}_q)$ is graded maximal admissible for $\OO_{\widehat{V}_q}[\mathcal{K}_1]$, equivalently if and only if $\gr_{\mathrm{amb}}$ is graded maximal admissible for $\OO_V[\mathcal{K}_1]$ at $q \in V$.
\end{itemize}
\end{lemma}

\begin{proof}
By Lemma~\ref{lem:algebraization_intrinsic_center}, reducing the extended Rees algebra modulo $t^{-1/w}$ gives the epimorphism in \eqref{eq:algebraic_gr_presentation}. At $\nu$, completion identifies it with \eqref{eq:gr_quotient_initial} written in the generators $\bar{u}_{Y,i}t^{1/a_i}$. Indeed, for each weight $<1$ the change of generators modulo decomposables is invertible by the choice of the $u_{Y,i}$ and Nakayama's lemma, while the divisorial equations are fixed up to units. Thus, by faithful flatness, $\mathcal{K}_{b,\nu}=0$ for $b<1$. Since there are only finitely many such degrees in $\Gamma$ and each $\mathcal{K}_b$ is coherent, we may assume, after shrinking $U_0$, that $\mathcal{K}_b=0$ for $b<1$ on $V$.

Now fix $q\in V$. Choose a regular system of parameters $z_1,\dots,z_s$ of $\OO_{\widehat{V}_q}$ adapted to the remaining boundary and lift them to $\widehat{\OO}_{Y,q}$, preserving the divisorial equations. Since the $u_{Y,i}$ generate the ideal of $\widehat{V}_q$ in $\widehat{Y}_q$, we obtain an epimorphism
\[
\pi:B:=K(q)[[z_1,\dots,z_s,u_1,\dots,u_r]]
\twoheadrightarrow\widehat{\OO}_{Y,q},\qquad
u_i\longmapsto u_{Y,i}.
\]
Put $I=\ker\pi$ and
\[
\widehat{\AAc}:=B[u_1t^{1/a_1},\dots,u_rt^{1/a_r}]^{\inte}
=\bigoplus_a\widehat{J}_a t^a.
\]
By construction $\widehat{\AAc}$ restricts to $\AAc_{Y,U_0}\widehat{\OO}_{Y,q}$, and the induced map
\[
\gr(\widehat{\AAc})=
\OO_{\widehat{V}_q}[\bar{u}_1t^{1/a_1},\dots,\bar{u}_rt^{1/a_r}]
\twoheadrightarrow
\gr_{\AAc_{Y,U_0}\widehat{\OO}_{Y,q}}(\widehat{\OO}_{Y,q})
\]
is obtained from \eqref{eq:algebraic_gr_presentation} by completion at $q$.

Since $\mathcal{K}_b=0$ for $b<1$, we have $I\subseteq\widehat{J}_1$, for otherwise the initial form of some element of $I$ would give a nonzero relation of degree $<1$. Thus $\widehat{\AAc}$ is $I$-admissible. Moreover, all free $u_i$ have weights $1/a_i<1$, so the linear part of any element of $\widehat{J}_1$ is a linear combination of divisorial parameters. Hence the embedding is minimal.

We may therefore identify $B$ with $\widehat{A}_q$ over $\widehat{\OO}_{Y,q}$. Indeed, lifting the coefficient field as above and the divisorial equations to the corresponding divisorial parameters up to units, we lift the remaining free parameters arbitrarily. By minimality their classes give bases of the cotangent space of $\widehat{\OO}_{Y,q}$ modulo the classes of the divisorial equations in either presentation. Thus the resulting map $B\to\widehat{A}_q$ induces an isomorphism on cotangent spaces and is an isomorphism. This gives the desired lifts and the $I_q$-admissible center $\widehat{\AAc}_q$. In degree $1$ we obtain
\[
\mathcal{K}_1\OO_{\widehat{V}_q}
=\frac{I_q+\widehat{J}_{>1}}{\widehat{J}_{>1}}\,t
=\init_{\widehat{\AAc}_q}(I_q)\,t.
\]

Finally, Proposition~\ref{prop:graded_maximality_embedded} applied to $\RR = \widehat{A}_q[I_q t]$ (where $\init_{\widehat{\AAc}_q}(\RR) = \OO_{\widehat{V}_q}[\init_{\widehat{\AAc}_q}(I_q)\, t] = \OO_{\widehat{V}_q}[\mathcal{K}_1]$) gives $\widehat{\AAc}_q = \widehat{\AAc}_q(I_q)$ if and only if $\gr(\widehat{\AAc}_q)$ is graded maximal admissible for $\OO_{\widehat{V}_q}[\mathcal{K}_1]$, and equivalently if and only if $\gr_{\mathrm{amb}}$ is graded maximal admissible for $\OO_V[\mathcal{K}_1]$ at $q \in V$.
\end{proof}

\subsection{Global Stratification and Proof of Theorem~\ref{thm:intro_non_embedded}}

\begin{theorem}[Global Stratification on Formally Equidimensional $Y$]
\label{thm:non_embedded_stratification}
For formally equidimensional $(Y, D)$, $p \mapsto \widetilde{\inv}_p(Y, D)$ takes finitely many values and is Zariski upper semicontinuous on $Y$, with a unique globally glued canonical algebraic center $\AAc_{Y,\max}$ on $Z_{\max}(Y, D)$.
\end{theorem}

\begin{proof}
We run ascending Noetherian induction on Zariski open subsets $U \subseteq Y$ having the property that $\widetilde{\inv}(Y, D)|_U$ takes finitely many values, is Zariski upper semicontinuous on $U$, and carries a unique glued canonical algebraic center on each invariant stratum of $U$. To start the induction, since $Y$ is reduced and satisfies J-2, the SNC-regular locus $U := (Y, D)_{\reg} \subseteq Y$ is dense open in $Y$, and on $U$ we have $\widetilde{\inv}_q(Y, D) \equiv [()_0]$, so no blow-up is required.

Suppose $U \subsetneq Y$ satisfies the inductive property, and pick a generic point $\nu$ of the closed complement $Y \setminus U$ ($Z_0 := \overline{\{\nu\}}$, $Y_\nu^\circ \subseteq U$, $w_\nu := \widetilde{\inv}_\nu(Y, D)$). Remark~\ref{rem:localization_equidim} gives generization semicontinuity $\widetilde{\inv}_\xi(Y, D) \le_{\mathrm{lex}} \widetilde{\inv}_p(Y, D)$ for $p \in \overline{\{\xi\}}$ via formal SNC embeddings $\widehat{Y}_p \hookrightarrow (\widehat{X}_p, \widehat{E}_p)$ and the G-ring property, while Lemma~\ref{lem:punctual_descent} (when $V(\widehat{\AAc}_{Y,\nu}) = \{\widehat{\m}_{Y,\nu}\}$) or Proposition~\ref{prop:punctured_descent} (using the inductive algebraic center on $Y_\nu^\circ \subseteq U$) descends $\widehat{\AAc}_{Y,\nu} = \bigoplus_{a \in \Gamma} \widehat{J}_{Y,\nu,a} t^a$ on $\widehat{Y}_\nu$ to the algebraic center filtration $\AAc_{Y,\nu} := \bigoplus_{a \in \Gamma} J_{Y,\nu,a} t^a$ ($J_{Y,\nu,a} := \widehat{J}_{Y,\nu,a} \cap \OO_{Y,\nu}$) on $Y_\nu = \Spec\OO_{Y,\nu}$. Indeed, on $Y_\nu^\circ$ the stratum of invariant $w_\nu$ is closed. Extend its center by the unit filtration ideals off this stratum. By Corollary~\ref{cor:generization_semicontinuity} applied in the formal ambient scheme and Lemma~\ref{lem:embedding_independence}, its pullback to the punctured spectrum of $\widehat{\OO}_{Y,\nu}$ agrees with the restriction of $\widehat{\AAc}_{Y,\nu}$.

Applying Lemma~\ref{prop:graded_intrinsic3} to $\AAc_{Y,\nu}$ and shrinking the resulting affine open neighborhood $U_0 \ni \nu$ (excising other components of $Y \setminus U$, closures $\overline{S_i}$ of strata $S_i \subseteq U$ with $\nu \notin \overline{S_i}$, and components of $D \cup E_Y$ not containing $\nu$), we obtain $\AAc_{Y, U_0} = \bigoplus_{a \in \Gamma} \overline{J}_{Y,a} t^a$ on $U_0$ with $U_0 \setminus Z_0 \subseteq U$, $Z := Z_0 \cap U_0$ and $V := V(\overline{J}_{Y,>0}) = V(u_{Y,1}, \dots, u_{Y,r}) \supseteq Z$ regular, every stratum $S_i \subseteq U$ meeting $U_0$ satisfying $\nu \in \overline{S_i}$ and hence $\widetilde{\inv}_{S_i} \le_{\mathrm{lex}} w_\nu$, $\AAc_{Y, U_0}|_{U_0 \setminus Z_0}$ matching the canonical center on the stratum of invariant $w_\nu$ in $U_0 \setminus Z_0$, and the algebraic graded presentation \eqref{eq:algebraic_gr_presentation} over $\gr_{\mathrm{amb}} = \OO_V[\bar{u}_1 t^{1/a_1}, \dots, \bar{u}_r t^{1/a_r}]$.

By Lemma~\ref{prop:graded_intrinsic3}, at every $q \in V$, $\AAc_{Y, U_0}\widehat{\OO}_{Y,q}$ lifts along a minimal formal SNC embedding $\pi_q : \widehat{A}_q \twoheadrightarrow \widehat{\OO}_{Y,q}$ ($I_q = \ker\pi_q$) to an $I_q$-admissible center $\widehat{\AAc}_q$ on $\widehat{X}_q = \Spec \widehat{A}_q$.

It remains to show that $\widetilde{\inv}_q(Y,D)$
is constant along $Z$, after shrinking $U_0$ around
$\nu$. For $q \in Z$, formal equidimensionality of
$Y$ and regularity of $V$ give
\[
\dim \OO_{Y,q}-\dim \OO_{Y,\nu}
=\dim \OO_{Z,q}
=\dim \OO_{V,q}-\dim \OO_{V,\nu}.
\]
Consequently,
\[
c_q=r+\dim\OO_{V,q}-\dim\OO_{Y,q}
=r+\dim\OO_{V,\nu}-\dim\OO_{Y,\nu}
=c_\nu.
\]
Moreover,  we have $\widehat{\AAc}_q = \widehat{\AAc}_q(I_q)$ if and only if $\gr_{\mathrm{amb}}$ is graded maximal admissible for $\OO_V[\mathcal{K}_1]$ at $q$.

At $\nu$, both $\widehat{\AAc}_\nu$ and $\widehat{\AAc}_\nu(I_\nu)$ are $I_\nu$-admissible and restrict to $\widehat{\AAc}_{Y,\nu}$. Thus their filtration ideals in degrees $0<a\le 1$ coincide, being the inverse images of $\widehat{J}_{Y,\nu,a}$ under $\pi_\nu$. Since the two extended Rees algebras are generated in positive degrees $\le 1$ over $\widehat{A}_\nu[t^{-1/w}]$, the centers coincide. Hence $\gr_{\mathrm{amb}}$ is graded maximal admissible for $\OO_V[\mathcal{K}_1]$ at $\nu$.

Theorem~\ref{thm:graded_spreading} (applied to $\OO_W[\mathcal{K}_1]$ and $(\OO_W \cdot \gr_{\mathrm{amb}})^{\inte}$ on $W = \Spec_V(\OO_V[\bar{u}_1, \dots, \bar{u}_r])$ along $Z \subseteq V$) yields a principal open $U_\nu \subseteq U_0$ of $\nu$ such that $\gr_{\mathrm{amb}}$ is graded maximal admissible for $\OO_V[\mathcal{K}_1]$ at every $q \in U_\nu \cap Z$. By Lemma~\ref{prop:graded_intrinsic3}, $\widehat{\AAc}_q = \widehat{\AAc}_q(I_q)$, 
\[
  \widetilde{\inv}_q(Y, D) = [\inv(\widehat{\AAc}_q)]_{c_q} = [\inv(\widehat{\AAc}_\nu)]_{c_\nu} = w_\nu,
    \]
and $\AAc_{Y, U_\nu}\widehat{\OO}_{Y,q} = \widehat{\AAc}_{Y,q}$ for all $q \in U_\nu \cap Z$. Since $\widetilde{\inv} \le_{\mathrm{lex}} w_\nu$ on $U_\nu \setminus Z_0$, $\widetilde{\inv} \equiv w_\nu$ on $U_\nu \cap Z_0$, and upper semicontinuity holds on $U$, $\widetilde{\inv}$ remains Zariski upper semicontinuous (with finitely many values and glued centers) on $U\cup U_\nu=U\cup (U_\nu\cap Z_0)$. Enlarging $U \mapsto U \cup U_\nu$ reaches $U = Y$ in finitely many steps by Noetherianity, and faithful flatness glues $\AAc_{Y,\max}$ on $Z_{\max}(Y, D)$.
\end{proof}

\begin{proof}[Proof of Theorem \ref{thm:intro_non_embedded}]
(1) At each step on a formally equidimensional pair $(Y, D)$ (changing notation from $X$ to $Y$ as in Theorem~\ref{thm:non_embedded_stratification}), consider the intrinsic cobordant blow-up $\sigma_{Y,+} : B_{Y,+} := \Spec_Y(\AAc_{Y,\max}^{\ext}) \setminus V(\AAc_{Y,\max, >0}) \to Y$ of the global canonical center $\AAc_{Y,\max}$ on $Z_{\max}(Y, D)$. For any point $p' \in B_{Y,+}$ lying over $p \in Z_{\max}(Y, D)$, embedding $\widehat{Y}_p \hookrightarrow (\widehat{X}_p, \widehat{E}_p)$ via a minimal formal SNC embedding identifies $\widehat{B}_{Y,+} := B_{Y,+} \times_Y \widehat{Y}_p$ with the strict transform of $\widehat{Y}_p$ inside the ambient cobordant blow-up $\widehat{B}_+ \to \widehat{X}_p$ of $\widehat{\AAc}_p(I_p)$ (Lemma~\ref{lem:embedding_independence}(2)). By the G-ring property and Theorem~\ref{thm:drop_abundance} (Corollary~\ref{cor:drop_qe}), this formal embedding yields the strict vertical drop $\widetilde{\inv}_{p'}(B_{Y,+}, D_+) <_{\mathrm{lex}} \widetilde{\inv}_p(Y, D)$ (so $\max_{B_{Y,+}} \widetilde{\inv} <_{\mathrm{lex}} \max_Y \widetilde{\inv}$), while preserving formal equidimensionality and reducedness. Moreover, above any point $\nu \in Y$, the formal embedding $\widehat{Y}_\nu \hookrightarrow (\widehat{X}_\nu, \widehat{E}_\nu)$ bounds all center lengths by $\dim \widehat{X}_\nu < \infty$, so Proposition~\ref{prop:pointwise_finiteness} guarantees that the vertical drop terminates at $[()_0]$ along every tower of blow-ups over $Y_\nu = \Spec\OO_{Y,\nu}$ in finitely many steps.

For a regular morphism $Y'\to Y$ and $p'\mapsto p$, the map of completed local rings is flat with regular closed fiber. Choosing compatible coefficient fields and lifting regular parameters of the closed fiber, we obtain
\[
\widehat{\OO}_{Y',p'}\simeq
\big(\widehat{\OO}_{Y,p}\widehat{\otimes}_{K(p)}K(p')\big)
[[z_1,\dots,z_m]].
\]
Applying the same extension to the formal ambient ring, Theorem~\ref{thm:equivalence-centers}(2) and Lemma~\ref{lem:embedding_independence} give the compatibility of the invariant and the intrinsic center with regular morphisms.

Because the algorithm commutes with surjective regular morphisms (and with general regular morphisms, in particular open embeddings, up to trivial blow-ups), an open cover $\{U_i\}$ of $Y$ induces a surjective regular map $\bigsqcup_i U_i \to Y$. Thus the effective (non-trivial) blow-up count on $Y$ is at most $\sum_i n(U_i)$, and every effective blow-up on $Y$ restricts non-trivially to some $U_i$.

For global termination on $Y$ (even when $\dim Y = \infty$), let $U \subseteq Y$ be maximal among open subsets over which the effective step count is finite, starting from $U := (Y,D)_{\reg}$. If $U \subsetneq Y$, pick a generic point $\nu$ of $Y \setminus U$; pointwise finiteness gives finitely many effective steps over $\nu$. Choose an open $U' \supseteq U \cup \{\nu\}$. As in Section~\ref{sec:termination}, let $w$ be the maximum of $\widetilde{\inv}$ over $U\cup\{\nu\}$ at the given stage. The closed torus-invariant locus where $\widetilde{\inv}>_{\mathrm{lex}}w$ has closed image in $U'$ by properness of the geometric quotient over $U'$. Removing this image, we may assume that the maximum over $U'$ is $w$. Thus each effective step is effective over $U$ or over $\nu$. After finitely many steps $w=[()_0]$, and the same shrinking removes the image of the remaining non-SNC-regular locus. This contradicts the maximality of $U$. Hence $U=Y$.

(2) For general reduced quasi-excellent $X$, normalization $\nu : X^{\norm} \to X$ is finite (projective), birational, an isomorphism over $X_{\reg}$, and functorial for regular morphisms, while $X^{\norm} = \coprod_{j=1}^m X_j^{\norm}$ has normal domain completions (hence is formally equidimensional) with Cartier pullbacks $\nu^* D$ \cite[$\mathrm{IV}_2$, 6.14.4, 7.8.3]{EGA4}. Applying (1) to $(X^{\norm},\nu^*D)$, followed by destackification \cite{Ber17, BR19} or locally toric resolution \cite{Wlo22}, gives $g\colon (X',D')\to(X^{\norm},\nu^*D)$, an isomorphism over $(X^{\norm},\nu^*D)_{\reg}$, with $D'$ supporting $g^{-1}(\nu^*D)\cup\operatorname{Exc}(g)$. Since $\nu$ is an isomorphism over $X_{\reg}$ and $\nu^{-1}((X,D)_{\reg})\subseteq (X^{\norm},\nu^*D)_{\reg}$, the composite $f=\nu\circ g$ is an isomorphism over $(X,D)_{\reg}$.
\end{proof}

\end{document}